\documentclass[11pt,a4paper]{article}
\usepackage[left=24mm,right=24mm,top=21mm,bottom=22mm]{geometry}
\usepackage{iftex}
\ifPDFTeX
 \usepackage[T1]{fontenc}
 \usepackage[utf8]{inputenc}
\else
 \usepackage{fontspec}
\fi
\usepackage{lmodern}
\usepackage{amsmath,amsthm,amssymb,tikz,needspace}
\usepackage[unicode,hidelinks]{hyperref}

\newcommand{\R}{\mathbb{R}}
\newcommand{\T}{\mathbb{T}}
\newcommand{\X}{\mathcal{X}}
\newcommand{\dd}{\,\mathrm{d}}
\newcommand{\Jtail}{\overline J}
\newtheoremstyle{plainbody}{8pt}{5pt}{\normalfont}{0pt}{\bfseries}{.}{.5em}{}
\theoremstyle{plainbody}
\newtheorem{theorem}{Theorem}[section]
\newtheorem{lemma}[theorem]{Lemma}
\newtheorem{corollary}[theorem]{Corollary}
\newtheorem{remark}[theorem]{Remark}
\numberwithin{equation}{section}

\newcommand{\step}[1]{\par\smallskip\noindent\textbf{#1}\enspace}
\hypersetup{pdftitle={Long-time behaviour of a nonlocal free boundary problem in a spatially periodic environment}}
\hypersetup{bookmarksdepth=2}
\begin{document}
\title{Long-time behaviour of a nonlocal free boundary problem\\in a spatially periodic environment}
\author{Wenjie Ni\\[3pt]
\small School of Science and Technology, University of New England\\
\small Armidale, NSW 2351, Australia\\
\small \href{mailto:wni2@une.edu.au}{wni2@une.edu.au}}
\date{}\maketitle\vspace{-1.6em}
\begin{abstract}
	We consider the Fisher--KPP nonlocal diffusion model with two free boundaries in a spatially periodic environment, which is allowed to be unfavourable to the species in some regions, where such a model was introduced by Cao, Du, Li and Li \cite{cao} for homogeneous environments. For the initial function $\tau u_0$ with $\tau>0$, a complete classification of the long-time behaviour is obtained in terms of a critical value $\tau_L\in[0,\infty]$ of $\tau$, which depends continuously on the spatial period $L$. We also find that the period has a decisive influence on the dynamics: by varying $L$ alone, the long-time behaviour may change infinitely many times between spreading and vanishing. Moreover, we show that the spreading speeds depend continuously on $L$, and obtain their limits as $L\to0$ and as $L\to\infty$.
\end{abstract}

\newpage
\tableofcontents
\newpage

\section{Introduction}\label{sec:intro}
\subsection{The model and background}\label{intro:background}
In this paper we study how the spatial period $L$ of the environment affects the long-time behaviour of the following Fisher--KPP equation with nonlocal diffusion and free boundaries
\begin{equation}\label{fb}
\left\{\begin{aligned}
&u_t=d\int_{g(t)}^{h(t)}J(x-y)u(t,y)\dd y-du+u\Big(m\Big(\frac xL\Big)-u\Big), &&t>0,\ g(t)<x<h(t),\\
&u(t,x)=0, &&t>0,\ x\notin (g(t),h(t)),\\
&h'(t)=\mu\int_{g(t)}^{h(t)}\int_{h(t)}^\infty J(y-x)u(t,x)\dd y\dd x, &&t>0,\\
&g'(t)=-\mu\int_{g(t)}^{h(t)}\int_{-\infty}^{g(t)} J(y-x)u(t,x)\dd y\dd x, &&t>0,\\
&g(0)=g_0,\quad h(0)=h_0,\quad u(0,x)=u_0(x), &&g_0\le x\le h_0,
\end{aligned}\right.
\end{equation}
where $d$, $\mu$ and $L$ are positive constants, $u(t,x)$ stands for the population density of a species at time $t$ and spatial location $x$, and $[g(t),h(t)]$ is the population range. The intrinsic growth rate $m(x/L)$ is periodic in space with period $L$, where
\begin{equation}\label{eq:m}
 m \text{ is Lipschitz continuous on } \R,\quad m(s+1)=m(s)\ \text{ for } s\in\R,\quad \max_{\R}m=1 .
\end{equation}
The function $m$ is allowed to change sign, so that regions which are unfavourable for the species may occur periodically. The kernel function $J$ is assumed to satisfy
\begin{itemize}
\item[\textbf{(J)}] $J\in C(\R)\cap L^\infty(\R)$ is nonnegative and even, $J(0)>0$ and $\displaystyle\int_{\R}J(x)\dd x=1$,
\end{itemize}
and $u_0$ satisfies
\begin{equation}\label{eq:init}
 u_0\in C([g_0,h_0]),\quad u_0(g_0)=u_0(h_0)=0,\quad u_0(x)>0\ \text{ for } g_0<x<h_0 .
\end{equation}
In \eqref{fb} an individual at $x$ jumps to $y$ with probability density $J(x-y)$, and the free boundary conditions mean that the population range expands at each end at a rate proportional to the outward flux of the population through that end.

When $m\equiv1$, problem \eqref{fb} was proposed by Cao, Du, Li and Li \cite{cao} as a nonlocal version of the free boundary model of Du and Lin \cite{dulin}, in which the diffusion term is $du_{xx}$ and the free boundary condition at $x=h(t)$ is $h'(t)=-\mu u_x(t,h(t))$; the nonlocal problem without the growth term was considered independently by Cortázar, Quirós and Wolanski \cite{cqw}. As in \cite{dulin}, its long-time dynamical behaviour is characterised by a spreading--vanishing dichotomy \cite[Theorems 1.2 and 1.3]{cao}, namely, as $t\to\infty$, either $[g(t),h(t)]$ expands to $\R$ and $u$ converges to $1$ locally uniformly (spreading), or $[g(t),h(t)]$ remains bounded and $u$ converges to $0$ uniformly (vanishing). Moreover, spreading always happens if $0<d\le1$, whereas if $d>1$ there is a critical length such that spreading always happens when $h_0-g_0$ is no less than this length, and otherwise spreading happens if and only if $\mu$ exceeds a threshold depending on $u_0$. When spreading happens, Du, Li and Zhou \cite[Theorem 1.1]{dlz} proved that both free boundaries have the same finite asymptotic speed if $\int_0^\infty xJ(x)\dd x<\infty$, and that $h(t)/t$ and $-g(t)/t$ tend to infinity otherwise; the precise rates of propagation were obtained by Du and Ni \cite{dn1,dn2}. For nonlocal free boundary problems in time-periodic environments we refer to \cite{zlz,wd,wld}, and for those in spatially heterogeneous environments to \cite{czl,zswl}.

For the corresponding Cauchy problems, the effect of a spatially periodic environment has been studied extensively since the work of Shigesada, Kawasaki and Teramoto \cite{skt}. For the equation $u_t=du_{xx}+u(m(x/L)-u)$ on the whole line, Berestycki, Hamel and Roques \cite{bhr} showed that the persistence of the species is determined by the sign of the principal eigenvalue of the linearised problem at $u=0$ with periodic boundary conditions. Nadin \cite{nadin} proved that the growth rate at low density given by this eigenvalue, and also the minimal speed of the pulsating travelling waves, never decrease when $L$ is enlarged, and hence a larger period is always more favourable to the species. The limits of the minimal speed as $L\to0$ and as $L\to\infty$ were obtained in \cite{ehr} and \cite{hnr}, respectively. For nonlocal diffusion on the whole line, Coville, Dávila and Martínez \cite{cdm} characterised the existence of a positive periodic steady state by the periodic principal eigenvalue, and spreading speeds and pulsating fronts were investigated in \cite{cdm2,sz1,sz2,rsz}; for the principal eigenvalue itself we refer to \cite{coville,sx}, and for its limits as the period tends to zero or infinity to the recent work \cite{vx}.

For free boundary problems with local diffusion, the spreading--vanishing dichotomy was extended to spatially heterogeneous environments in \cite{zx,wang}. When the environment is spatially periodic, the spreading speed was determined by Du and Liang \cite{dl} through a pulsating semi-wave, and problems with two free boundaries in space--time periodic environments were treated by Ding, Du and Liang \cite{ddl1,ddl}. In these works the environment is fixed, and the question of how the long-time behaviour changes with the spatial period, for a given initial population, is not considered.

In \eqref{fb} the period $L$ plays two different roles. It determines whether the whole line supports a positive periodic steady state, and it also determines whether the population, which starts from the fixed initial range $[g_0,h_0]$, is able to reach a range on which it can persist. For example, if $m(s)=-\cos(2\pi s)$ and $g_0<0<h_0$, then a positive periodic steady state exists for every $L>0$, and as $L$ increases, the favourable regions nearest to the initial range become longer, but they also move farther away. The solutions of \eqref{fb} for different $L$ are therefore not ordered, and there is no reason why the outcome should change only once as $L$ increases. The purpose of this paper is to determine the set
\begin{equation}\label{eq:Sm}
 \mathcal S_\tau:=\{L>0:\text{ spreading happens for }\eqref{fb}\text{ with the initial function }\tau u_0\}
\end{equation}
for fixed $J,d,\mu,m,g_0,h_0$ and $u_0$ and for all $\tau>0$. We shall see that its structure can be classified completely. If $0<d\le1$ and $m$ is as in the example, then $\mathcal S_\tau$ is an interval $(0,L_c)$ for every $\tau$. If $d>1$, then for one exceptional value of $\tau$ spreading and vanishing may alternate infinitely many times as $L\to0$, and for all the other $\tau$ the set $\mathcal S_\tau$ consists of finitely many intervals.

\subsection{The long-time behaviour}\label{intro:outcomes}
We first fix $L>0$ and describe the long-time behaviour of the solution of \eqref{fb}. By \cite[Theorem 1.1]{cao}, where the reaction term is allowed to depend on $x$, problem \eqref{fb} has a unique solution $(u,g,h)$ defined for all $t>0$, and $u(t,x)>0$, $g'(t)<0<h'(t)$ for $t>0$ and $g(t)<x<h(t)$. Throughout this paper we write
\[
 m_L(x):=m(x/L),\quad g_\infty:=\lim_{t\to\infty}g(t),\quad h_\infty:=\lim_{t\to\infty}h(t),
\]
and $\Jtail(r):=\int_r^\infty J(z)\dd z$, so that the inner integral in the third equation of \eqref{fb} equals $\Jtail(h(t)-x)$. Let $a$ be a Lipschitz continuous periodic function. For an open interval $I$, which is bounded or equal to $\R$, let
\begin{equation}\label{eq:lambda}
 \lambda(I;a):=\sup_{\|f\|_{L^2(I)}=1}\Big\{d\int_I\int_I J(x-y)f(x)f(y)\dd y\dd x+\int_I(a(x)-d)f(x)^2\dd x\Big\} .
\end{equation}
Since $a$ is Lipschitz continuous, $\lambda(I;a)$ is the principal eigenvalue of the linearised problem at $u=0$, namely, there is a positive function $\phi\in C(\overline I)$ such that
\[
 d\int_I J(x-y)\phi(y)\dd y+(a(x)-d)\phi(x)=\lambda(I;a)\phi(x)\quad\text{for }x\in\overline I ,
\]
where $\phi$ has the same period as $a$ if $I=\R$; see Lemma~\ref{lem:spectral}, and \cite{coville,sx} for more general criteria for the existence of a principal eigenvalue. For $I=\R$ we simply write $\lambda(a):=\lambda(\R;a)$.

\Needspace{6\baselineskip}
\begin{theorem}[Spreading-vanishing dichotomy]\label{intro:basic}
Suppose that \textbf{(J)}, \eqref{eq:m} and \eqref{eq:init} hold. Then for each $L>0$ exactly one of the following alternatives happens for the solution of \eqref{fb}.
\begin{enumerate}
\item \textbf{Spreading:} $(g_\infty,h_\infty)=\R$, and $u(t,\cdot)$ converges, locally uniformly in $\R$, to the unique positive periodic steady state. Moreover, the limits
\[
\lim_{t\to\infty}\frac{h(t)}t,\quad \lim_{t\to\infty}\frac{-g(t)}t
\]
exist in $(0,\infty]$ and do not depend on $u_0$, $g_0$ and $h_0$, and they are finite if and only if $\int_0^\infty xJ(x)\dd x<\infty$.
\item \textbf{Vanishing:} $(g_\infty,h_\infty)$ is bounded, and $\|u(t,\cdot)\|_\infty\to0$ as $t\to\infty$. Moreover, $\lambda:=\lambda((g_\infty,h_\infty);m_L)\le0$, and the following limits exist and are positive and finite:
\[
\begin{aligned}
 &\lim_{t\to\infty}e^{-\lambda t}\|u(t,\cdot)\|_\infty,\quad \lim_{t\to\infty}e^{-\lambda t}h'(t),\quad
 \lim_{t\to\infty}e^{-\lambda t}[h_\infty-h(t)] &&\text{if }\lambda<0,\\
 &\lim_{t\to\infty}t^2\|u(t,\cdot)\|_\infty,\quad \lim_{t\to\infty}t^2h'(t),\quad\lim_{t\to\infty}t\,[h_\infty-h(t)] &&\text{if }\lambda=0.
\end{aligned}
\]
The same is true for $-g'(t)$ and $g(t)-g_\infty$ in place of $h'(t)$ and $h_\infty-h(t)$.
\end{enumerate}
\end{theorem}

We next consider the initial functions $\tau u_0$ with $\tau>0$.
\Needspace{6\baselineskip}
\begin{theorem}[Spreading-vanishing criteria]\label{intro:criteria}
	Suppose that \textbf{(J)}, \eqref{eq:m} and \eqref{eq:init} hold, and let $u_0$ in \eqref{fb} be replaced by $\tau u_0$. Then for each $L>0$ there is $\tau_L\in[0,\infty]$ such that spreading happens if $\tau>\tau_L$, and vanishing happens if $0<\tau\le\tau_L$; in particular, spreading happens for every $\tau>0$ if $\tau_L=0$, and vanishing happens for every $\tau>0$ if $\tau_L=\infty$. Moreover,
	\begin{align*}
		&\tau_L=0\Longleftrightarrow\lambda((g_0,h_0);m_L)\ge0, &&\tau_L=\infty\Longleftrightarrow\lambda(\R;m_L)\le0,\\
		&\lambda((g_\infty,h_\infty);m_L)<0\ \text{ if }0<\tau<\tau_L, &&\lambda((g_\infty,h_\infty);m_L)=0\ \text{ if }\tau=\tau_L.
	\end{align*}
\end{theorem}
By Theorem~\ref{intro:basic}, the solution decays exponentially if $\tau<\tau_L$, and only algebraically if $\tau=\tau_L$. In the rest of this paper the initial function in \eqref{fb} is $\tau u_0$. Then the set in \eqref{eq:Sm} satisfies
\begin{equation}\label{eq:levelset}
	\mathcal S_\tau=\{L>0:\ \tau>\tau_L\},
\end{equation}
and hence it suffices to study the function $L\mapsto\tau_L$.

\subsection{Small and large periods}\label{intro:limits}
In Section~\ref{intro:outcomes} the period $L$ is fixed. We now consider how $\tau_L$ depends on $L$, and begin with small and large $L$, for which \eqref{fb} is close to a problem without the parameter $L$. As $L\to\infty$, $m_L$ converges to $m(0)$ locally uniformly. As $L\to0$, the integral term in \eqref{fb} averages $u$ over many periods, but $u$ itself continues to oscillate with $m(x/L)$, since nonlocal diffusion has no smoothing effect. Consequently, $m(x/L)$ cannot be replaced by its mean in the limit, and the limiting density $v$ depends on an additional variable $s\in\T:=\R/\mathbb Z$, which represents $x/L$ modulo one. With $\overline v(t,x):=\int_0^1 v(t,x,s)\dd s$, the limiting problem is
\begin{equation}\label{limit-model}
	\left\{\begin{aligned}
		&v_t=d\int_{G(t)}^{H(t)}J(x-y)\overline v(t,y)\dd y+(m(s)-d)v-v^2,
		&&t>0,\ G(t)<x<H(t),\ s\in\T,\\
		&v(t,x,s)=0,&&t>0,\ x\notin(G(t),H(t)),\ s\in\T,\\
		&H'(t)=\mu\int_{G(t)}^{H(t)}\overline v(t,x)\Jtail(H(t)-x)\dd x, &&t>0,\\
		&G'(t)=-\mu\int_{G(t)}^{H(t)}\overline v(t,x)\Jtail(x-G(t))\dd x,&&t>0,\\
		&G(0)=g_0,\quad H(0)=h_0,\quad v(0,x,s)=\tau u_0(x), &&g_0\le x\le h_0,\ s\in\T .
	\end{aligned}\right.
\end{equation}
As for \eqref{fb}, problem \eqref{limit-model} has a unique solution $(v,G,H)$ defined for all $t>0$ (see Section~\ref{sec:family}). It is the limit of the solution $(u,g,h)$ of \eqref{fb} in the sense that, for every $t_1>0$,
\[
g\to G,\quad h\to H,\quad \int_{\R}|u(t,x)-v(t,x,x/L)|\dd x\to0\quad\text{uniformly in }[0,t_1]\text{ as }L\to0;
\]
see Lemma~\ref{lem:average}. For a bounded open interval $I$ we denote by $\hat\lambda_I$ the largest eigenvalue of the operator $f\mapsto\int_IJ(x-y)f(y)\dd y$ on $L^2(I)$.
\Needspace{6\baselineskip}
\begin{theorem}[Small and large periods]\label{intro:ends}
	Suppose that \textbf{(J)}, \eqref{eq:m} and \eqref{eq:init} hold. Then $\tau_L$ is continuous in $L\in(0,\infty)$ with values in $[0,\infty]$, and the following conclusions hold.
	\begin{enumerate}
		\item[{\rm (1)}] \textbf{Small $L$:} $\tau_L\to\tau_0$ as $L\to0$, where $\tau_0\in[0,\infty]$ is the critical value for \eqref{limit-model}, namely, as $t\to\infty$, $(G(t),H(t))$ expands to $\R$ if $\tau>\tau_0$ and remains bounded if $0<\tau\le\tau_0$. Hence, for all sufficiently small $L$, spreading happens for \eqref{fb} if $\tau>\tau_0$, and vanishing happens if $0<\tau<\tau_0$. Moreover,
		\begin{itemize}
			\item[{\rm (i)}] if $0<d\le1$, then $\tau_0=0$, and for $0<L\le h_0-g_0$ we have $\tau_L=0$, that is, spreading happens for all $\tau>0$;
			\item[{\rm (ii)}] if $d>1$, then $\tau_0$ depends on $m$ only through the distribution of its values over one period, and
			\begin{equation}\label{eq:T0}
				\tau_0=0\iff d\,\hat\lambda_{(g_0,h_0)}\int_0^1\frac{\dd s}{d-m(s)}\ge1,\quad \tau_0=\infty\iff d\int_0^1\frac{\dd s}{d-m(s)}\le1;
			\end{equation}
			\item[{\rm (iii)}] if $d>1$, $m$ is not constant and $0<\tau_0<\infty$, then $\tau_0$ is strictly less than the critical value in Theorem~\ref{intro:criteria} for the constant growth rate $\int_0^1m(s)\dd s$ in place of $m_L$.
		\end{itemize}
		\item[{\rm (2)}] \textbf{Large $L$:} $\tau_L\to\tau_\infty$ as $L\to\infty$, where $\tau_\infty$ is the critical value in Theorem~\ref{intro:criteria} for the constant growth rate $m(0)$ in place of $m_L$. Hence, for all sufficiently large $L$, spreading happens if $\tau>\tau_\infty$, and vanishing happens if $0<\tau<\tau_\infty$. Moreover, $\tau_\infty=\infty$ if and only if $m(0)\le0$.
	\end{enumerate}
\end{theorem}
If $\tau=\tau_0\in(0,\infty)$, then the outcome for small $L$ is not determined by the limiting problem \eqref{limit-model}, and spreading and vanishing may even alternate infinitely many times as $L\to0$. This case will be discussed in Section~\ref{intro:three}.

Since $\hat\lambda_I$ increases strictly from $0$ to $1$ as the length of $I$ increases from $0$ to $\infty$, if $d>1$ and $\tau_0<\infty$, then there is a unique $h_*>0$ such that
\begin{equation}\label{eq:R}
	d\,\hat\lambda_{(-h_*,h_*)}\int_0^1\frac{\dd s}{d-m(s)}=1 ,
\end{equation}
and $\tau_0>0$ if and only if $h_0-g_0<2h_*$.

\subsection{The structure of the open set \texorpdfstring{$\mathcal S_\tau$}{S\_tau}}\label{intro:three}
In Section~\ref{intro:limits} we considered the long-time behaviour of the solution of \eqref{fb} when $L$ is small or large. We now consider general $L>0$. Since the solution is not monotone with respect to $L$, spreading and vanishing may alternate many times, and even infinitely many times, as $L$ varies. To understand this phenomenon, we investigate the structure of the set $\mathcal S_\tau$ in \eqref{eq:levelset}. As $\tau_L$ is continuous in $L$, this set is open, and $\tau_L=\tau$ at each of its boundary points in $(0,\infty)$. Hence the changes between spreading and vanishing are described by the connected components of $\mathcal S_\tau$, and we define
\[
 N(\tau):=\text{the number of connected components of }\mathcal S_\tau .
\]
We first consider the case where $m$ is real analytic, in which $\mathcal S_\tau$ already has a rather complicated structure, and then the case of a general function $m$.

If $d>1$ and $\int_0^1m(s)\dd s\ge0$, then $\tau_0<\infty$ by \eqref{eq:T0} and Jensen's inequality, and hence $h_*$ is defined by \eqref{eq:R}. The next theorem shows that at most one change happens if $m$ is monotone in half of its period and $\tau$ is large, whereas infinitely many changes may happen if $d>1$, $h_0<h_*$ and $\tau=\tau_0$.
\Needspace{6\baselineskip}
\begin{theorem}[The case of a real analytic function $m$]\label{intro:cosine}
	Suppose that $m$ is even, real analytic and not constant, and let $h_0=-g_0$.
	\begin{enumerate}
		\item[{\rm (1)}] \textbf{At most one change:} Let $m$ be strictly monotone in $[0,1/2]$ with $\int_0^1m(s)\dd s\ge0$. Suppose that either $0<d\le1$ and $\tau>0$, or $d>1$ and $\tau$ is sufficiently large.
		\begin{itemize}
			\item[{\rm (i)}] If $m$ is increasing in $[0,1/2]$ and $m(0)<0$, then there is $L_c(\tau)\in(0,\infty)$ such that $\mathcal S_\tau=(0,L_c(\tau))$.
			\item[{\rm (ii)}] If $m$ is decreasing in $[0,1/2]$, then $\mathcal S_\tau=(0,\infty)$.
		\end{itemize}
		\item[{\rm (2)}] \textbf{Infinitely many changes:} Let $d>1$, let $u_0\in C^2([-h_0,h_0])$ be even, and let $J(x)=j(|x|)$, where $j$ is real analytic on $[0,\infty)$ and $j'(0)=0$. Let $\tau_0$ be given by Theorem~\ref{intro:ends} and, if $\tau_0<\infty$, let $h_*$ be given by \eqref{eq:R}.
		\begin{itemize}
			\item[{\rm (i)}] If $\tau\ne\tau_0$, then $N(\tau)<\infty$.
			\item[{\rm (ii)}] If $0<\tau_0<\infty$, namely $h_0<h_*$, then
			\begin{equation}\label{eq:introproportion}
				N(\tau_0)=\infty,\quad \lim_{\tau\to\tau_0}N(\tau)=\infty,\quad
				\lim_{\varepsilon\to0}\frac{|(0,\varepsilon)\setminus\mathcal S_{\tau_0}|}{\varepsilon}\in(0,1),
			\end{equation}
			and the components of $\mathcal S_{\tau_0}$ accumulate only at $L=0$, except possibly when $h_0/h_*$ belongs to a finite set of rational numbers depending only on $m$. This set is empty if $m$ is monotone in $[0,1/2]$.
			\item[{\rm (iii)}] If $h_0=h_*$, then $\tau_0=0$ and $N(\tau)\to\infty$ as $\tau\to0$.
		\end{itemize}
	\end{enumerate}
\end{theorem}

\begin{figure}[htbp]\centering
\begin{tikzpicture}[font=\small]
\definecolor{deep}{RGB}{15,65,94}
\definecolor{bronze}{RGB}{144,69,24}
\begin{scope}[x=3.7cm,y=1.5cm]
\draw[gray,->] (0,0)--(1.1,0) node[right,black] {$L$};
\draw[gray,->] (0,0)--(0,1.75) node[above,black] {$\tau_L$};
\draw[deep,thick] plot[domain=0.07:0.2,samples=420] (\x,{0.8+3.2*\x*\x*(-cos(deg(2*pi/\x+0.9))+0.25)});
\draw[deep,thick] plot[domain=0.2:0.97,samples=160] (\x,{0.8+3.2*\x*\x*(-cos(deg(2*pi/\x+0.9))+0.25)*exp(-3*(\x-0.2)^2)+1.2*(\x-0.2)^3});
\draw[deep,thick] (0,0.8)--(0.07,0.8);
\draw[bronze,dashed] (0,0.8)--(1.02,0.8);
\node[left] at (0,0.8) {$\tau_0$};
\node at (0.5,-0.32) {$h_0<h_*$};
\end{scope}
\begin{scope}[xshift=5.1cm,x=3.7cm,y=1.5cm]
\draw[gray,->] (0,0)--(1.1,0) node[right,black] {$L$};
\draw[gray,->] (0,0)--(0,1.75) node[above,black] {$\tau_L$};
\draw[deep,thick] plot[domain=0.07:0.2,samples=420] (\x,{7*\x*\x*max(0,sin(deg(2*pi/\x)))^2});
\draw[deep,thick] plot[domain=0.2:0.62,samples=200] (\x,{7*\x*\x*max(0,sin(deg(2*pi/\x)))^2*0.55});
\draw[deep,thick] plot[domain=0.62:0.97,samples=60] (\x,{11*(\x-0.62)^2});
\draw[deep,thick] (0,0)--(0.07,0);
\node[left] at (0,0) {$0$};
\node at (0.5,-0.32) {$h_0=h_*$};
\end{scope}
\begin{scope}[xshift=10.2cm,x=3.7cm,y=1.5cm]
\draw[gray,->] (0,0)--(1.1,0) node[right,black] {$L$};
\draw[gray,->] (0,0)--(0,1.75) node[above,black] {$\tau_L$};
\draw[deep,thick] (0,0)--(0.36,0);
\draw[deep,thick] plot[domain=0.36:0.97,samples=60] (\x,{4.1*(\x-0.36)^2});
\node[left] at (0,0) {$0$};
\node at (0.5,-0.32) {$h_0>h_*$};
\end{scope}
\end{tikzpicture}
\caption{The graph of $L\mapsto \tau_L$ for $d>1$ (schematic). Spreading happens for the initial function $\tau u_0$ if and only if the point $(L,\tau)$ lies above the graph. If $h_0<h_*$, then $\tau_L$ oscillates about $\tau_0$ infinitely many times as $L\to0$, where $|\tau_L-\tau_0|$ is at most of order $L^2$. If $h_0=h_*$, then $\tau_L$ is positive in infinitely many intervals accumulating at $L=0$ and zero between them.}\label{fig:graph}
\end{figure}
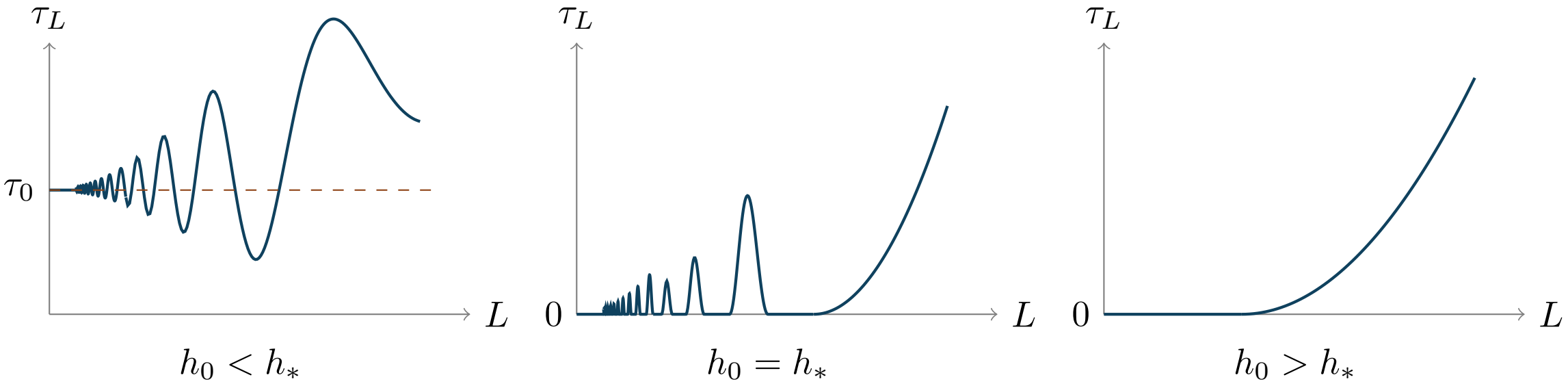

Figure~\ref{fig:graph} illustrates the case $d>1$. If $\tau=\tau_0$ and $h_0<h_*$, then for small $L$ an arbitrarily small change of the period may reverse the long-time behaviour of the population.

The following remark explains why infinitely many changes happen for $\tau=\tau_0$, and why there may be exceptional cases in Theorem~\ref{intro:cosine}(2).
\begin{remark}\label{intro:remark}
Let $m$, $J$, $u_0$, $d$ and $h_0=-g_0$ be as in Theorem~\ref{intro:cosine}(2), and suppose that $0<\tau_0<\infty$.
\begin{enumerate}
\item As $L\to0$, $\tau_L-\tau_0$ is at most of order $L^2$, and its leading coefficient depends on $L$ only through the positions of $h_0$ and $h_*$ within a period, namely, through $h_0/L$ and $h_*/L$ modulo one, where $h_*$ is the limit of $h_\infty$ for $\tau=\tau_L$ as $L\to0$. Since these positions run through the whole period again and again as $L\to0$, the sign of $\tau_L-\tau_0$ in general changes infinitely many times; see Theorem~\ref{th:expansion}.
\item By Theorem~\ref{intro:ends}, $\tau_0$ is not changed if the values of $m$ are rearranged within a period, but the sign of $\tau_L-\tau_0$ for small $L$ may change. By such a rearrangement the last limit in \eqref{eq:introproportion} can be made equal to any given number in $(0,1)$, and if $h_0/h_*$ is rational, then it may even happen that vanishing occurs for all small $L$; see Theorem~\ref{th:arrange}.
\end{enumerate}
\end{remark}

Finally, we consider general functions $m$, without the assumptions of analyticity and symmetry. In this case $\mathcal S_\tau$ can be the complement of an arbitrary finite union of closed intervals and points, and infinitely many changes may also happen near a positive period, which is impossible in Theorem~\ref{intro:cosine}.
\Needspace{6\baselineskip}
\begin{theorem}[The case of a general function $m$]\label{intro:prescribe}
Suppose that \textbf{(J)} holds, and let $\mu>0$ and $\tau>0$ be given.
\begin{enumerate}
\item Let $\mathcal V\subset(0,\infty)$ be a nonempty finite union of closed intervals and points with $\inf\mathcal V>0$, where one of the intervals may be unbounded. If $0<d\le1$, then there are $g_0<h_0$, a function $u_0$ satisfying \eqref{eq:init} and a function $m\in C^\infty(\R)$ satisfying \eqref{eq:m} and $\int_0^1m(s)\dd s>0$ such that
\[
 \mathcal S_\tau=(0,\infty)\setminus\mathcal V ,
\]
where $\tau=\tau_L$ if $L$ is a boundary point of $\mathcal V$, and $\tau<\tau_L$ if $L$ is an interior point of $\mathcal V$. If $d>1$, then the same is true if $\mathcal V$ is replaced by $\{k L:L\in\mathcal V\}$, where $k$ is any sufficiently large number.
\item Let $L_*>0$ satisfy $d\hat\lambda_{(0,L_*)}>d-1$, which is true for every $L_*>0$ if $0<d\le1$, and for all sufficiently large $L_*$ if $d>1$. Then there are $g_0<h_0$, a function $u_0$ satisfying \eqref{eq:init} and a positive function $m\in C^\infty(\R)$ satisfying \eqref{eq:m} such that $\tau_{L_*}=\tau$, and $\tau_L-\tau$ changes its sign infinitely many times on each side of $L_*$ in every neighbourhood of $L_*$, that is, spreading and vanishing alternate infinitely many times as $L\to L_*$ from either side. In particular, $N(\tau)=\infty$.
\end{enumerate}
\end{theorem}
Thus a description of $\mathcal S_\tau$ as in Theorem~\ref{intro:cosine} is possible only under conditions on $m$ and on the position of the initial range.

\subsection{Spreading speeds}\label{intro:time}
In the previous subsections we considered whether spreading happens. We now consider how the spreading speeds depend on $L$ when spreading happens. For homogeneous environments the spreading speeds were obtained in \cite{dlz} from semi-wave solutions. In a spatially periodic environment the two free boundaries meet favourable and unfavourable regions in different orders, and we therefore consider the two speeds separately; see \cite{dl,ddl} for the case of local diffusion. If $\int_0^\infty xJ(x)\dd x<\infty$ and spreading happens, then we denote the finite limits in Theorem~\ref{intro:basic} by
\[
 c_+(L):=\lim_{t\to\infty}\frac{h(t)}t,\quad c_-(L):=\lim_{t\to\infty}\frac{-g(t)}t ,
\]
which do not depend on the initial data. By Theorem~\ref{intro:criteria}, they are defined for all $L$ with $\lambda(m_L)>0$, and they are equal if $m_L$ is symmetric about some point. For $r>0$ we denote by $c(r)$ the spreading speed for the constant growth rate $r$.
\begin{theorem}[Spreading speeds]\label{intro:velocity}
Suppose that \textup{\textbf{(J)}} and \eqref{eq:m} hold and that $\int_0^\infty xJ(x)\dd x<\infty$.
\begin{enumerate}
\item The speeds $c_\pm(L)$ are continuous functions of $L$ on the open set $\{L>0:\lambda(m_L)>0\}$, which contains every boundary point $L_*\in(0,\infty)$ of $\mathcal S_\tau$. Hence, although vanishing happens for $L=L_*$ with the initial function $\tau u_0$, the speeds do not tend to $0$ as $L\to L_*$, that is,
\[
 \lim_{\substack{L\to L_*\\L\in\mathcal S_\tau}}c_\pm(L)=c_\pm(L_*)>0 ,
\]
where $c_\pm(L_*)$ are the speeds for $L=L_*$ with the initial function $\tilde\tau u_0$ for any $\tilde\tau>\tau$, for which spreading happens. On the other hand, if $(g_\infty^*,h_\infty^*)$ denotes the interval $(g_\infty,h_\infty)$ for $L=L_*$ with the initial function $\tau u_0$, then the time at which $h(t)$ reaches a fixed $y\ge h_\infty^*$ tends to infinity as $L\to L_*$ in $\mathcal S_\tau$.
\item If $0<d\le1$, or if $d>1$ and $d\int_0^1\frac{\dd s}{d-m(s)}>1$, then 
\[
\lim_{L\to0}c_+(L)=\lim_{L\to0}c_-(L)=c_*,
\]
where $c_*$ is the spreading speed for the limiting problem \eqref{limit-model}.
\item If $\min m>0$, then
\[
 \lim_{L\to\infty}c_+(L)=\lim_{L\to\infty}c_-(L)=\Big(\int_0^1\frac{\dd s}{c(m(s))}\Big)^{-1}.
\]
If $\min m\le0$, then $c_\pm(L)\to0$ as $L\to\infty$.
\end{enumerate}
\end{theorem}
The last assertion in (iii) is in contrast to the case of local diffusion on the whole line, where the minimal speed of the pulsating travelling waves never decreases when $L$ is enlarged \cite{nadin}. The reason is that in \eqref{fb} each free boundary has to cross every unfavourable region itself.

\subsection{Future work and organisation of the paper}\label{intro:ideas}
Several questions remain open. For $d>1$ and $\tau$ close to $\tau_0$ we only prove that $N(\tau)\to\infty$ as $\tau\to\tau_0$, and it is of interest to determine the exact asymptotic behaviour of $N(\tau)$. Moreover, in Theorem~\ref{intro:cosine} the functions $m$ and $u_0$ are even, so that the two free boundaries are symmetric; without this symmetry $g_\infty$ and $h_\infty$ have to be determined at the same time, and we expect that both of them influence the outcome for small $L$. Finally, if $L\in\mathcal S_\tau$ is close to a boundary point of $\mathcal S_\tau$, then by Theorem~\ref{intro:velocity}(i) the population stays in a bounded range for a long time before it spreads, and it would be interesting to describe the behaviour of the solution in this stage. These questions will be considered in the second part \cite{part2} of this work.

The rest of the paper is organised as follows. In Section~\ref{sec:dyn} we fix $L$ and prove Theorems~\ref{intro:basic} and~\ref{intro:criteria} except for the assertions on the spreading speeds. In Section~\ref{sec:shape} we prove Theorem~\ref{intro:ends} by an averaging argument. Section~\ref{sec:analytic} is concerned with the case where $m$ is real analytic. There we first prove Theorem~\ref{intro:cosine}(1) by a comparison argument. For the proof of Theorem~\ref{intro:cosine}(2) we show that $\tau_L$ is as smooth in $1/L$ as the data and find its derivative, then integrate the derivative to obtain the asymptotic expansion of $\tau_L$ as $L\to0$, and finally determine the sign of the leading term; this also yields the assertions in Remark~\ref{intro:remark}. In Section~\ref{sec:prescribed} we consider general functions $m$ and prove Theorem~\ref{intro:prescribe}, where $m$ is constructed as a perturbation of a constant growth rate. The spreading speeds are considered in Section~\ref{sec:fronts}, where we prove Theorem~\ref{intro:velocity} and complete the proof of Theorem~\ref{intro:basic}.

\section{Spreading and vanishing for a fixed period}\label{sec:dyn}
In this section $L>0$ is fixed, and we prove Theorems~\ref{intro:basic} and~\ref{intro:criteria} except for the assertions on the spreading speeds. In Section~\ref{sec:dichotomy} we characterise the long-time behaviour by the principal eigenvalue and determine the exact decay rate when vanishing happens, and in Section~\ref{sec:threshold} we consider the dependence on $\tau$. Since the constant growth rates $m(0)$ and $\int_0^1m(s)\dd s$ in Theorem~\ref{intro:ends} are to be included, we consider \eqref{fb} with $m(x/L)$ replaced by a function $a$, where
\begin{equation}\label{eq:a}
 a \text{ is Lipschitz continuous and } L\text{-periodic on }\R,\quad a\le1 .
\end{equation}
We put $\|\cdot\|_1:=\|\cdot\|_{L^1(\R)}$ and $\|\cdot\|_\infty:=\|\cdot\|_{L^\infty(\R)}$, and write $I\Subset D$ if the closure of $I$ is a compact subset of the interior of $D$. Functions defined on a bounded interval are always extended by zero outside of it, and $J*f(x):=\int_{\R}J(x-y)f(y)\dd y$. We denote by $C$ positive constants which may change from line to line. Since $J(0)>0$, there is $\varepsilon_0>0$ such that $J\ge J(0)/2$ on $[-2\varepsilon_0,2\varepsilon_0]$, where $\varepsilon_0$ may be replaced by any smaller positive number.

\subsection{The spreading--vanishing dichotomy}\label{sec:dichotomy}
We first collect some properties of the principal eigenvalue and the comparison principle, which will be used throughout the paper. For a bounded open interval $I$ and $f\in L^2(I)$ let
\[
 A_If:=dJ*f+(a-d)f\quad\text{in }I .
\]
Since $J$ is even, $A_I$ is self-adjoint on $L^2(I)$, and $\lambda(I;a)$ given by \eqref{eq:lambda} is the maximum of its spectrum.
\begin{lemma}\label{lem:spectral}
Let $I$ be a bounded open interval.
\begin{enumerate}
\item $\lambda(I;a)$ is a simple eigenvalue of $A_I$ with an eigenfunction which is continuous and positive on $\overline I$, and
\begin{equation}\label{eq:gap}
 \lambda(I;a)>\max_{\overline I}a-d .
\end{equation}
\item $\lambda(I;a)$ depends continuously on the endpoints of $I$ and on $a|_{\overline I}$ with respect to the maximum norm. It increases strictly if $I$ is replaced by a larger interval, or if $a$ is replaced by a larger function which is not equal to $a$ on $I$.
\item $\lambda(a)=\lambda(\R;a)$ is equal to the maximum of the spectrum of the operator $f\mapsto d(J*f-f)+af$ on $L^2(\R/L\mathbb Z)$. It is a simple eigenvalue of this operator with a continuous and positive eigenfunction, and $\lambda(a)>\max_{\R}a-d$. Moreover, $\lambda(I;a)<\lambda(a)$, and $\lambda((-r,r);a)\to\lambda(a)$ as $r\to\infty$.
\end{enumerate}
\end{lemma}
\begin{proof}
(i) Let $a(x_0)=\max_{\overline I}a$ with $x_0\in\overline I$, and for $\varepsilon>0$ let $f(x):=(a(x_0)-a(x)+\varepsilon)^{-1}$ if $|x-x_0|<\varepsilon_0$ and $f(x):=0$ otherwise. Then
\[
 \int_If\,[A_If-(a(x_0)-d)f]\dd x\ge\frac{dJ(0)}2\Big(\int_If\dd x\Big)^2-\int_If\dd x ,
\]
which is positive for small $\varepsilon$ since $\int_If\dd x\to\infty$ as $\varepsilon\to0$ by the Lipschitz continuity of $a$. This proves \eqref{eq:gap}. As $f\mapsto J*f$ is a compact operator on $L^2(I)$, $\lambda:=\lambda(I;a)$ is therefore an eigenvalue of finite multiplicity. If $\phi$ is an eigenfunction, then $|\phi|$ also maximises the quadratic form in \eqref{eq:lambda}, and hence $(\lambda+d-a)|\phi|=dJ*|\phi|$ in $I$, where $\lambda+d-a>0$ on $\overline I$. It follows that $|\phi|$ is continuous. If it vanishes at some point of $\overline I$, then it vanishes in a neighbourhood of this point of a size depending only on $J$ because $J(0)>0$, and thus $\phi\equiv0$. Therefore every eigenfunction is of one sign, and $\lambda$ is simple since two positive functions are not orthogonal.

(ii) By the change of variables $x=x_1+|I|s$, where $x_1$ is the left endpoint of $I$, the operator $A_I$ is transformed into an operator on $L^2(0,1)$ which depends continuously on the endpoints of $I$ and on $a$ in the operator norm. Let $I\subset I'$ and $a\le a'$, and let $\phi$ be the positive eigenfunction for $\lambda(I;a)$ with $\int_I\phi^2\dd x=1$. If $I\ne I'$, then $\phi$, extended by zero, is not an eigenfunction of the operator with $a'$ on $I'$ by (i), and hence it does not maximise the corresponding quadratic form; if $I=I'$ and $a\not\equiv a'$ on $I$, then $\int_I(a'-a)\phi^2\dd x>0$. In both cases $\lambda(I;a)<\lambda(I';a')$.

(iii) The proof of (i) applies without change to the operator $f\mapsto d(J*f-f)+af$ on $L^2(\R/L\mathbb Z)$. Hence the maximum $z$ of its spectrum satisfies $z>\max_{\R}a-d$, and it is a simple eigenvalue with a continuous, positive and $L$-periodic eigenfunction $\phi$. We show that $z=\lambda(\R;a)$. Let $I$ be a bounded open interval or $I=\R$. For $f\in L^2(I)$ we multiply $2f(x)f(y)\le f(x)^2\phi(y)/\phi(x)+f(y)^2\phi(x)/\phi(y)$ by $J(x-y)$ and integrate over $I\times I$ to obtain
\[
 \int_If\,[dJ*f+(a-d)f]\dd x\le\int_I\frac{f^2}{\phi}\,[d(J*\phi-\phi)+a\phi]\dd x=z\int_If^2\dd x .
\]
Thus $\lambda(I;a)\le z$. On the other hand, taking $\phi\mathbf 1_{(-nL,nL)}$ in \eqref{eq:lambda} with $n\in\mathbb N$ and $I=(-nL,nL)$, we find
\[
 \lambda(\R;a)\ge\lambda((-nL,nL);a)\ge z-\frac{d(\max\phi)^2}{nL(\min\phi)^2}\int_0^{2nL}\Jtail(r)\dd r\to z
\]
as $n\to\infty$, because $\Jtail(r)\to0$ as $r\to\infty$. Hence $\lambda(\R;a)=z$ and $\lambda((-r,r);a)\to\lambda(a)$ as $r\to\infty$. For bounded $I$ the inequality $\lambda(I;a)<\lambda(a)$ is strict by (ii).
\end{proof}

\begin{lemma}\label{lem:lowerbound}
For every bounded open interval $I$ there are $k\in\mathbb N$ and $\delta>0$ such that the $k$-th iterate of the operator $f\mapsto(J*f)|_I$ on $L^1(I)$ maps every nonnegative $f$ to a function which is not less than $\delta\int_If\dd x$ on $\overline I$.
\end{lemma}
\begin{proof}
We may suppose that $\varepsilon_0\le|I|$. Let $k\ge|I|/\varepsilon_0$, and divide the segment between two given points $x,y\in \overline I$ into $k$ equal parts, whose lengths do not exceed $\varepsilon_0$. The kernel of the $k$-th iterate at $(x,y)$ is an integral over $k-1$ intermediate points, and we restrict the integration with respect to each of them to the points of $I$ within distance $\varepsilon_0/2$ from the corresponding point of division. Then two consecutive points have distance at most $2\varepsilon_0$, and hence the kernel is not less than $\delta:=(J(0)/2)^k(\varepsilon_0/2)^{k-1}$.
\end{proof}

We shall use the comparison principle \cite[Theorem 3.1]{cao} in the following form. If $a$ is replaced by a larger function or $u_0$ by a larger function with a larger support, then $u$ and $h$ become larger and $g$ becomes smaller. Moreover, if $D$ is an interval such that $D\subset (g(t),h(t))$ for $t\ge t_0$, then every $w$ with $w_t\le A_Dw-w^2$ in $D$ and $w(t_0,\cdot)\le u(t_0,\cdot)$ satisfies $w\le u$ in $D$ for $t\ge t_0$; if $(g(t),h(t))\subset D$ and the inequalities are reversed, then $w\ge u$. In particular, comparing $u$ with the solution of $z'=z(1-z)$ we have
\begin{equation}\label{eq:ubound}
 0\le u\le\max\{1,\tau\|u_0\|_\infty\},\quad \limsup_{t\to\infty}\|u(t,\cdot)\|_\infty\le1 .
\end{equation}

The following theorem shows that the long-time behaviour is determined by the sign of the principal eigenvalue for the population range.
\begin{theorem}\label{th:dynamics}
Exactly one of the following alternatives happens for the solution $(u,g,h)$.
\begin{enumerate}
\item $(g_\infty,h_\infty)=\R$, $\lambda(a)>0$, and $u(t,\cdot)\to p$ locally uniformly in $\R$ as $t\to\infty$, where $p$ is the unique positive bounded continuous solution of
\begin{equation}\label{steady}
 d(J*p-p)+p(a-p)=0\quad\text{in }\R .
\end{equation}
This solution is $L$-periodic.
\item $(g_\infty,h_\infty)$ is bounded, $\lambda((g_\infty,h_\infty);a)\le0$, and $\|u(t,\cdot)\|_\infty\le C/t$ for $t>0$.
\end{enumerate}
Moreover, \textup{(i)} happens if and only if $\lambda((g(t),h(t));a)>0$ for some $t\ge0$.
\end{theorem}
\begin{proof}
\step{Step 1. If $\lambda((g(t_0),h(t_0));a)>0$ for some $t_0\ge0$, then $(g_\infty,h_\infty)=\R$.} By Lemma~\ref{lem:spectral}(ii) there is an interval $I'\Subset (g(t_0),h(t_0))$ with $\lambda(I';a)>0$. Suppose that $h_\infty<\infty$, and choose $\delta>0$ such that $\Jtail(2\delta)>0$ and $h_\infty-2\delta>g(t_0)$. Let $I$ be a bounded open interval containing $I'$ and $(h_\infty-2\delta,h_\infty-\delta)$ such that $I\Subset (g_\infty,h_\infty)$. Then $\overline I\subset (g(t_1),h(t_1))$ for some $t_1>t_0$, and $\lambda(I;a)>0$ by Lemma~\ref{lem:spectral}(ii). If $\phi$ is the corresponding eigenfunction with $\max\phi=1$ and $0<\varepsilon\le\lambda(I;a)$, then
\[
 A_I(\varepsilon\phi)-(\varepsilon\phi)^2=\varepsilon\phi\,[\lambda(I;a)-\varepsilon\phi]\ge0 .
\]
Taking $\varepsilon$ so small that $\varepsilon\phi\le u(t_1,\cdot)$ in $I$, we obtain $u(t,\cdot)\ge\varepsilon\phi\ge\varepsilon\min\phi>0$ in $I$ for $t\ge t_1$ by the comparison principle. Therefore
\[
 h'(t)\ge\mu\int_{h_\infty-2\delta}^{h_\infty-\delta}u(t,x)\Jtail(h(t)-x)\dd x\ge\mu\delta\varepsilon\,\Jtail(2\delta)\min\phi>0\quad\text{for }t\ge t_1 ,
\]
which contradicts $h_\infty<\infty$. Thus $h_\infty=\infty$, and $g_\infty=-\infty$ is proved in the same way.

\step{Step 2. If $\lambda((g(t),h(t));a)\le0$ for all $t\ge0$, then \textup{(ii)} holds.} We first show that $(g_\infty,h_\infty)$ is bounded. If $\lambda(a)>0$, then by Lemma~\ref{lem:spectral}(iii) we have $\lambda((-r,r);a)>0$ for some $r$. Since $a$ is $L$-periodic, every interval of length $2r+L$ contains an interval $(nL-r,nL+r)$ with $n\in\mathbb Z$, for which the principal eigenvalue is the same, and hence $h(t)-g(t)<2r+L$ for all $t$. If $\lambda(a)\le0$, let $\phi$ be the positive $L$-periodic eigenfunction and $Y(t):=\int_{g(t)}^{h(t)}\phi u\dd x$. Since $u$ vanishes at $x=g(t)$ and $x=h(t)$, we have
\[
\begin{aligned}
 Y'&=\int_{g(t)}^{h(t)}\phi\,[dJ*u+(a-d)u-u^2]\dd x\\
 &\le\lambda(a)Y-d\int_{g(t)}^{h(t)}u(t,x)\int_{\R\setminus(g(t),h(t))}J(x-y)\phi(y)\dd y\dd x
 \le-\frac{d\min\phi}\mu\,(h'-g'),
\end{aligned}
\]
and integration over $(0,t)$ shows that $h(t)-g(t)$ is bounded.

By continuity, $\lambda((g_\infty,h_\infty);a)\le0$. Let $\phi$ be the corresponding eigenfunction with $\max\phi=1$, and let $k'=-(\min\phi)k^2$ with $k(0)=\max\{1,\tau\|u_0\|_\infty\}/\min\phi$. Then $w:=k\phi$ satisfies
\[
 w_t-A_{(g_\infty,h_\infty)}w+w^2\ge k^2\phi\,(\phi-\min\phi)\ge0 ,
\]
and hence $u\le k\phi$ by the comparison principle, which gives $\|u(t,\cdot)\|_\infty\le k(t)\le(t\min\phi)^{-1}$.

\step{Step 3. If $(g_\infty,h_\infty)=\R$, then \textup{(i)} holds.} By Step 2 we have $\lambda((g(t),h(t));a)>0$ for some $t$, and hence $\lambda(a)>0$ by Lemma~\ref{lem:spectral}(iii). Moreover, $\lambda(I_n;a)>0$ with $I_n:=(-n,n)$ for all large $n\in\mathbb N$. Let $\phi_n$ be the corresponding positive eigenfunction. For small $\varepsilon>0$ the solution of $w_t=A_{I_n}w-w^2$ in $I_n$ with $w(0,\cdot)=\varepsilon\phi_n$ is nondecreasing in $t$ and bounded by $1$, and hence it converges to a function $p_n$ with $A_{I_n}p_n=p_n^2$ and $0<p_n\le1$. Solving this quadratic equation for $p_n$ we see that $p_n$ is continuous on $\overline I_n$, and thus the convergence is uniform by Dini's theorem.

Let $I'\subset I''$ be open intervals, where $I'$ is bounded and $I''$ may be unbounded, and let $p'$ and $p''$ be positive bounded continuous functions on $\overline{I'}$ and $\overline{I''}$ with $A_{I'}p'=(p')^2$ and $A_{I''}p''=(p'')^2$. Then
\begin{equation}\label{eq:pcompare}
 p'\le p''\quad\text{on }\overline{I'} .
\end{equation}
Indeed, let $k:=\max_{\overline{I'}}p'/p''$ be attained at $x$. If $k>1$, then $J*p'(x)\le kJ*p''(x)$, and the two equations at $x$ give
\[
 0=d\,[J*p'-kJ*p''](x)-(k^2-k)p''(x)^2<0 ,
\]
a contradiction.

By \eqref{eq:pcompare}, $p_n$ is nondecreasing in $n$, and its limit $p\in(0,1]$ is a continuous solution of \eqref{steady}. If $w$ is any nonnegative bounded continuous solution of \eqref{steady} with $w\not\equiv0$, then $w>0$ because $J(0)>0$, and \eqref{eq:pcompare} yields $w\ge p_n$ and hence $w\ge p$. Applying this to $w=p(\cdot\pm L)$ we see that $p$ is $L$-periodic, and in particular $\min p>0$. If $k'=-(\min p)k(k-1)$ and $k(0)>1$, then
\[
 (kp)_t-d(J*(kp)-kp)-kp(a-kp)=p\,k(k-1)(p-\min p)\ge0 .
\]
Taking $k(0)$ sufficiently large, we obtain $w\le k(t)p\to p$ as $t\to\infty$, and hence $w=p$. For the same reason $\limsup_{t\to\infty}(u-p)\le0$ uniformly in $\R$. On the other hand, for each large $n$ we have $\overline I_n\subset (g(t),h(t))$ for all large $t$, and the comparison with the solution starting from $\varepsilon\phi_n$ gives $\liminf_{t\to\infty}(u-p_n)\ge0$ uniformly in $I_n$. Since $p_n\to p$ locally uniformly by Dini's theorem, this proves (i).
\end{proof}

Theorem~\ref{th:dynamics} gives only an upper bound for the density when vanishing happens. We now find the exact decay rate, for which it is decisive whether the principal eigenvalue for $(g_\infty,h_\infty)$ is negative or zero. We put $D:=(g_\infty,h_\infty)$ and $\lambda:=\lambda(D;a)\le0$, and denote by $\phi$ the positive eigenfunction for $\lambda$ with $\int_D\phi^2\dd x=1$. Let
\begin{equation}\label{eq:vpm}
 \mu_+:=\mu\int_D\phi(x)\Jtail(h_\infty-x)\dd x,\quad \mu_-:=\mu\int_D\phi(x)\Jtail(x-g_\infty)\dd x .
\end{equation}
Both numbers are positive since $J(0)>0$. If $\lambda=0$, then $d-a>0$ on $\overline D$ by \eqref{eq:gap}, and we put
\begin{equation}\label{eq:Bdef}
 B:=\mu_+(d-a(h_\infty))\phi(h_\infty)^2+\mu_-(d-a(g_\infty))\phi(g_\infty)^2>0 .
\end{equation}
\begin{theorem}\label{th:decay}
Suppose that vanishing happens.
\begin{enumerate}
\item If $\lambda<0$, then there is a constant $c_0>0$ such that, as $t\to\infty$, $e^{-\lambda t}u(t,\cdot)\to c_0\phi$ locally uniformly in $D$, and
\[
\begin{aligned}
 &e^{-\lambda t}\big(\|u(t,\cdot)\|_\infty,\,h'(t),\,-g'(t)\big)\to c_0\big(\max_{\overline D}\phi,\,\mu_+,\,\mu_-\big),\\
 &e^{-\lambda t}\big(h_\infty-h(t),\,g(t)-g_\infty\big)\to\frac{c_0}{|\lambda|}(\mu_+,\mu_-).
\end{aligned}
\]
\item If $\lambda=0$, then, as $t\to\infty$, $t^2u(t,\cdot)\to(2/B)\phi$ locally uniformly in $D$, and
\[
\begin{aligned}
 &t^2\big(\|u(t,\cdot)\|_\infty,\,h'(t),\,-g'(t)\big)\to\frac2B\big(\max_{\overline D}\phi,\,\mu_+,\,\mu_-\big),\\
 &t\,\big(h_\infty-h(t),\,g(t)-g_\infty\big)\to\frac{2}{B}(\mu_+,\mu_-).
\end{aligned}
\]
\end{enumerate}
In both cases $\int_0^\infty\|u(t,\cdot)\|_1\dd t<\infty$.
\end{theorem}
\begin{proof}
By \eqref{eq:gap} we have $\lambda+d-a>0$ on $\overline D$, and $dJ*\phi=(\lambda+d-a)\phi$ in $D$. Since $u=0$ in $D\setminus (g(t),h(t))$, we have
\begin{equation}\label{eq:extended}
 u_t=A_Du-F,\quad F:=d\mathbf 1_{D\setminus(g(t),h(t))}J*u+u^2,
\end{equation}
in $D$, except at the time $t$ at which $x$ is reached by a free boundary. Let $Y(t):=\int_D\phi u(t,\cdot)\dd x$, $w:=u/Y$ and $\rho(t):=h_\infty-h(t)$. By the symmetry of $A_D$,
\begin{equation}\label{eq:Yeq}
 Y'=\lambda Y-\int_D\phi F\dd x .
\end{equation}

\step{Step 1. $w(t,\cdot)\to\phi$ in $L^1(D)$.} We first show that there are $C,\gamma>0$ such that
\begin{equation}\label{eq:gapestimate}
 \|e^{t(A_D-\lambda)}f\|_{L^1(D)}\le Ce^{-\gamma t}\|f\|_{L^1(D)}\quad\text{for }t\ge0\text{ and }f\in L^1(D)\text{ with }\int_D\phi f\dd x=0.
\end{equation}
The operator $e^{A_D-\lambda}$ is positive, and $\int_D\phi\,e^{A_D-\lambda}f\dd x=\int_D\phi f\dd x$. Since $A_Df+(d-\min_{\overline D}a)f=dJ*f+(a-\min_{\overline D}a)f$, the exponential series and Lemma~\ref{lem:lowerbound} yield $e^{A_D-\lambda}f\ge\delta\phi\int_D\phi f\dd x$ for some $\delta\in(0,1)$ and all $f\ge0$. If $\int_D\phi f\dd x=0$, then we apply this to the positive and the negative part of $f$ to obtain
\[
 \int_D\phi\,|e^{A_D-\lambda}f|\dd x\le\int_D\phi\,\Big(e^{A_D-\lambda}|f|-\delta\phi\int_D\phi|f|\dd y\Big)\dd x=(1-\delta)\int_D\phi|f|\dd x ,
\]
and since $\phi$ is bounded from above and from below by positive constants, \eqref{eq:gapestimate} follows by iteration.

Since $\|J*u\|_\infty\le\|J\|_\infty\|u\|_1\le CY$, we have
\begin{equation}\label{eq:FY}
 \|F(t)\|_1\le C\big(|D\setminus(g(t),h(t))|+\|u(t,\cdot)\|_\infty\big)Y(t)=o(1)Y(t)\quad\text{as }t\to\infty ,
\end{equation}
and hence $Y'/Y\to\lambda$ by \eqref{eq:Yeq}. Consequently, for a given $\varepsilon\in(0,\gamma)$ there is $T$ such that $e^{\lambda(t-s)}Y(s)\le e^{\varepsilon(t-s)}Y(t)$ for $t\ge s\ge T$. By \eqref{eq:extended} and \eqref{eq:Yeq},
\[
 u(t)-Y(t)\phi=e^{(t-T)A_D}\big(u(T)-Y(T)\phi\big)-\int_T^te^{(t-s)A_D}\Big(F(s)-\phi\int_D\phi F(s)\dd x\Big)\dd s ,
\]
and hence \eqref{eq:gapestimate} yields
\[
 \|w(t,\cdot)-\phi\|_{L^1(D)}\le Ce^{-(\gamma-\varepsilon)(t-T)}+C\int_T^te^{-(\gamma-\varepsilon)(t-s)}\frac{\|F(s)\|_1}{Y(s)}\dd s\to0 .
\]

\step{Step 2. Convergence of $h'/Y$ and of $w$.} By Step 1 and the boundary conditions,
\begin{equation}\label{eq:hY}
 h'/Y\to \mu_+,\quad -g'/Y\to \mu_- .
\end{equation}
As $h_\infty-g_\infty<\infty$, it follows by integration that $\int_0^\infty Y\dd t<\infty$, and that
\begin{equation}\label{eq:hZ}
 \frac{\rho(t)}{\int_t^\infty Y(s)\dd s}\to \mu_+,\quad \frac{g(t)-g_\infty}{\rho(t)}\to\frac{\mu_-}{\mu_+} .
\end{equation}
In particular, $\int_0^\infty\|u(t,\cdot)\|_1\dd t<\infty$. For $x\in D$ let $t_x\ge0$ be the first time with $x\in[g(t),h(t)]$. For $t>t_x$ we have
\[
 w_t+(d-a+u+Y'/Y)w=dJ*w ,
\]
where, as $t\to\infty$, $d-a+u+Y'/Y\to\lambda+d-a$ and $dJ*w\to dJ*\phi=(\lambda+d-a)\phi$ uniformly in $x$. Since $\lambda+d-a>0$ on $\overline D$ and $w(t_x,x)=0$ if $t_x>0$, we obtain by integration that $w$ is bounded for $t\ge 1$ and that
\begin{equation}\label{eq:wlayer}
 w(t,x)=\phi(x)\big(1-e^{-(\lambda+d-a(x))(t-t_x)}\big)+o(1)\quad\text{as }t\to\infty,\text{ uniformly for }x\in (g(t),h(t)) .
\end{equation}
Since $t_x$ is bounded on compact subsets of $D$, $w\to\phi$ locally uniformly in $D$ and $\|w(t,\cdot)\|_\infty\to\max_{\overline D}\phi$.

\step{Step 3. The behaviour of $Y$ and $\rho$.} Suppose first that $\lambda<0$. Since $Y'/Y\to\lambda$, $Y$ decays exponentially, $\int_t^\infty Y\dd s/Y(t)\to1/|\lambda|$ and hence $\rho/Y\to\mu_+/|\lambda|$. By \eqref{eq:FY}, \eqref{eq:hZ} and the boundedness of $w$ we have $|(e^{-\lambda t}Y)'|\le C(\rho+Y)e^{-\lambda t}Y$, and hence $e^{-\lambda t}Y$ converges to a positive constant $c_0$. In view of \eqref{eq:hY}, \eqref{eq:hZ} and Step 2, this proves (i).

Suppose now that $\lambda=0$. As $Y'/Y\to0$, we have $Y(t+s)/Y(t)\to1$ for every $s>0$, and thus $Y/\rho\to0$. By \eqref{eq:Yeq},
\[
 -Y'=dY\int_{D\setminus(g(t),h(t))}\phi\,(J*w)\dd x+Y^2\int_D\phi w^2\dd x ,
\]
where the last term is $O(Y^2)=o(Y\rho)$. The set $D\setminus (g(t),h(t))$ consists of two intervals of the lengths $g(t)-g_\infty$ and $\rho(t)$, which are related by \eqref{eq:hZ}, and $d\,\phi\,(J*w)\to(d-a)\phi^2$ uniformly. We therefore obtain
\[
 -Y'=\Big(\frac B{\mu_+}+o(1)\Big)Y\rho\quad\text{as }t\to\infty .
\]
Since $\rho'=-h'=-(\mu_++o(1))Y$, it follows that $\dd Y/\dd\rho=(B/\mu_+^2+o(1))\rho$, and integration yields $Y=\frac12(B/\mu_+^2+o(1))\rho^2$. Thus $-\rho'=\frac12(B/\mu_++o(1))\rho^2$, that is, $(1/\rho)'\to B/(2\mu_+)$. Hence $t\rho\to2\mu_+/B$ and $t^2Y\to2/B$, and (ii) follows from \eqref{eq:hY}, \eqref{eq:hZ} and Step 2.
\end{proof}

\subsection{The critical value}\label{sec:threshold}
We now consider the dependence of the long-time behaviour on $\tau$. Its monotonicity in $\tau$ follows from the comparison principle, and for the existence of the critical value we need the following two lemmas, which show that both spreading and vanishing with a negative principal eigenvalue are preserved under small perturbations of $\tau$ and $a$, and that the population range becomes arbitrarily large in a given time if $\tau$ is large.
\begin{lemma}\label{lem:local}
Let $a_n$ and $a$ be Lipschitz continuous periodic functions with $a_n\le1$ and $a\le1$, whose periods may be different, and suppose that $a_n\to a$ locally uniformly in $\R$ and $\tau_n\to\tau>0$ as $n\to\infty$. Let $(u_n,g_n,h_n)$ and $(u,g,h)$ be the corresponding solutions.
\begin{enumerate}
\item For every $t_1>0$ we have $(g_n,h_n)\to(g,h)$ and $\|u_n(t,\cdot)-u(t,\cdot)\|_1\to0$ uniformly for $t\in[0,t_1]$.
\item If $(g_\infty,h_\infty)=\R$, then $(g_n,h_n)$ expands to $\R$ as $t\to\infty$ for all large $n$.
\item If $(g_\infty,h_\infty)$ is bounded and $\lambda((g_\infty,h_\infty);a)<0$, then for all large $n$ the limit $(g_{n,\infty},h_{n,\infty})$ of $(g_n(t),h_n(t))$ as $t\to\infty$ is bounded and $\lambda((g_{n,\infty},h_{n,\infty});a_n)<0$. Moreover, $(g_{n,\infty},h_{n,\infty})\to(g_\infty,h_\infty)$ as $n\to\infty$.
\end{enumerate}
\end{lemma}
\begin{proof}
(i) By \eqref{eq:ubound} the functions $u_n$ are uniformly bounded, and $h_n'-g_n'\le\mu\int u_n\le C(h_n-g_n)$ shows that the intervals $(g_n(t),h_n(t))$, $t\le t_1$, are contained in a bounded interval $D$. We integrate the equations for $u_n$ and $u$ with respect to $t$ at each $x$, where the right-hand sides are replaced by zero as long as $x$ is not reached by the free boundaries. Their difference is bounded by a constant at those points which belong to only one of the two population ranges. As $\Jtail$ is bounded by $1$ and Lipschitz continuous, it follows that the sum $\|u_n(t,\cdot)-u(t,\cdot)\|_1+|g_n(t)-g(t)|+|h_n(t)-h(t)|$ does not exceed the integral of $C$ times this sum over $(0,t)$ plus
\[
 C|\tau_n-\tau|+C\max_{\overline D}|a_n-a| ,
\]
and the assertion follows from Gronwall's inequality.

(ii) By Theorem~\ref{th:dynamics}, $\lambda((g(t),h(t));a)>0$ for some $t$. It follows from (i) and Lemma~\ref{lem:spectral}(ii) that $\lambda((g_n(t),h_n(t));a_n)>0$ for all large $n$, which implies the conclusion.

(iii) Let $\delta>0$ be so small that $\lambda(D;a)<0$ for $D:=(g_\infty-\delta,h_\infty+\delta)$, let $\phi$ be the corresponding positive eigenfunction, and put $\varepsilon:=-\lambda(D;a)/2$. For all large $n$ we have $a_n\le a+\varepsilon$ on $\overline D$. Hence, as long as $(g_n(t),h_n(t))\subset D$, the function $Y_n(t):=\int_D\phi u_n(t,\cdot)\dd x$ satisfies $Y_n'\le-\varepsilon Y_n$, and for $t>T$
\begin{equation}\label{eq:smallexpansion}
 [h_n(t)-g_n(t)]-[h_n(T)-g_n(T)]\le\mu\int_T^t\|u_n(s,\cdot)\|_1\dd s\le\frac{\mu}{\varepsilon\min\phi}Y_n(T).
\end{equation}
Since $\int_D\phi u(T,\cdot)\dd x\to0$ as $T\to\infty$, we can choose $T$ so large that the right-hand side of \eqref{eq:smallexpansion} is less than $\delta/2$ for all large $n$, where we have used (i). Then $(g_n,h_n)$ cannot reach the boundary of $D$ after $T$, and thus $(g_{n,\infty},h_{n,\infty})\subset D$ and $\lambda((g_{n,\infty},h_{n,\infty});a_n)\le\lambda(D;a)+\varepsilon<0$. As $\delta$ is arbitrary and $(g_{n,\infty},h_{n,\infty})\supset(g_n(T),h_n(T))$, we also have $(g_{n,\infty},h_{n,\infty})\to(g_\infty,h_\infty)$.
\end{proof}
\begin{lemma}\label{lem:largetau}
For every bounded interval $D$ and every $t>0$, the population range at the time $t$ contains $D$ if $\tau$ is sufficiently large.
\end{lemma}
\begin{proof}
We denote the solution with the initial function $\tau u_0$ by $(u_\tau,g_\tau,h_\tau)$, which is monotone in $\tau$ by the comparison principle. If
\begin{equation}\label{eq:blowup}
 \int_0^tu_\tau(s,y)\dd s\to\infty\quad\text{as }\tau\to\infty\text{ for every }t>0 ,
\end{equation}
then $y$ belongs to the population range at the time $t$ for all large $\tau$, and thus it suffices to show that \eqref{eq:blowup} holds for every $y\in\R$.

For $y\in\R$ let $t_y=t_y(\tau)$ be the time at which $y$ is reached by the free boundaries, where $t_y=0$ if $y\in (g_0,h_0)$, and put $E(t):=\exp\int_{t_y}^t(u_\tau(s,y)+d+\max|a|)\dd s$ for $t\ge t_y$. It follows from the equation for $u_\tau$ that
\begin{equation}\label{eq:Psi}
 (u_\tau(t,y)E)_t\ge d\,E\int_{\R} J(y-z)u_\tau(t,z)\dd z\ge0,\quad E'\ge u_\tau(t,y)E .
\end{equation}
If $y\in (g_0,h_0)$, then $E'\ge u_\tau(0,y)=\tau u_0(y)$, and hence $E(t)\ge1+\tau u_0(y)t\to\infty$ as $\tau\to\infty$. Thus \eqref{eq:blowup} holds in $(g_0,h_0)$.

Suppose now that \eqref{eq:blowup} holds in $(x_1-\delta,x_1)$, where $0<\delta\le\varepsilon_0/2$ and $x_1\ge h_0$. We show that it also holds in $(x_1,x_1+\varepsilon_0/2)$. By monotone convergence, $\int_0^t\int_{x_1-\delta}^{x_1}u_\tau(s,z)\dd z\dd s\to\infty$ as $\tau\to\infty$ for every $t>0$. As long as $h_\tau(t)\le x_1+\varepsilon_0/2$, we have $h_\tau'\ge\mu\Jtail(\varepsilon_0)\int_{x_1-\delta}^{x_1}u_\tau\dd z$, where $\Jtail(\varepsilon_0)>0$. Consequently, for every $y\in(x_1,x_1+\varepsilon_0/2)$ we have $t_y\to0$ as $\tau\to\infty$ and
\[
 \mu\Jtail(\varepsilon_0)\int_0^{t_y}\int_{x_1-\delta}^{x_1}u_\tau(s,z)\dd z\dd s\le x_1+\varepsilon_0/2-h_0 .
\]
Hence $\int_{t_y}^t\int_{x_1-\delta}^{x_1}u_\tau\dd z\dd s\to\infty$ as $\tau\to\infty$ for every $t>0$. By \eqref{eq:Psi} and $E\ge1$,
\[
 E'(t)\ge\frac{dJ(0)}2\int_{t_y}^t\int_{x_1-\delta}^{x_1}u_\tau(s,z)\dd z\dd s\quad\text{for }t\ge t_y ,
\]
and hence $E(t)\to\infty$ as $\tau\to\infty$ for every $t>0$, that is, \eqref{eq:blowup} holds. Repeating this argument, and arguing in the same way at the left end, we see that \eqref{eq:blowup} holds for every $y\in\R$.
\end{proof}

\begin{theorem}\label{th:shift}
There is $\tau_a\in[0,\infty]$, depending on $a$, such that spreading happens if $\tau>\tau_a$ and vanishing happens if $0<\tau\le \tau_a$. Moreover, the following holds.
\begin{enumerate}
\item $\tau_a=0$ if and only if $\lambda((g_0,h_0);a)\ge0$, and $\tau_a=\infty$ if and only if $\lambda(a)\le0$.
\item If $\tau=\tau_a$, then $\lambda((g_\infty,h_\infty);a)=0$. If $0<\tau<\tau_a$, then $\lambda((g_\infty,h_\infty);a)<0$.
\end{enumerate}
\end{theorem}
\begin{proof}
By the comparison principle and Lemma~\ref{lem:local}(ii), the set of all $\tau>0$ for which spreading happens is an open interval $(\tau_a,\infty)$ or empty, in which case we put $\tau_a=\infty$. If $\lambda((g_0,h_0);a)\ge0$, then $\lambda((g(t),h(t));a)>0$ for $t>0$ by Lemma~\ref{lem:spectral}(ii), and spreading happens for every $\tau>0$ by Theorem~\ref{th:dynamics}. If $\lambda((g_0,h_0);a)<0$, then $\lambda(D;a)<0$ for some $D\Supset (g_0,h_0)$, and the argument leading to \eqref{eq:smallexpansion}, with $T=0$, shows that $(g(t),h(t))$ stays in $D$ if $\tau$ is sufficiently small. Thus $\tau_a>0$. If $\lambda(a)\le0$, then vanishing always happens by Theorem~\ref{th:dynamics}. If $\lambda(a)>0$, then $\lambda(D;a)>0$ for some bounded interval $D$, and Lemma~\ref{lem:largetau} implies that spreading happens for large $\tau$. This proves (i).

If $\tau=\tau_a\in(0,\infty)$, then vanishing happens and $\lambda((g_\infty,h_\infty);a)\le0$. If $\lambda((g_\infty,h_\infty);a)<0$, then vanishing also happens for slightly larger $\tau$ by Lemma~\ref{lem:local}(iii), which contradicts the definition of $\tau_a$. Hence $\lambda((g_\infty,h_\infty);a)=0$. Finally, let $0<\tau_1<\tau_a$ and choose $\tau_2>\tau_1$ with $\tau_2\le \tau_a$. We denote the corresponding solutions by $(u_i,g_i,h_i)$, $i=1,2$. By the comparison principle, $u_1\le u_2$ and $h_1\le h_2$, and hence
\[
 (h_2-h_1)'\ge\mu\int_{g_1}^{h_1}u_1(t,x)\,[\Jtail(h_2-x)-\Jtail(h_1-x)]\dd x\ge-\mu\|J\|_\infty\|u_1(t,\cdot)\|_1\,(h_2-h_1) .
\]
Since $(h_2-h_1)'(0)=\mu(\tau_2-\tau_1)\int_{g_0}^{h_0}u_0(x)\Jtail(h_0-x)\dd x>0$ and $\int_0^\infty\|u_1(t,\cdot)\|_1\dd t<\infty$ by Theorem~\ref{th:decay}, we conclude that $h_2-h_1$ is bounded from below by a positive constant for $t\ge1$. Therefore the interval $(g_\infty,h_\infty)$ for $\tau=\tau_1$ is a proper subset of that for $\tau=\tau_2$, for which the principal eigenvalue is not positive, and Lemma~\ref{lem:spectral}(ii) yields the last assertion.
\end{proof}
For $a=m_L$ we write $\tau_L:=\tau_{m_L}$. Then Theorem~\ref{intro:criteria} follows from Theorem~\ref{th:shift}, and all the assertions of Theorem~\ref{intro:basic} except those on the limits of $h(t)/t$ and $-g(t)/t$ follow from Theorems~\ref{th:dynamics} and~\ref{th:decay}. These limits are considered in Section~\ref{sec:fronts}, whereas in the next three sections we investigate how $\tau_L$ depends on $L$.

\section{Small and large periods}\label{sec:shape}
In Section~\ref{sec:dyn} the period $L$ was fixed. In this section we prove Theorem~\ref{intro:ends}, namely, that $\tau_L$ is continuous in $L$ and converges to $\tau_0$ as $L\to0$ and to $\tau_\infty$ as $L\to\infty$. To this end we put $q:=1/L$ and consider a family of problems with two parameters $\sigma\in[0,1]$ and $q$, which contains \eqref{fb} for $\sigma=1$ and the limiting problem \eqref{limit-model} for $\sigma=0$. The results of Section~\ref{sec:dyn} can then be applied to both problems at the same time. For the proof of Theorem~\ref{intro:ends} only $\sigma=0$ and $\sigma=1$ are needed, and the other values of $\sigma$ will be used in Sections~\ref{sec:regular} and~\ref{sec:zero} to compare $\tau_L$ with $\tau_0$.

\subsection{A family of problems containing the limiting problem}\label{sec:family}
Let $\X:=\T\cup\{*\}$, where $*$ is an additional isolated point, and for $\sigma\in[0,1]$ let $\nu_\sigma$ be the probability measure on $\X$ given by
\[
 \int_{\X}f(\eta)\dd\nu_\sigma(\eta)=\sigma f(*)+(1-\sigma)\int_0^1f(s)\dd s .
\]
For $q\ge0$ and $x\in\R$ we define
\begin{equation}\label{eq:aq}
 a_q(x,*):=m(qx),\quad a_q(x,s):=m(s)\ \text{ for }s\in\T ,
\end{equation}
and for functions $f(x,\eta)$ on $\R\times\X$ we write $\overline f(x):=\int_{\X}f(x,\eta)\dd\nu_\sigma(\eta)$. We consider the problem
\begin{equation}\label{eq:family}
 \left\{\begin{aligned}
 &u_t=dJ*\overline u+(a_q-d)u-u^2, &&t>0,\ g(t)<x<h(t),\ \eta\in\X,\\
 &u(t,x,\eta)=0,&&t>0,\ x\notin(g(t),h(t)),\ \eta\in\X,\\
 &h'(t)=\mu\int_{g(t)}^{h(t)}\overline u(t,x)\Jtail(h(t)-x)\dd x,&&t>0,\\
 &g'(t)=-\mu\int_{g(t)}^{h(t)}\overline u(t,x)\Jtail(x-g(t))\dd x,&&t>0,\\
 &g(0)=g_0,\quad h(0)=h_0,\quad u(0,x,\eta)=\tau u_0(x),&&g_0\le x\le h_0,\ \eta\in\X .
 \end{aligned}\right.
\end{equation}
If $\sigma=1$, then $\overline u=u(\cdot,\cdot,*)$ is the solution of \eqref{fb} for $L=1/q$, and for $q=0$ it is the solution of the problem with the constant growth rate $m(0)$. If $\sigma=0$, then $u(t,x,s)$ is the solution of \eqref{limit-model} for every $q$.

Since $f\mapsto\overline f$ is a positive linear operator, the existence and uniqueness of the solution of \eqref{eq:family} and the comparison principle are proved exactly as in \cite{cao}. Moreover, all the results in Section~\ref{sec:dyn} remain valid for \eqref{eq:family} with a fixed $\sigma$, where $J*f$ is replaced by $J*\overline f$, the integrals over $I$ of the density by integrals over $I\times\X$ with respect to $\dd x\dd\nu_\sigma$, and $L$ by $1/q$ or, if $\sigma=0$ or $q=0$, by any positive number. In fact, the proofs apply without change, where we only note the following. In the proof of \eqref{eq:gap}, the maximum is taken over $\overline I\times\operatorname{supp}\nu_\sigma$; if it is attained at $(x_0,\eta_0)$, then we take $f(x,\eta):=(a_q(x_0,\eta_0)-a_q(x,\eta)+\varepsilon)^{-1}$ for $|x-x_0|<\varepsilon_0$ and $\eta=*$ if $\eta_0=*$, and for $|x-x_0|<\varepsilon_0$ and $\eta\in\T$ if $\eta_0\in\T$, and $f(x,\eta):=0$ otherwise. In the proof of Lemma~\ref{lem:largetau}, we consider $E(t)$ for each $\eta\in\X$ and replace $u_\tau$ by $\overline u_\tau$ in \eqref{eq:blowup}. For a bounded open interval $I$ we denote the principal eigenvalue by
\begin{equation}\label{eq:lambdafamily}
 \lambda_{\sigma,q}(I):=\sup\Big\{\int_{I\times\X}f\,[dJ*\overline f+(a_q-d)f]\dd x\dd\nu_\sigma:\ \int_{I\times\X}f^2\dd x\dd\nu_\sigma=1\Big\},
\end{equation}
and by $\tau_{\sigma,q}\in[0,\infty]$ the critical value of $\tau$ in Theorem~\ref{th:shift}, so that
\begin{equation}\label{eq:Tsq}
 \tau_{1,q}=\tau_{1/q}\ \text{ for }q>0,\quad \tau_{1,0}=\tau_\infty,\quad \tau_{0,q}=:\tau_0\ \text{ for }q\ge0 .
\end{equation}

If $\sigma=0$, the principal eigenvalue can be computed. Let $\phi_I$ be a positive eigenfunction corresponding to the largest eigenvalue $\hat\lambda_I$ of the operator $f\mapsto\int_IJ(x-y)f(y)\dd y$. Then $\phi_I(x)/(z+d-m(s))$ with $z>1-d$ is an eigenfunction for the eigenvalue $z$ if and only if
\begin{equation}\label{eq:zeq}
 d\,\hat\lambda_I\int_0^1\frac{\dd s}{z+d-m(s)}=1 .
\end{equation}
Since $m$ is Lipschitz continuous, the integral tends to $\infty$ as $z\to1-d$, and therefore \eqref{eq:zeq} has exactly one solution $z>1-d$, which is equal to $\lambda_{0,q}(I)=:\lambda_0(I)$. In particular,
\begin{equation}\label{eq:sign}
 \lambda_0(I)>0\ \text{ if }d\le1,\quad\text{and}\quad \operatorname{sgn}\lambda_0(I)=\operatorname{sgn}\Big(d\,\hat\lambda_I\int_0^1\frac{\dd s}{d-m(s)}-1\Big)\ \text{ if }d>1 .
\end{equation}
By Lemma~\ref{lem:spectral} with $a\equiv1$ we have $\hat\lambda_I<1$, and $\hat\lambda_I$ is a continuous and strictly increasing function of $|I|$ which tends to $1$ as $|I|\to\infty$. Moreover, $\hat\lambda_I\le\|J\|_\infty|I|\to0$ as $|I|\to0$. Hence Theorem~\ref{th:shift}(i) shows that $\tau_0=0$ if $d\le1$, and that \eqref{eq:T0} holds if $d>1$. For $\sigma=0$ the solution at $(t,x,s)$ depends on $s$ only through $m(s)$, and thus $\overline u$, $g$ and $h$, and also $\tau_0$, depend on $m$ only through the distribution of its values.

\subsection{Continuity of the critical value}
We first show that the principal eigenvalue and the solution of \eqref{eq:family} converge to those of the limiting problem as $q\to\infty$. This is then used to prove the continuity of $\tau_{\sigma,q}$, from which Theorem~\ref{intro:ends} will follow.
\begin{lemma}\label{lem:average}
Let $q_n\to\infty$, $\sigma_n\in[0,1]$ and $\tau_n\to\tau>0$ as $n\to\infty$. Let $(u_n,g_n,h_n)$ be the solution of \eqref{eq:family} for $(\sigma_n,q_n,\tau_n)$, and $(v,G,H)$ the solution of \eqref{limit-model} for $\tau$.
\begin{enumerate}
\item If the intervals $I_n$ converge to a bounded open interval $I$, then $\lambda_{\sigma_n,q_n}(I_n)\to\lambda_0(I)$ as $n\to\infty$.
\item For every $t_1>0$ we have $(g_n,h_n)\to(G,H)$ uniformly in $[0,t_1]$ and
\[
 \int_{\R}|u_n(t,x,*)-v(t,x,q_nx)|\dd x+\int_{\R}\int_0^1|u_n(t,x,s)-v(t,x,s)|\dd s\dd x\to0
\]
uniformly in $[0,t_1]$ as $n\to\infty$.
\end{enumerate}
\end{lemma}
\begin{proof}
We shall use the following elementary fact. If $D$ is a bounded interval, then
\begin{equation}\label{eq:averaging}
 \int_Df(x,qx)\dd x-\int_D\int_0^1f(x,s)\dd s\dd x\to0\quad\text{as }q\to\infty
\end{equation}
uniformly in every uniformly bounded and equicontinuous family of functions $f$ on $\overline D\times\T$.
This is seen by dividing $D$ into intervals of length $1/q$ and replacing $f(x,\cdot)$ in each of them by its value at the left endpoint.

(i) Since $\lambda_{\sigma,q}(I)$ is nondecreasing in $I$ and $\lambda_0(I)$ is continuous in the endpoints of $I$, it suffices to consider the case $I_n=I$. Let $z:=\lambda_0(I)$ and $f_n(x,\eta):=\phi_I(x)/(z+d-a_{q_n}(x,\eta))$. By \eqref{eq:averaging} and \eqref{eq:zeq},
\[
 dJ*\overline{f_n}+(a_{q_n}-d-z)f_n=dJ*\overline{f_n}-\phi_I\to0
\]
uniformly in $I\times\X$. As $f_n$ is bounded from below by a positive constant, we have $|dJ*\overline{f_n}+(a_{q_n}-d-z)f_n|\le\varepsilon_nf_n$ with $\varepsilon_n\to0$. Multiplying this by the positive eigenfunction for $\lambda_{\sigma_n,q_n}(I)$ and integrating over $I\times\X$, we obtain $|\lambda_{\sigma_n,q_n}(I)-z|\le\varepsilon_n$.

(ii) We put $v_n(t,x,*):=v(t,x,q_nx)$ and $v_n(t,x,s):=v(t,x,s)$, so that $v_n$ satisfies the first equation in \eqref{eq:family} with $q=q_n$, where $J*\overline u$ is replaced by $J*\overline v$. The function $v$ is continuous, and hence uniformly continuous for $0\le t\le t_1$. It follows from \eqref{eq:averaging} that
\[
 J*(\overline{v_n}-\overline v)\to0,\quad \int_{G(t)}^{H(t)}(\overline{v_n}-\overline v)(t,x)\big(\Jtail(H(t)-x),\Jtail(x-G(t))\big)\dd x\to0
\]
uniformly in $x$ and in $t\in[0,t_1]$. Consequently, the argument in the proof of Lemma~\ref{lem:local}(i), applied to $u_n-v_n$, $g_n-G$ and $h_n-H$, yields the assertion.
\end{proof}
\begin{theorem}\label{th:continuity}
The function $\tau_{1,q}$ with values in $[0,\infty]$ is continuous in $q\in[0,\infty)$, and $\tau_{1,q}\to \tau_0$ as $q\to\infty$. If $d>1$, then $\tau_{\sigma,q}$ is continuous on $[0,1]\times[0,\infty)$, and $\tau_{\sigma,q}\to \tau_0$ as $q\to\infty$ uniformly in $\sigma\in[0,1]$.
\end{theorem}
If $d\le1$, then $\tau_{\sigma,q}=0$ for $\sigma<1$ by \eqref{eq:gap} and Theorem~\ref{th:shift}(i), and hence $\tau_{\sigma,q}$ is in general not continuous at $\sigma=1$.
\begin{proof}
Let $(\sigma_n,q_n)\to(\sigma,q)$, where $q=\infty$ is allowed and the problem for $(\sigma,\infty)$ is understood to be \eqref{limit-model}, and let $\sigma_n=1$ for all $n$ if $d\le1$. We denote by $\tau_*$ the critical value for $(\sigma,q)$. For a given $\tau$, the population ranges and the densities converge uniformly on bounded time intervals by Lemma~\ref{lem:average} if $q=\infty$, and by the proof of Lemma~\ref{lem:local}(i) if $q<\infty$, since $\nu_{\sigma_n}$ converges to $\nu_\sigma$.

If $\tau>\tau_*$, then spreading happens for $(\sigma,q)$, and hence there are $t>0$ and an interval $I\Subset (g(t),h(t))$ for which the principal eigenvalue for $(\sigma,q)$ is positive. The same is true for $(\sigma_n,q_n)$ and all large $n$ by Lemma~\ref{lem:average}(i) if $q=\infty$. If $q<\infty$, this is seen by inserting in \eqref{eq:lambdafamily} the eigenfunction for $(\sigma,q)$, which we extend by zero to those $\eta\in\X$ which do not belong to the support of $\nu_\sigma$. As $I$ is contained in the population range for $(\sigma_n,q_n)$ at the time $t$, we have $\tau_{\sigma_n,q_n}\le\tau$ for all large $n$.

If $0<\tau<\tau_*$, then by Theorem~\ref{th:shift}(ii) there is a bounded open interval $D\Supset(g_\infty,h_\infty)$, where $(g_\infty,h_\infty)$ belongs to the solution for $(\sigma,q)$, such that the principal eigenvalue $z$ on $D$ for $(\sigma,q)$ is negative. We claim that $\tau_{\sigma_n,q_n}\ge\tau$ for all large $n$. If $d\le1$, then $q<\infty$ since $\tau_0=0$, and as $\sigma_n=\sigma=1$, the claim is contained in Lemma~\ref{lem:local}(iii). Let $d>1$, let $\phi$ be the positive eigenfunction for $z$, and put
\[
 \phi_n(x,\eta):=\frac{dJ*\overline\phi(x)}{d-2\varepsilon-a_{q_n}(x,\eta)}\quad\text{for }(x,\eta)\in\overline D\times\X,\quad\text{where } 0<2\varepsilon\le\min\Big\{-z,\frac{d-1}2\Big\} .
\]
These functions are bounded from above and from below by positive constants independent of $n$. Since $\phi=dJ*\overline\phi/(z+d-a)$ with the growth rate $a$ for $(\sigma,q)$ and $z\le-2\varepsilon$, we have $dJ*\overline{\phi_n}\le dJ*\overline\phi+o(1)$ uniformly in $D$ as $n\to\infty$, where $\overline{\phi_n}$ is defined by $\nu_{\sigma_n}$, and where we have used \eqref{eq:averaging} if $q=\infty$. Therefore
\[
 dJ*\overline{\phi_n}+(a_{q_n}-d)\phi_n\le-2\varepsilon\phi_n+o(1)\le-\varepsilon\phi_n\quad\text{in }D\times\X
\]
for all large $n$. With $\phi_n$ in place of $\phi$, the proof of Lemma~\ref{lem:local}(iii) shows that the population range for $(\sigma_n,q_n)$ stays in $D$ if $n$ is sufficiently large, which proves the claim.

As $\tau$ is arbitrary, $\tau_{\sigma_n,q_n}\to \tau_*$.
\end{proof}

\begin{proof}[Proof of Theorem~\ref{intro:ends}]
The continuity of $\tau_L$ and its limits as $L\to0$ and as $L\to\infty$ follow from \eqref{eq:Tsq} and Theorem~\ref{th:continuity} with $\sigma=1$. The other assertions in (1) except those for $0<L\le h_0-g_0$ and (iii) have been proved in Section~\ref{sec:family}. If $0<d\le1$ and $0<L\le h_0-g_0$, then $[g_0,h_0]$ contains a point at which $m_L=1$, and hence $\lambda((g_0,h_0);m_L)>1-d\ge0$ by \eqref{eq:gap} and $\tau_L=0$ by Theorem~\ref{intro:criteria}. In (2), $\tau_\infty=\infty$ if and only if $m(0)\le0$ by Theorem~\ref{th:shift}(i), since $\lambda(a)=m(0)$ for $a\equiv m(0)$.

It remains to prove (1)(iii). Let $\overline m:=\int_0^1m\dd s$, and let $\tau_{\overline m}$ be the critical value for the constant growth rate $\overline m$. We may assume $\tau_{\overline m}<\infty$. Since $m$ is not constant, Jensen's inequality yields
\begin{equation}\label{eq:jensen}
 \int_0^1\frac{\dd s}{d-m(s)}>\frac 1{d-\overline m} .
\end{equation}
As $\tau_0>0$, it follows from \eqref{eq:T0} and \eqref{eq:jensen} that $d\hat\lambda_{(g_0,h_0)}<d-\overline m$, that is, $\tau_{\overline m}>0$. We now take $\tau=\tau_{\overline m}$, and denote by $(w,g,h)$ the solution for the constant growth rate $\overline m$, and by $(v,G,H)$ the solution of \eqref{limit-model}. We claim that
\begin{equation}\label{eq:covariance}
 \overline v_t\ge dJ*\overline v+(\overline m-d)\overline v-\overline v^2 .
\end{equation}
For fixed $x$ let $V(t,b)$ be the solution of $V_t=d(J*\overline v)(t,x)+(b-d)V-V^2$ with the same initial value as $v(t,x,s)$ at the time at which $x$ is reached by the free boundaries, so that $v(t,x,s)=V(t,m(s))$. Differentiating the equation with respect to $b\le1$ we have
\[
 (V_b)_t=(b-d-2V)V_b+V,\quad (1-V_b)_t=(b-d-2V)(1-V_b)+(d-b)+V ,
\]
and hence $0\le V_b\le1$. Thus both $v(t,x,s)$ and $m(s)-v(t,x,s)$ are nondecreasing functions of $m(s)$, and therefore $\int_0^1(m-v)v\dd s\ge(\overline m-\overline v)\,\overline v$, which proves \eqref{eq:covariance}.

It follows from \eqref{eq:covariance} and the comparison principle that $\overline v\ge w$ and $(G,H)\supset(g,h)$. By Theorem~\ref{th:shift}(ii), the limit $I$ of $(g(t),h(t))$ as $t\to\infty$ satisfies $d\hat\lambda_I=d-\overline m$. If $(G,H)$ remains bounded, then its limit $D\supset I$ satisfies $\hat\lambda_D\ge\hat\lambda_I$, and hence $\lambda_0(D)>0$ by \eqref{eq:jensen} and \eqref{eq:sign}, which contradicts Theorem~\ref{th:dynamics}. Hence spreading happens for \eqref{limit-model} when $\tau=\tau_{\overline m}$, and we conclude that $\tau_0<\tau_{\overline m}$.
\end{proof}

\section{The case of a real analytic function \texorpdfstring{$m$}{m}}\label{sec:analytic}
In Section~\ref{sec:shape} we considered small and large $L$. In this section we consider all $L>0$ under the assumptions of Theorem~\ref{intro:cosine}, and prove this theorem and the assertions in Remark~\ref{intro:remark}. In Section~\ref{sec:one} we prove Theorem~\ref{intro:cosine}(1) by comparing the solutions of \eqref{fb} for different $L$. For $d>1$ this is possible only if $\tau$ is large. For the proof of Theorem~\ref{intro:cosine}(2), where $\tau>0$ is arbitrary, we therefore study the function $L\mapsto\tau_L$ itself. In Section~\ref{sec:regular} we show that it is real analytic, which implies that $N(\tau)<\infty$ for $\tau\ne\tau_0$. In the remaining case $\tau=\tau_0$ the number of changes depends on the sign of $\tau_L-\tau_0$ for small $L$. For this reason we find the leading term of $\tau_L-\tau_0$ as $L\to0$ in Section~\ref{sec:zero}, and determine its sign in Section~\ref{sec:class}, which completes the proof.

\subsection{Proof of Theorem~\ref{intro:cosine}(1)}\label{sec:one}
We show that the long-time behaviour changes only once from spreading to vanishing as $L$ increases, if the growth rate increases from a point of the initial range in both directions and if either $d\le1$ or $\tau$ is large. Here $m$ is not required to be even or analytic.
\begin{theorem}\label{th:well}
Suppose that $g_0<0<h_0$ and that for some $s_\pm>0$ the function $m$ is strictly decreasing in $[-s_-,0]$ and strictly increasing in $[0,s_+]$.
\begin{enumerate}
\item Let $0<d\le1$ and $m(s_+)=m(-s_-)=1$. Then $\tau_L$ is finite and nondecreasing in $L\in(0,\infty)$, and it is strictly increasing where it is positive. If $m(0)\le0$, then for every $\tau>0$ there is $L_c(\tau)\in(0,\infty)$ such that $\tau_L<\tau$ for $0<L<L_c(\tau)$, $\tau_L=\tau$ for $L=L_c(\tau)$ and $\tau_L>\tau$ for $L>L_c(\tau)$. In particular, $\mathcal S_\tau=(0,L_c(\tau))$.
\item Let $d>1$, $m(0)\le0<\min\{m(s_+),m(-s_-)\}$ and $\int_0^1m(s)\dd s\ge0$. Then, for all sufficiently large $\tau$, there is $L_c(\tau)\in(0,\infty)$ with the properties in \textup{(i)}.
\end{enumerate}
In both cases, $L_c(\tau)$ is continuous and strictly increasing in $\tau$, and $L_c(\tau)\to\infty$ as $\tau\to\infty$.
\end{theorem}
\begin{proof}
We first show the following. Let $0<L_1<L_2$ and $0<\tau<\infty$ with $\tau\le \tau_{L_1}$, and let $(g_\infty,h_\infty)$ belong to the solution of \eqref{fb} for $L=L_1$. Then
\begin{equation}\label{eq:wellcompare}
 (g_\infty,h_\infty)\subset(-s_-L_1,s_+L_1)\quad\text{implies}\quad \tau<\tau_{L_2} .
\end{equation}
In fact, for $x\in (g_\infty,h_\infty)\setminus\{0\}$ we have $m_{L_2}(x)=m(x/L_2)<m(x/L_1)=m_{L_1}(x)$ by the monotonicity of $m$. Therefore the population range for $L=L_2$ stays in $(g_\infty,h_\infty)$ by the comparison principle, and its limit $(\tilde g_\infty,\tilde h_\infty)$ satisfies
\[
 \lambda((\tilde g_\infty,\tilde h_\infty);m_{L_2})\le\lambda((g_\infty,h_\infty);m_{L_2})<\lambda((g_\infty,h_\infty);m_{L_1})\le0
\]
by Lemma~\ref{lem:spectral}(ii). By Theorem~\ref{intro:criteria}, this means $\tau<\tau_{L_2}$.

(i) By \eqref{eq:gap} and its analogue for periodic functions, $\lambda(m_L)>1-d\ge0$, and hence $\tau_L<\infty$ for every $L>0$. If $0<\tau\le \tau_{L_1}$, then $\lambda((g_\infty,h_\infty);m_{L_1})\le0$ and \eqref{eq:gap} yield $\max_{[g_\infty,h_\infty]}m_{L_1}<d\le1$. Since $m_{L_1}=1$ at $x=s_+L_1$ and $x=-s_-L_1$, and $0\in (g_\infty,h_\infty)$, the condition in \eqref{eq:wellcompare} is satisfied. Taking $\tau=\tau_{L_1}$ if this number is positive, we obtain $\tau_{L_1}<\tau_{L_2}$, which proves the assertions on the monotonicity. If $m(0)\le0$, then $\tau_\infty=\infty$ by Theorem~\ref{th:shift}(i), and $\tau_0=0$. By Theorem~\ref{intro:ends}, $\tau_L$ is continuous, $\tau_L\to0$ as $L\to0$ and $\tau_L\to\infty$ as $L\to\infty$. Hence the equation $\tau_L=\tau$ has exactly one solution $L=L_c(\tau)$, which has the required properties.

(ii) Since $m$ is not constant, \eqref{eq:jensen} and \eqref{eq:T0} give $\tau_0<\infty$. Taking a constant function, which is not an eigenfunction, in the quadratic form of the operator in Lemma~\ref{lem:spectral}(iii) with $a=m_L$, we see that $\lambda(m_L)>\int_0^1m\dd s\ge0$ and thus $\tau_L<\infty$ for every $L>0$. There are $\varepsilon,\delta>0$ such that $m\ge\varepsilon$ in $(s_+-\delta,s_+)$ and in $(-s_-,-s_-+\delta)$. If $I$ contains one of the intervals $(s_+L-\delta L,s_+L)$ and $(-s_-L,-s_-L+\delta L)$, then
\[
 \lambda(I;m_L)\ge\varepsilon-d+d\hat\lambda_{(0,L\delta)} ,
\]
where the right-hand side is positive for $L\ge L_0$ if $L_0$ is sufficiently large. Therefore, if $L_1\ge L_0$ and $\tau\le \tau_{L_1}$, the condition in \eqref{eq:wellcompare} is satisfied, and as in (i) we find that $\tau_L$ is nondecreasing in $[L_0,\infty)$ and strictly increasing where it is positive. Moreover, $\tau_L\to \tau_\infty=\infty$ as $L\to\infty$ since $m(0)\le0$, and $\tau_L$ is bounded in $[0,L_0]$ by Theorem~\ref{intro:ends}. For $\tau>\max_{0\le L\le L_0}\tau_L$ the equation $\tau_L=\tau$ again has exactly one solution in $(0,\infty)$, and it has the required properties. The properties of $L_c$ follow from those of $\tau_L$.
\end{proof}

We next consider the case where $m$ attains its maximum at $0$, as in Theorem~\ref{intro:cosine}(1)(ii).
\begin{corollary}\label{co:decreasing}
Suppose that $g_0<0<h_0$, $m(0)=1$ and $\int_0^1m(s)\dd s\ge0$. If $0<d\le1$, then $\tau_L=0$ for all $L>0$. If $d>1$, then $\tau_L$ is bounded for $0<L<\infty$. Thus $\mathcal S_\tau=(0,\infty)$ for every $\tau>0$ in the former case and for all sufficiently large $\tau$ in the latter case.
\end{corollary}
\begin{proof}
If $d\le1$, then $\lambda((g_0,h_0);m_L)>m_L(0)-d=1-d\ge0$ by \eqref{eq:gap}. Let $d>1$. If $m$ is constant, then $m\equiv1$ and $\tau_L$ is a finite constant. Otherwise, $\tau_L<\infty$ for $0\le L<\infty$ as in the proof of Theorem~\ref{th:well}(ii), and $\tau_\infty<\infty$ by Theorem~\ref{th:shift}(i) since $m(0)=1>0$. Hence $\tau_L$ is bounded by Theorem~\ref{intro:ends}.
\end{proof}

Theorem~\ref{intro:cosine}(1)(i) follows from Theorem~\ref{th:well} with $s_\pm=1/2$, and Theorem~\ref{intro:cosine}(1)(ii) follows from Corollary~\ref{co:decreasing}.

\subsection{The regularity of the critical value}\label{sec:regular}
We now begin with the proof of Theorem~\ref{intro:cosine}(2). In this subsection we suppose that $d>1$ and that the data are symmetric, that is,
\begin{equation}\label{eq:symmetric}
 m\ \text{is even},\quad h_0=-g_0,\quad u_0\ \text{is even},\quad J(x)=j(|x|)\ \text{ with } j\in C^1([0,\infty)).
\end{equation}
Then the solution of \eqref{eq:family} is even in $x$, and its population range is $(-h(t),h(t))$. We prove that $\tau_{\sigma,q}$ is as smooth as $m$ and $j$ in the set where it is positive and finite, and compute its derivatives. For $\sigma=1$ this yields the regularity of $\tau_L$, while the derivative with respect to $\sigma$ will be used in Section~\ref{sec:zero}. The difficulty is that $\tau_{\sigma,q}$ is determined by the behaviour of the solution as $t\to\infty$, where the solution for $\tau=\tau_{\sigma,q}$ decays only algebraically, and that the density is not differentiable with respect to the parameters at the points where the free boundary passes. The latter is avoided if the half-length of the population range is used as the independent variable instead of $t$.

We write
\[
 \langle f,g\rangle:=\int_{\R\times\X}fg\,\dd x\dd\nu_\sigma,\quad \|f\|_1:=\int_{\R\times\X}|f|\dd x\dd\nu_\sigma,\quad
 J_r(x):=\frac\mu2\,\big[\Jtail(r-x)+\Jtail(r+x)\big]
\]
for functions $f$, $g$ on $\R\times\X$ and for $r>0$. Since $u$ is even, the free boundary conditions in \eqref{eq:family} become
\begin{equation}\label{eq:hflux}
 h'(t)=\int_{\R}J_{h(t)}\overline u(t,\cdot)\dd x .
\end{equation}
As $h'>0$, we can write $u(t,x,\eta)=U(h(t),x,\eta)$. Then \eqref{eq:family} is equivalent to $U(r,x,\eta)=0$ for $|x|\ge r$ and
\begin{equation}\label{eq:radius}
 \Big(\int_{\R}J_r\overline U\dd x\Big)U_r=dJ*\overline U+(a_q-d)U-U^2,\quad r>h_0,\ |x|<r,\ \eta\in\X ,
\end{equation}
with $U(h_0,x,\eta)=\tau u_0(x)$. For every $x$ this is an ordinary differential equation starting from $r=\max\{|x|,h_0\}$, and the interval in which $U$ is positive does not depend on the parameters.

\subsubsection{The solution for \texorpdfstring{$\tau=\tau_{\sigma,q}$}{the critical value}}
We fix $(\sigma,q)$ with $0<\tau_{\sigma,q}<\infty$ and take $\tau=\tau_{\sigma,q}$. Let $D:=(-h_\infty,h_\infty)$. Then $\lambda_{\sigma,q}(D)=0$ by Theorem~\ref{th:shift}(ii), and $\phi$ denotes the corresponding positive eigenfunction with $\langle \phi,\phi\rangle=1$, that is,
\begin{equation}\label{eq:peq}
 (d-a_q)\phi=dJ*\overline\phi\quad\text{in }\overline D\times\X .
\end{equation}
As in the proof of Theorem~\ref{th:decay}, let $\rho(t):=h_\infty-h(t)$, $Y:=\langle \phi,u\rangle$ and $w:=u/Y$. By symmetry, the numbers in \eqref{eq:vpm} and \eqref{eq:Bdef} are now $\mu_+=\mu_-$ and $B$, where
\begin{equation}\label{eq:beta}
 \mu_+:=\int_DJ_{h_\infty}\overline\phi\dd x,\quad B:=2\mu_+\int_{\X}(d-a_q(h_\infty,\eta))\phi(h_\infty,\eta)^2\dd\nu_\sigma(\eta) .
\end{equation}
The next lemma makes the statements in Theorem~\ref{th:decay}(ii) more precise.
\begin{lemma}\label{lem:critical}
There is a constant $C>1$ such that for $t\ge0$
\begin{gather}
 \frac1{C(1+t)}\le\rho\le\frac C{1+t},\quad \frac{\rho^2}C\le Y\le C\rho^2,\quad \frac YC\le h'\le CY,\quad \|u(t,\cdot)\|_\infty\le CY,\label{eq:rates}\\
 \|w-\phi\|_1\le C\rho,\quad \|w_t\|_1\le C\rho^2,\quad \Big|\frac{Y'}{h'}+\frac{B\rho}{\mu_+^2}\Big|\le C\rho^2 .\label{eq:rates2}
\end{gather}
\end{lemma}
\begin{proof}
By Theorem~\ref{th:decay}(ii) we have \eqref{eq:rates}, and $w$ is bounded. As in the proof of that theorem, with $f:=d\mathbf 1_{\{h(t)\le|x|<h_\infty\}}J*\overline w+Yw^2$, the function $z:=w-\phi=w-\phi\langle \phi,w\rangle$ satisfies
\begin{equation}\label{eq:zeqn}
 z_t=dJ*\overline z+(a_q-d)z-f+\phi\langle \phi,f\rangle-\frac{Y'}Yz,\quad \frac{Y'}Y=-\langle \phi,f\rangle,
\end{equation}
where $\|f\|_1\le C\rho$. By \eqref{eq:gapestimate},
\[
 \|z(t)\|_1\le Ce^{-\gamma t}+C\int_0^te^{-\gamma(t-l)}\rho(l)\,(1+\|z(l)\|_1)\dd l ,
\]
and hence $\|z\|_1\le C\rho$ since $\rho$ satisfies \eqref{eq:rates}. For small $\varepsilon>0$ we have
\[
 \|f(t+\varepsilon)-f(t)\|_1\le C[h(t+\varepsilon)-h(t)]+C|Y(t+\varepsilon)-Y(t)|+C\rho(t)\|z(t+\varepsilon)-z(t)\|_1 ,
\]
where the first two terms do not exceed $C\varepsilon\rho(t)^2$. Applying \eqref{eq:gapestimate} to the equation for $z(t+\varepsilon)-z(t)$, we obtain in the same way $\|z(t+\varepsilon)-z(t)\|_1\le C\varepsilon\rho(t)^2$, which proves the second estimate in \eqref{eq:rates2}. Finally, by \eqref{eq:peq} the function $\phi$ is Lipschitz continuous in $x$, and $J*\overline w=J*\overline\phi+O(\rho)$. Hence
\[
 -\frac{Y'}Y=d\int_{\{h(t)\le|x|<h_\infty\}\times\X}\phi\,(J*\overline w)\dd x\dd\nu_\sigma+O(Y)=\frac{B\rho}{\mu_+}+O(\rho^2),\quad
 \frac{h'}Y=\int_{\R}J_h\overline w\dd x=\mu_++O(\rho),
\]
and the last estimate in \eqref{eq:rates2} follows.
\end{proof}

\subsubsection{The linearised problem and its adjoint}
To find the derivatives of $\tau_{\sigma,q}$, we have to know how small changes of the density at a given time influence the solution as $t\to\infty$. We linearise \eqref{eq:radius} at the solution for $\tau=\tau_{\sigma,q}$ with $r$ fixed, and write the result in terms of $t$. For $t_1\ge0$ this leads to
\begin{equation}\label{eq:lin}
 \left\{\begin{aligned}
 &\omega_t=dJ*\overline\omega-(d-a_q+2u)\omega-\frac1{h'}\Big(\int_{\R}J_h\overline\omega\dd x\Big)u_t+f,&&t>t_1,\ |x|<h(t),\ \eta\in\X,\\
 &\omega=0,&&t>t_1,\ |x|\ge h(t),\ \eta\in\X,
 \end{aligned}\right.
\end{equation}
with $\omega(t_1,\cdot)=\omega_1$, where $\omega_1$ and $f(t,\cdot)$ vanish for $|x|\ge h(t_1)$ and $|x|\ge h(t)$, respectively.
\begin{lemma}\label{lem:linear}
Suppose that $\omega_1\in L^1(\R\times\X)$ and $\int_{t_1}^\infty\|f(t,\cdot)\|_1\dd t<\infty$. Then $\lim_{t\to\infty}\langle \phi,\omega(t,\cdot)\rangle$ exists, and for $t\ge t_1$
\begin{equation}\label{eq:limitclose}
\begin{gathered}
 \|\omega(t,\cdot)\|_1\le C\|\omega_1\|_1+C\int_{t_1}^\infty\|f(l,\cdot)\|_1\dd l,\\
 \Big|\lim_{t\to\infty}\langle \phi,\omega(t,\cdot)\rangle-\langle \phi,\omega_1\rangle\Big|\le C\rho(t_1)\|\omega_1\|_1+C\int_{t_1}^\infty\|f(l,\cdot)\|_1\dd l ,
\end{gathered}
\end{equation}
where $C$ does not depend on $t_1$, $\omega_1$ and $f$.
\end{lemma}
\begin{proof}
Let $y:=\langle \phi,\omega\rangle$ and $\omega^\perp:=\omega-y\phi$. We take the product of \eqref{eq:lin} with $\phi$, where we use \eqref{eq:peq} and $\omega=0$ for $|x|\ge h(t)$, to obtain
\[
 y'=-d\int_{\{h(t)\le|x|<h_\infty\}\times\X}\phi\,(J*\overline\omega)\dd x\dd\nu_\sigma-2\langle \phi,u\omega\rangle-\frac{Y'}{h'}\int_{\R}J_h\overline\omega\dd x+\langle \phi,f\rangle .
\]
By Lemma~\ref{lem:critical}, the first term on the right-hand side is equal to $-B\rho y/\mu_++O(\rho^2|y|+\rho\|\omega^\perp\|_1)$, the second one is $O(\rho^2\|\omega\|_1)$, and the third one is equal to
\[
 \Big(\frac{B\rho}{\mu_+^2}+O(\rho^2)\Big)\big(\mu_+y+O(\rho|y|+\|\omega^\perp\|_1)\big)=\frac{B\rho y}{\mu_+}+O(\rho^2|y|+\rho\|\omega^\perp\|_1) .
\]
Thus the terms of order $\rho$ cancel, and
\begin{equation}\label{eq:ycancel}
 |y'|\le C\big(\rho^2|y|+\rho\|\omega^\perp\|_1+\|f\|_1\big).
\end{equation}
Since $u_t=Y'w+Yw_t$, Lemma~\ref{lem:critical} gives $\|u_t\|_1\le C\rho h'$, and hence $\omega^\perp$ satisfies the equation $\omega^\perp_t=dJ*\overline{\omega^\perp}+(a_q-d)\omega^\perp+f_1-\phi\langle \phi,f_1\rangle$ in $D\times\X$ with $\|f_1\|_1\le C\rho\|\omega\|_1+\|f\|_1$. By \eqref{eq:gapestimate},
\begin{equation}\label{eq:omegaperp}
 \|\omega^\perp(t)\|_1\le Ce^{-\gamma(t-t_1)}\|\omega_1\|_1+C\int_{t_1}^te^{-\gamma(t-l)}\big(\rho\|\omega\|_1+\|f\|_1\big)(l)\dd l .
\end{equation}
By \eqref{eq:rates}, $\int_{t_1}^\infty\rho^2\dd t\le C\rho(t_1)$. Multiplying \eqref{eq:omegaperp} by $\rho$ and integrating we find that
\[
 \int_{t_1}^\infty\rho\|\omega^\perp\|_1\dd t\le C\rho(t_1)\|\omega_1\|_1+C\int_{t_1}^\infty\big(\rho^2\|\omega\|_1+\rho\|f\|_1\big)\dd t .
\]
The assertions follow from this, \eqref{eq:ycancel} and Gronwall's inequality.
\end{proof}
By Lemma~\ref{lem:linear}, for $f=0$ the limit of $\langle \phi,\omega\rangle$ is a bounded linear functional of $\omega_1\in L^1((-h(t_1),h(t_1))\times\X;\dd x\dd\nu_\sigma)$, which can be represented by a bounded function $W(t_1,\cdot)$. In the general case Duhamel's principle yields
\begin{equation}\label{eq:adjoint}
 \lim_{t\to\infty}\langle \phi,\omega(t,\cdot)\rangle=\langle W(t_1,\cdot),\omega_1\rangle+\int_{t_1}^\infty\langle W(t,\cdot),f(t,\cdot)\rangle\dd t .
\end{equation}
The function $W$ is a solution of the adjoint problem, and it has the following properties.
\begin{lemma}\label{lem:adjoint}
The function $W$ can be extended to a continuous and positive function on $[0,\infty)\times\overline D\times\X$ which is Lipschitz continuous in $t$ and satisfies, for almost all $t>0$,
\begin{equation}\label{eq:Weq}
 W_t=(d-a_q+2u)W-Z,\quad Z(t,x):=d\int_{-h(t)}^{h(t)}J(x-y)\overline W(t,y)\dd y+\zeta(t)J_{h(t)}(x),\quad \zeta:=-\frac1{h'}\langle W,u_t\rangle .
\end{equation}
Moreover, $\zeta\ge0$, $Z(t,x)>0$ for $|x|\le h(t)$,
\begin{equation}\label{eq:zetaeq}
 \zeta'=-\big[2d\,\overline W(t,h(t))-\mu\zeta\big]\,(J*\overline u)(t,h(t)),
\end{equation}
and there is a constant $C$ such that in $[0,\infty)\times\overline D\times\X$
\begin{equation}\label{eq:Wrates}
 |W-\phi|\le C\rho,\quad |W_t|\le C\rho^2,\quad \Big|\zeta-\frac{B\rho}{\mu_+^2}\Big|\le C\rho^2 .
\end{equation}
\end{lemma}
\begin{proof}
\step{Step 1. The equation for $W$.} By \eqref{eq:adjoint}, $\langle W(t,\cdot),\omega(t,\cdot)\rangle$ is constant in $t$ for every solution of \eqref{eq:lin} with $f=0$. It follows that $W$ is Lipschitz continuous in $t$, and differentiating with respect to $t$ and using the symmetry of $J$ we see that \eqref{eq:Weq} holds for $|x|<h(t)$. As $W$ is bounded and $d-a_q\ge d-1>0$, integration of \eqref{eq:Weq} yields
\begin{equation}\label{eq:Wformula}
 W(t,x,\eta)=\int_t^\infty\exp\Big(-\int_t^l(d-a_q+2u)(l',x,\eta)\dd l'\Big)Z(l,x)\dd l .
\end{equation}
Since $Z(l,x)$ is defined by \eqref{eq:Weq} for all $x\in\overline D$, we may use \eqref{eq:Wformula} to define $W$ in $[0,\infty)\times\overline D\times\X$, and then \eqref{eq:Weq} holds there.

\step{Step 2. $W>0$ and $\zeta\ge0$.} Note that, on every bounded interval of $r$, the solution of \eqref{eq:radius} depends smoothly on its initial values with respect to the maximum norm. Let $\omega_1\ge0$ be a continuous function with compact support in $(-h(t_1),h(t_1))\times\X$, and let $u^\varepsilon$ be the density of the solution which starts at the time $t_1$ from the range $(-h(t_1),h(t_1))$ and the density $u(t_1,\cdot)+\varepsilon\omega_1$. For $t>t_1$ let $t^\varepsilon$ be the time at which its range is equal to $(-h(t),h(t))$. By the comparison principle, $t^\varepsilon\le t$ and
\[
 \langle \phi,u^\varepsilon(t^\varepsilon,\cdot)\rangle\ge\langle \phi,u(t^\varepsilon,\cdot)\rangle=Y(t^\varepsilon)\ge Y(t)=\langle \phi,u(t,\cdot)\rangle ,
\]
since $Y'<0$ by \eqref{eq:zeqn}. Dividing by $\varepsilon$ and letting $\varepsilon\to0$ we have $\langle \phi,\omega(t,\cdot)\rangle\ge0$ for the solution of \eqref{eq:lin} with $f=0$. As $t\to\infty$, this gives $\langle W(t_1,\cdot),\omega_1\rangle\ge0$, and hence $W\ge0$. If we take instead the solution which starts at the time $t_1$ from the range $(-h(t_1),h(t_1))$ and the density $u(t_1+\varepsilon,\cdot)$ in this interval, then by comparison with $u(\cdot+\varepsilon,\cdot)$, for which it is not necessary that the density vanishes at $x=\pm h(t_1)$, its range is equal to $(-h(t),h(t))$ at a time $t^\varepsilon\ge t-\varepsilon$, and $\langle \phi,u^\varepsilon(t^\varepsilon,\cdot)\rangle\le Y(t^\varepsilon+\varepsilon)\le Y(t)$. It follows in the same way that $\langle W(t_1,\cdot),u_t(t_1,\cdot)\rangle\le0$, that is, $\zeta\ge0$. By \eqref{eq:limitclose}, $|W-\phi|\le C\rho$ in $(-h(t),h(t))\times\X$, and thus $W>0$ for all large $t$. Hence $Z(t,\cdot)>0$ in $\overline D$ for all large $t$, and \eqref{eq:Wformula} shows that $W>0$ for all $t\ge0$, which in turn yields $Z(t,x)>0$ for $|x|\le h(t)$.

\step{Step 3. The first and the last estimates in \eqref{eq:Wrates}.} By Lemma~\ref{lem:critical}, $\|u_t\|_1\le C\rho h'$ and
\[
 \zeta=-\frac{Y'}{h'}-\frac1{h'}\langle W-\phi,u_t\rangle=\frac{B\rho}{\mu_+^2}+O(\rho^2) .
\]
Therefore $Z=dJ*\overline\phi+O(\rho)=(d-a_q)\phi+O(\rho)$, and \eqref{eq:Wformula} yields $|W-\phi|\le C\rho$ in $\overline D\times\X$.

\step{Step 4. The equation \eqref{eq:zetaeq}.} Since $u=0$ at $x=\pm h(t)$, the limit of $u_t$ as $|x|\to h(t)$ from inside is $d(J*\overline u)(t,h(t))$. By \eqref{eq:Weq},
\[
 \begin{aligned}
 \frac{\dd}{\dd t}\langle W,u_t\rangle&=\langle W_t,u_t\rangle+\langle W,dJ*\overline{u_t}-(d-a_q+2u)u_t\rangle+2dh'\,\overline W(t,h)(J*\overline u)(t,h)\\
 &=-\zeta\int_{\R}J_h\overline{u_t}\dd x+2dh'\,\overline W(t,h)(J*\overline u)(t,h) ,
 \end{aligned}
\]
and by \eqref{eq:hflux}, $h''=\int J_h\overline{u_t}\dd x-\mu h'(J*\overline u)(t,h)$. Since $\langle W,u_t\rangle=-\zeta h'$, this proves \eqref{eq:zetaeq}. In particular, $|\zeta'|\le CY\le C\rho^2$.

\step{Step 5. The second estimate in \eqref{eq:Wrates}.} By \eqref{eq:Weq} and Step 3, $|W_t|\le C\rho$. Moreover, by \eqref{eq:peq} and the symmetry of $J$,
\[
 \begin{aligned}
 \langle \phi,W_t\rangle&=d\int_{\{h(t)\le|x|<h_\infty\}\times\X}W\,(J*\overline\phi)\dd x\dd\nu_\sigma+2\langle \phi,uW\rangle-\zeta\int_DJ_h\overline\phi\dd x\\
 &=\frac{B\rho}{\mu_+}-\zeta \mu_++O(\rho^2)=O(\rho^2).
\end{aligned}
\]
On the other hand, differentiating \eqref{eq:Weq} and using $|u_t|+h'+|\zeta'|\le C\rho^2$ we obtain
\[
 -W_{tt}=A_DW_t+f,\quad |f|\le C\rho^2 ,
\]
where $A_DW_t=dJ*\overline{W_t}-(d-a_q)W_t$ in $D\times\X$, and the terms $dJ*(\mathbf 1_{\{h(t)\le|x|<h_\infty\}}\overline{W_t})$ and $2uW_t$ are included in $f$. By symmetry, \eqref{eq:gapestimate} also holds with the $L^1$ norm replaced by the $L^\infty$ norm. Hence
\[
 W_t(t)-\phi\langle \phi,W_t(t)\rangle=\int_t^\infty e^{(l-t)A_D}\big(f(l)-\phi\langle \phi,f(l)\rangle\big)\dd l
\]
is bounded by $C\rho(t)^2$, which completes the proof.
\end{proof}

\subsubsection{The derivatives of \texorpdfstring{$\tau_{\sigma,q}$}{the critical value}}\label{sec:smooth}
We can now state the main result of Section~\ref{sec:regular}. Let
\[
 \mathcal O:=\{(\sigma,q)\in[0,1]\times[0,\infty):\ 0<\tau_{\sigma,q}<\infty\} ,
\]
which is relatively open by Theorem~\ref{th:continuity}. For $(\sigma,q)\in\mathcal O$ we denote by $u$, $h$, $W$ and $Z$ the functions considered above, that is, those for the initial function $\tau_{\sigma,q}u_0$.
\begin{theorem}\label{th:regular}
Suppose that $d>1$, \eqref{eq:symmetric} holds and $m\in C^1(\R)$. Then $\tau_{\sigma,q}$ is of class $C^1$ in $\mathcal O$, and
\begin{align}
 \langle W(0,\cdot),u_0\rangle\,\frac{\partial\tau_{\sigma,q}}{\partial\sigma}&=-\int_0^\infty\int_{-h(t)}^{h(t)}Z(t,x)\Big[u(t,x,*)-\int_0^1u(t,x,s)\dd s\Big]\dd x\dd t,\label{eq:Tsigma}\\
 \langle W(0,\cdot),u_0\rangle\,\frac{\partial\tau_{\sigma,q}}{\partial q}&=-\sigma\int_0^\infty\int_{-h(t)}^{h(t)}xm'(qx)W(t,x,*)u(t,x,*)\dd x\dd t .\label{eq:Tq}
\end{align}
If $m$ is real analytic in $\R$ and $j$ is real analytic in $[0,\infty)$, then $\tau_{\sigma,q}$ is real analytic in $\mathcal O$, and the function $q\mapsto \tau_{1,|q|}$ is real analytic in $\{q\in\R:\ (1,|q|)\in\mathcal O\}$.
\end{theorem}
\begin{proof}
We fix $(\sigma,q)\in\mathcal O$ and consider parameters $(\tilde\sigma,\tilde q)$ close to $(\sigma,q)$. As $m$ is even, we may allow $\tilde q\in\R$, and as the measure $\nu_\sigma$ is linear in $\sigma$, we may also allow $\tilde\sigma$ to be slightly outside of $[0,1]$. For $(\sigma,q)$ and $\tau=\tau_{\sigma,q}$ we use the notation introduced above, that is, $u$, $h$, $h_\infty$, $\rho$, $\phi$, $Y$, $w$, $W$ and $Z$, and the corresponding quantities for $(\tilde\sigma,\tilde q)$ are marked by a tilde, where $\overline f$ and $\langle\cdot,\cdot\rangle$ are then defined by $\nu_{\tilde\sigma}$. In this proof we use the norms
\[
 \|f\|_1:=\int_{\R}\Big(|f(x,*)|+\int_0^1|f(x,s)|\dd s\Big)\dd x,\quad \|f\|_\infty:=\sup_{\R\times\X}|f| ,
\]
which do not depend on $\tilde\sigma$. We say that a function of the parameters is smooth if it is of class $C^1$ or real analytic, respectively, and use the fact that the implicit function theorem holds in both classes.

\step{Step 1. The zero of the principal eigenvalue.} For $(\tilde\sigma,\tilde q)$ close to $(\sigma,q)$ and $r$ close to $h_\infty$ the principal eigenvalue $\lambda_{\tilde\sigma,\tilde q}((-r,r))$ is simple, and it is smooth in $(\tilde\sigma,\tilde q,r)$, as one sees by using the variable $x/r$. By the symmetry of the operator, for the eigenfunctions $\phi_r$ and $\phi_{r'}$ for $(\sigma,q)$ on $(-r,r)$ and $(-r',r')$ with $r<r'$ we have
\[
 [\lambda_{\sigma,q}((-r',r'))-\lambda_{\sigma,q}((-r,r))]\langle \phi_r,\phi_{r'}\rangle=d\int_{\{r<|x|<r'\}\times\X}\phi_{r'}\,(J*\overline{\phi_r})\dd x\dd\nu_\sigma ,
\]
and hence $\partial_r\lambda_{\sigma,q}((-r,r))=B/\mu_+>0$ for $r=h_\infty$. Therefore the equation $\lambda_{\tilde\sigma,\tilde q}((-r,r))=0$ has a unique solution $r=\tilde h_\infty$ near $h_\infty$, which is a smooth function of $(\tilde\sigma,\tilde q)$. We denote by $\tilde\phi$ the corresponding positive eigenfunction with $\langle\tilde\phi,\tilde\phi\rangle=1$.

\step{Step 2. The transformation to a fixed interval.} Let $t_1>0$ be a large number, which will be chosen in Step 3, and put $r_1:=h(t_1)$. Let $S$ be the continuous and odd function on $[-h_\infty,h_\infty]$ which satisfies $S(y)=y$ for $0\le y\le r_1$ and $S(h_\infty)=\tilde h_\infty$, and which is affine in $[r_1,h_\infty]$, so that
\begin{equation}\label{eq:alpha}
 S'(y)=\frac{\tilde h_\infty-r_1}{h_\infty-r_1}\quad\text{for }r_1<y<h_\infty .
\end{equation}
It maps $(-h_\infty,h_\infty)$ onto $(-\tilde h_\infty,\tilde h_\infty)$. We use the variables $t\ge t_1$ and $y\in(-h_\infty,h_\infty)$, where $x=S(y)$ and the half-length of the population range is $r(t):=S(h(t))$, and we do not distinguish between a function of $x$ and the corresponding function of $y$, so that $\langle\cdot,\cdot\rangle$ and the convolution with $J$ contain the factor $S'(y)$. Let $\tilde{\mathcal L}f:=dJ*\overline f+(a_{\tilde q}-d)f-\tilde\phi\langle\tilde\phi,f\rangle$ in $(-\tilde h_\infty,\tilde h_\infty)$. If $U$ is a solution of \eqref{eq:radius} for $(\tilde\sigma,\tilde q)$ and $\tilde Y:=\langle\tilde\phi,U\rangle$, $\tilde w:=U/\tilde Y$, then \eqref{eq:radius} takes the form
\begin{equation}\label{eq:wYsystem}
 \tilde w_t=\Gamma\big[\tilde{\mathcal L}\tilde w+\tilde\phi-\tilde f+\langle\tilde\phi,\tilde f\rangle\tilde w\big],\quad \tilde Y'=-\Gamma\tilde Y\langle\tilde\phi,\tilde f\rangle ,
\end{equation}
where
\[
 \tilde f:=d\mathbf 1_{\{|y|>h(t)\}}J*\overline{\tilde w}+\tilde Y\tilde w^2,\quad \Gamma(t):=\frac{r'(t)}{\tilde Y\int J_r\overline{\tilde w}\dd x} .
\]
Conversely, let $\tilde w$ and $\tilde Y$ satisfy \eqref{eq:wYsystem} with $\langle\tilde\phi,\tilde w(t_1)\rangle=1$ and $\tilde w(t_1)=0$ for $|y|>r_1$. Then $\langle\tilde\phi,\tilde w\rangle=1$ for $t\ge t_1$, since $\langle\tilde\phi,\tilde w\rangle'=\Gamma(1-\langle\tilde\phi,\tilde f\rangle)(1-\langle\tilde\phi,\tilde w\rangle)$, and hence $\tilde w=0$ for $|y|>h(t)$, and $U:=\tilde Y\tilde w$ is a solution of \eqref{eq:radius}. If in addition $\tilde Y(t)\to0$ as $t\to\infty$, then $U\to0$ as $r\to\tilde h_\infty$, and thus the population range of the solution of \eqref{eq:family} starting from the density $U$ at $r=r_1$ remains in $(-\tilde h_\infty,\tilde h_\infty)$ and converges to this interval.

\step{Step 3. The solutions of \eqref{eq:wYsystem} with $\tilde Y(t)\to0$.} We look for solutions with $\tilde Y=Y(1+\xi)$, and denote by $w_1$ the value of $\tilde w$ at $t=t_1$. For given functions $(\tilde w,\xi)$ let $\tilde f$ and $\Gamma$ be defined as in Step 2, and let
\begin{equation}\label{eq:fixedpoint}
 \mathcal K(\tilde w,\xi):=\Big(z,\,-1+\frac1{Y(t)}\int_t^\infty\Gamma\tilde Y\langle\tilde\phi,\tilde f\rangle\dd l\Big),
\end{equation}
where $z$ is the solution of $z_t=\Gamma\big[\tilde{\mathcal L}z+\tilde\phi-\tilde f+\langle\tilde\phi,\tilde f\rangle\tilde w\big]$ for $t>t_1$ with $z(t_1)=w_1$. Then $\tilde w$ and $\tilde Y=Y(1+\xi)$ satisfy \eqref{eq:wYsystem} and $\tilde Y(t)\to0$ as $t\to\infty$ if $(\tilde w,\xi)$ is a fixed point of $\mathcal K$. Here $\mathcal K$ depends on $(\tilde\sigma,\tilde q)$, on the slope of $S$ in \eqref{eq:alpha} and on $w_1$. If $(\tilde\sigma,\tilde q)=(\sigma,q)$, the slope is $1$ and $w_1=w(t_1)$, then $(w,0)$ is a fixed point, for which $\Gamma=1$, and $\tilde f$ is equal to the function $f$ in the proof of Lemma~\ref{lem:critical}. We use the norm
\[
 \sup_{t\ge t_1}\big(\|\tilde w(t)\|_1+\varepsilon_1\|\tilde w(t)\|_\infty+\varepsilon_2|\xi(t)|\big)
\]
with constants $\varepsilon_1,\varepsilon_2\in(0,1)$, and claim that for suitable $\varepsilon_1$, $\varepsilon_2$ and all sufficiently large $t_1$ the norm of the derivative of $\mathcal K$ with respect to $(\tilde w,\xi)$ at $(w,0)$ is at most $1/2$.

Let $\mathcal L$ be the operator $\tilde{\mathcal L}$ for $(\tilde\sigma,\tilde q)=(\sigma,q)$ and $S(y)\equiv y$. By \eqref{eq:gapestimate}, $\|e^{t\mathcal L}f\|\le Ce^{-\gamma t}\|f\|$ for the $L^1$ norm with respect to $\dd x\dd\nu_\sigma$. Since $f\mapsto J*\overline f$ maps this space into $L^\infty$ and $d-a_q\ge d-1>0$, the same is true for $\|\cdot\|_1$ and $\|\cdot\|_\infty$. Let $\delta w$ and $\delta\xi$ be variations of $\tilde w$ and $\xi$ at $(w,0)$, and denote by $\delta z$, $\delta f$, $\delta\Gamma$ and $\delta(\Gamma\tilde Y)$ the corresponding variations of $z$, $\tilde f$, $\Gamma$ and $\Gamma\tilde Y$. By Lemma~\ref{lem:critical} we have $0\le\langle\phi,f\rangle\le C\rho$ and
\[
 |\langle\phi,\delta f\rangle|\le C\rho\|\delta w\|_1+CY|\delta\xi|,\quad|\delta\Gamma|\le C(\|\delta w\|_1+|\delta\xi|),\quad |\delta(\Gamma\tilde Y)|\le Ch'\|\delta w\|_1 .
\]
Moreover, $\delta z(t_1)=0$ and
\[
 (\delta z)_t=\mathcal L\,\delta z-\delta f+\langle\phi,\delta f\rangle w+\langle\phi,f\rangle\delta w+\delta\Gamma\,w_t .
\]
As $\|w_t\|_1\le C\rho^2$, $\|w_t\|_\infty\le C$, and the length of $\{h(t)<|y|<h_\infty\}$ is $2\rho$, the sum of the last four terms is bounded by $C\rho(t_1)(\|\delta w\|_1+|\delta\xi|)$ in the norm $\|\cdot\|_1$, and by $C(\|\delta w\|_1+|\delta\xi|)+C\rho(t_1)\|\delta w\|_\infty$ in the norm $\|\cdot\|_\infty$. Hence the same estimates with other constants $C$ hold for $\delta z$, where the supremum over $t\ge t_1$ is taken on the right-hand side. Furthermore, $\int_t^\infty h'\rho\dd l=\frac12\rho(t)^2\le CY(t)$ and $\int_t^\infty h'Y\dd l\le\rho(t)Y(t)$, since $Y$ is nonincreasing, and therefore the variation of the second component of $\mathcal K$ is bounded by $C\sup\|\delta w\|_1+C\rho(t_1)\sup|\delta\xi|$. Choosing first $\varepsilon_2$ small, then $\varepsilon_1$ small depending on $\varepsilon_2$, and finally $t_1$ large, so that $\rho(t_1)$ is small, we obtain the claim.

The functions $a_{\tilde q}$, $J_r$, $\tilde\phi$ and $J(S(y)-S(y'))=j(|S(y)-S(y')|)$ of $y,y'\in(-h_\infty,h_\infty)$ depend smoothly on $(\tilde\sigma,\tilde q)$ and the slope of $S$ with respect to the maximum norm, and $\mathcal K$ depends smoothly on these functions and on $\tilde w$, $\xi$ and $w_1$. By the implicit function theorem, if $(\tilde\sigma,\tilde q)$, the slope of $S$ and $w_1$ are close to $(\sigma,q)$, $1$ and $w(t_1)$, respectively, then $\mathcal K$ has a unique fixed point near $(w,0)$, and this fixed point depends smoothly on them. Moreover, its derivatives at $(\sigma,q)$, $1$ and $w(t_1)$ are bounded by a constant independent of $t_1$.

For a bounded function $U$ on $(-r_1,r_1)\times\X$ close to $u(t_1)$ we take the fixed point $(\tilde w,\xi)$ for the slope in \eqref{eq:alpha} and $w_1=U/\langle\tilde\phi,U\rangle$, and put
\[
 \mathcal T(\tilde\sigma,\tilde q,U):=\langle\tilde\phi,U\rangle-Y(t_1)(1+\xi(t_1)) .
\]
By Step 2, if $\mathcal T(\tilde\sigma,\tilde q,U)=0$, then the population range of the solution with the density $U$ at $r=r_1$ converges to $(-\tilde h_\infty,\tilde h_\infty)$.

\step{Step 4. The derivative of $\mathcal T$ with respect to $U$.} We show that for bounded functions $\omega_1$ on $(-r_1,r_1)\times\X$
\begin{equation}\label{eq:DT}
 D_U\mathcal T(\sigma,q,u(t_1))\,\omega_1=\frac{\langle W(t_1),\omega_1\rangle}{\langle W(t_1),w(t_1)\rangle} .
\end{equation}
For $\omega_1=u(t_1)=Y(t_1)w(t_1)$ both sides are equal to $Y(t_1)$, since $w_1$, and hence $\xi(t_1)$, is not changed if $U$ is multiplied by a constant. Hence it suffices to prove that $\langle W(t_1),\omega_1\rangle=0$ if $D_U\mathcal T(\sigma,q,u(t_1))\,\omega_1=0$. For such $\omega_1$ and small $\varepsilon$ let $U_\varepsilon$ be the product of $u(t_1)+\varepsilon\omega_1$ and a number such that $\mathcal T(\sigma,q,U_\varepsilon)=0$. Then $U_\varepsilon=u(t_1)+\varepsilon\omega_1+o(\varepsilon)$. The density of the solution with the density $U_\varepsilon$ at $r=r_1$ is equal to $Y(1+\xi^\varepsilon)w^\varepsilon$ at $r=h(t)$, where $(w^\varepsilon,\xi^\varepsilon)$ is differentiable in $\varepsilon$ and its derivative is bounded for $t\ge t_1$. Thus the solution $\omega$ of \eqref{eq:lin} with $f=0$ and $\omega(t_1,\cdot)=\omega_1$ satisfies $\|\omega(t,\cdot)\|_1\le CY(t)\to0$ as $t\to\infty$, and \eqref{eq:adjoint} yields $\langle W(t_1),\omega_1\rangle=0$.

\step{Step 5. The smoothness of $\tau_{\sigma,q}$.} Let $U(r;\tilde\sigma,\tilde q,\tau)$ be the solution of \eqref{eq:radius} for $(\tilde\sigma,\tilde q)$ with $U(h_0)=\tau u_0$. For $h_0\le r\le r_1$ it is a smooth function of $(\tilde\sigma,\tilde q,\tau)$ with respect to the maximum norm. The function $\mathcal T(\tilde\sigma,\tilde q,U(r_1;\tilde\sigma,\tilde q,\tau))$ vanishes at $(\sigma,q,\tau_{\sigma,q})$, and by \eqref{eq:DT} and \eqref{eq:adjoint} its derivative with respect to $\tau$ is there equal to
\[
 \frac{\langle W(t_1),\partial_\tau U(r_1;\sigma,q,\tau_{\sigma,q})\rangle}{\langle W(t_1),w(t_1)\rangle}=\frac{\langle W(0),u_0\rangle}{\langle W(t_1),w(t_1)\rangle}>0 .
\]
By the implicit function theorem there is a smooth function $\tilde\tau$ of $(\tilde\sigma,\tilde q)$, which is equal to $\tau_{\sigma,q}$ at $(\sigma,q)$, such that the population range for $(\tilde\sigma,\tilde q)$ and $\tau=\tilde\tau$ converges to $(-\tilde h_\infty,\tilde h_\infty)$. Since the principal eigenvalue for this interval is zero, we have $\tilde\tau=\tau_{\tilde\sigma,\tilde q}$ by Theorem~\ref{th:shift}(ii). This proves the assertions on the regularity of $\tau_{\sigma,q}$.

\step{Step 6. The derivatives of $\tau_{\sigma,q}$.} Let the dot denote the derivative with respect to $\tilde\sigma$ or $\tilde q$ at $(\sigma,q)$, and let $\dot\tau$ be the corresponding derivative of $\tau_{\sigma,q}$. The derivative $\omega$ of $U(r;\tilde\sigma,\tilde q,\tau_{\tilde\sigma,\tilde q})$ at fixed $r$ satisfies \eqref{eq:lin} with $\omega(0,\cdot)=\dot\tau u_0$ and
\[
 f=\dot a_qu+dJ*\dot u-\frac1{h'}\Big(\int_{\R}J_h\dot u\dd x\Big)u_t\ \text{ for }|x|<h(t),\quad\text{where } \dot u(t,x):=\int_{\X}u(t,x,\eta)\dd\dot\nu_\sigma(\eta) .
\]
By \eqref{eq:adjoint} and the definition of $Z$, we therefore have
\[
 \langle W(t_1),\omega(t_1)\rangle=\dot\tau\langle W(0),u_0\rangle+\int_0^{t_1}\Big[\langle W,\dot a_qu\rangle+\int_{-h(t)}^{h(t)}Z\dot u\dd x\Big]\dd t .
\]
On the other hand, differentiating $\mathcal T(\tilde\sigma,\tilde q,U(r_1;\tilde\sigma,\tilde q,\tau_{\tilde\sigma,\tilde q}))=0$ and using \eqref{eq:DT}, we find that
\[
 \langle W(t_1),\omega(t_1)\rangle=-\langle W(t_1),w(t_1)\rangle\,\dot{\mathcal T}(\sigma,q,u(t_1)) .
\]
By \eqref{eq:alpha} the derivative of the slope of $S$ is $O(1/\rho(t_1))$, and hence by Step 3 the last factor is bounded by $C\|u(t_1)\|_1+CY(t_1)/\rho(t_1)\le C\rho(t_1)$. Since $\langle W(t_1),w(t_1)\rangle\to\langle \phi,\phi\rangle=1$ as $t_1\to\infty$ by \eqref{eq:rates2} and \eqref{eq:Wrates}, letting $t_1\to\infty$ we obtain
\[
 \dot\tau\langle W(0),u_0\rangle=-\int_0^\infty\Big[\langle W,\dot a_qu\rangle+\int_{-h(t)}^{h(t)}Z\dot u\dd x\Big]\dd t .
\]
For the parameter $\sigma$ we have $\dot a_q=0$ and $\dot u=u(t,x,*)-\int_0^1u(t,x,s)\dd s$, whereas for the parameter $q$ we have $\dot u=0$, $\dot a_q(x,*)=xm'(qx)$ and $\dot a_q(x,s)=0$ for $s\in\T$. This proves \eqref{eq:Tsigma} and \eqref{eq:Tq}.
\end{proof}

Since $\tau_L$ is analytic if $m$ and $j$ are analytic, we obtain the following corollary, which contains Theorem~\ref{intro:cosine}(2)(i).
\begin{corollary}\label{co:finite}
Suppose that $d>1$, \eqref{eq:symmetric} holds, $m$ is real analytic and not constant, and $j$ is real analytic in $[0,\infty)$.
\begin{enumerate}
\item If $\tau>0$ and $\tau\ne \tau_0$, then $\tau_L=\tau$ for at most finitely many $L\in(0,\infty)$. In particular, $N(\tau)<\infty$.
\item If $\tau=\tau_0\in(0,\infty)$, then either $\tau_L=\tau_0$ for all $L>0$, or the zeros of $\tau_L-\tau_0$ in $(0,\infty)$ can accumulate only at $L=0$.
\item $N(\tau)$ is bounded on every compact subset of $(0,\infty)\setminus\{\tau_0\}$.
\end{enumerate}
\end{corollary}
\begin{proof}
By \eqref{eq:Tsq} we have $\tau_{1,|q|}=\tau_L$ for $q=\pm1/L$. By Theorems~\ref{th:continuity} and~\ref{th:regular}, $\tau_{1,|q|}$ is a continuous function of $q\in\R$ with values in $[0,\infty]$, $\tau_{1,|q|}\to \tau_0$ as $|q|\to\infty$, and it is analytic in the open set $\mathcal O_1:=\{q\in\R:0<\tau_{1,|q|}<\infty\}$. We first note that if this function is equal to a constant $\tau$ in a component of $\mathcal O_1$, then this component is $\R$, because at a finite endpoint its value would also be $\tau\in(0,\infty)$ by continuity, and hence $\tau=\tau_0$.

If the zeros of $\tau_{1,|q|}-\tau$ in $\R$ have a finite point of accumulation, then this point belongs to $\mathcal O_1$, and by analyticity $\tau_{1,|q|}\equiv\tau$ in the component containing it. Hence $\tau_{1,|q|}\equiv\tau=\tau_0$ in $\R$. If $\tau\ne \tau_0$, then the set of zeros is also bounded. This proves (i) and (ii). To prove (iii), it suffices to consider a compact interval $[\tau_1,\tau_2]\subset(0,\infty)\setminus\{\tau_0\}$. The set $\{q\ge0:\tau_1\le\tau_{1,q}\le\tau_2\}$ is a compact subset of $\mathcal O_1$ and can be covered by finitely many compact intervals contained in $\mathcal O_1$. By the first part of the proof, the derivative of $\tau_{1,|q|}$ does not vanish identically in those intervals which are needed, and thus it has finitely many zeros in them. As $\tau_{1,|q|}$ is strictly monotone between two consecutive zeros of its derivative, the number of the solutions of $\tau_{1,q}=\tau$ is bounded for $\tau\in[\tau_1,\tau_2]$.
\end{proof}

\subsection{The asymptotic expansion of \texorpdfstring{$\tau_L$ as $L\to0$}{tau\_L as L tends to 0}}\label{sec:zero}
By Corollary~\ref{co:finite}, spreading and vanishing can alternate infinitely many times only if $\tau=\tau_0$. In this case the outcome for small $L$ is determined by the sign of $\tau_L-\tau_0$, and we now find the leading term of $\tau_L-\tau_0$ as $L\to0$. We suppose that
\begin{equation}\label{eq:sixass}
\begin{gathered}
 d>1,\quad 0<\tau_0<\infty,\quad h_0=-g_0,\quad J\in C^2(\R),\\
 m\in C^1(\R)\ \text{and}\ u_0\in C^2([-h_0,h_0])\ \text{are even}.
\end{gathered}
\end{equation}
Then the number $h_*$ in \eqref{eq:R} is defined and $h_0<h_*$. Here and in Section~\ref{sec:class} we write
\begin{equation}\label{eq:psiP}
 \psi:=\frac1{d-m},\quad \overline\psi:=\int_0^1\psi(s)\dd s ,
\end{equation}
so that $d\,\overline\psi\,\hat\lambda_{(-h_*,h_*)}=1$, and denote by $\Psi$ the one-periodic function with mean value zero satisfying $\Psi''=\psi-\overline\psi$. Moreover, let
\begin{equation}\label{eq:introH}
 \Phi(\theta):=\min_{s\in\R}\Big\{\Psi(s)+\frac{\overline\psi}2(s-\theta)^2\Big\},\quad
 \kappa:=-\tau_0u_0'(h_0)-\frac{d\int_{-h_0}^{h_0}J(h_0-y)u_0(y)\dd y}{\mu\int_{-h_0}^{h_0}\Jtail(h_0-y)u_0(y)\dd y} .
\end{equation}
\Needspace{6\baselineskip}
\begin{theorem}\label{th:expansion}
Suppose that \eqref{eq:sixass} holds. Then there are constants $C_0,C_*>0$ and a continuous one-periodic even function $\Psi_0$ with mean value zero, which are determined by the limiting problem and given by \eqref{eq:constants} below, such that, as $q=1/L\to\infty$,
\begin{align}
 \frac{C_0}2\,q^2\,(\tau_0-\tau_{1/q})&=C_*\Phi(qh_*)+\kappa\Psi_0(qh_0)+o(1),\label{eq:expansion}\\
 -\frac{C_0}2\,q^2\,\frac{\dd}{\dd q}\tau_{1/q}&=h_*C_*\Phi'(qh_*)+h_0\kappa\Psi_0'(qh_0)+o(1) .\label{eq:expansiond}
\end{align}
\end{theorem}
The first term on the right-hand side of \eqref{eq:expansion} comes from the endpoints of $(-h_\infty,h_\infty)$ for $\tau=\tau_L$, which are close to $\pm h_*$, and the second term comes from the endpoints of the initial range. For elliptic eigenvalue problems with rapidly oscillating coefficients, a similar dependence of the first correction on the position of the boundary was found in \cite{sv,mv}; see also \cite{prange}.

\subsubsection{An integral formula for \texorpdfstring{$\tau_L-\tau_0$}{the difference}}
For the proof of Theorem~\ref{th:expansion} we use the family \eqref{eq:family}, which connects the limiting problem for $\sigma=0$ with \eqref{fb} for $\sigma=1$. By \eqref{eq:Tsq} and Theorems~\ref{th:continuity} and~\ref{th:regular} we have, for all large $q$,
\begin{equation}\label{eq:path}
 \tau_{1/q}-\tau_0=\int_0^1\frac{\partial\tau_{\sigma,q}}{\partial\sigma}\dd\sigma ,
\end{equation}
where the integrand is given by \eqref{eq:Tsigma}. By \eqref{eq:aq}, the functions $u(t,x,*)$ and $u(t,x,s)$ with $s=qx$ modulo one satisfy the same equation, and so do $W(t,x,*)$ and $W(t,x,s)$. Hence
\begin{equation}\label{eq:star}
 u(t,x,*)=u(t,x,qx),\quad W(t,x,*)=W(t,x,qx),
\end{equation}
and with
\begin{equation}\label{eq:Q}
 Q(x,s):=\int_0^\infty Z(t,x)u(t,x,s)\dd t
\end{equation}
the formula \eqref{eq:Tsigma} becomes
\begin{equation}\label{eq:TsigmaQ}
 \langle W(0,\cdot),u_0\rangle\,\frac{\partial\tau_{\sigma,q}}{\partial\sigma}=-\int_{-h_{\sigma,q}}^{h_{\sigma,q}}\Big[Q(x,qx)-\int_0^1Q(x,s)\dd s\Big]\dd x .
\end{equation}
Here $u$, $W$, $Z$ and $Q$ depend also on $\sigma$ and $q$, and $h_{\sigma,q}$ denotes the number $h_\infty$ for $\tau=\tau_{\sigma,q}$, for which $\lambda_{\sigma,q}((-h_{\sigma,q},h_{\sigma,q}))=0$. The corresponding functions for the limiting problem \eqref{limit-model} with $\tau=\tau_0$ are denoted by $\hat u$, $\hat h$, $\hat W$, $\hat Z$, $\hat\zeta$ and $\hat\phi$, where $\hat h(t)\to h_*$ as $t\to\infty$. By \eqref{eq:zeq} we have
\begin{equation}\label{eq:phat}
 \hat\phi(x,s)=\psi(s)\phi_*(x),\quad \phi_*(x)=d\,\overline\psi\int_{-h_*}^{h_*}J(x-y)\phi_*(y)\dd y,\quad \int_0^1\psi^2\dd s\int_{-h_*}^{h_*}\phi_*^2\dd x=1 .
\end{equation}
For a continuous function $f$ on $\T$ let $\mathcal Pf$ be the function on $\T$ with mean value zero and $(\mathcal Pf)''=f-\int_0^1f\dd s$, so that $\Psi=\mathcal P\psi$. We put
\begin{equation}\label{eq:constants}
 C_0:=\int_{-h_0}^{h_0}\int_0^1\hat W(0,x,s)u_0(x)\dd s\dd x,\quad C_*:=\frac{\phi_*(h_*)^2}{\overline\psi\int_{-h_*}^{h_*}J_{h_*}\phi_*\dd x},\quad \Psi_0:=\mathcal P[\hat W(0,h_0,\cdot)] .
\end{equation}

\subsubsection{Uniform estimates}
To find the limit of the right-hand side of \eqref{eq:TsigmaQ} multiplied by $q^2$, we need estimates for $W$, $u$ and $Q$ which are uniform in $\sigma$ and $q$.
\begin{lemma}\label{lem:uniform}
There is $q_0>0$ such that the estimates in Lemmas~\ref{lem:critical} and~\ref{lem:adjoint} hold with a constant $C$ independent of $(\sigma,q)\in[0,1]\times[q_0,\infty)$. Moreover, as $q\to\infty$, uniformly in $\sigma\in[0,1]$, we have $\tau_{\sigma,q}\to \tau_0$, $h_{\sigma,q}\to h_*$, $h\to\hat h$ uniformly in $[0,\infty)$, $\zeta\to\hat\zeta$ locally uniformly in $[0,\infty)$, and
\[
 u\to\hat u,\quad W\to\hat W\quad\text{locally uniformly in }[0,\infty)\times(-h_*,h_*)\times\T .
\]
\end{lemma}
\begin{proof}
By Theorem~\ref{th:continuity}, $\tau_{\sigma,q}\to \tau_0$, and by Lemma~\ref{lem:average}(i) and the strict monotonicity of $\lambda_0((-r,r))$ in $r$ we have $h_{\sigma,q}\to h_*$, in both cases uniformly in $\sigma$. The eigenfunctions $\phi$ in \eqref{eq:peq} are bounded from above and from below by positive constants independent of $(\sigma,q)$ by Lemma~\ref{lem:lowerbound}, and hence \eqref{eq:gapestimate} holds with uniform constants. By Step 2 in the proof of Theorem~\ref{th:dynamics}, $\|u(t,\cdot)\|_\infty\le C/t$. By Lemma~\ref{lem:average}(ii), $h\to\hat h$ uniformly on bounded time intervals, and since $h$ is increasing and $h_{\sigma,q}\to h_*$, the convergence is uniform in $[0,\infty)$. Therefore, for every $\delta>0$ there is $t_2$ such that $\rho+\|u\|_\infty\le\delta$ for $t\ge t_2$ and all large $q$, while $\rho(t_2)\ge\frac12(h_*-\hat h(t_2))>0$. By the argument in Step 1 of the proof of Theorem~\ref{th:decay}, $\|w-\phi\|_1$ is small for all large $t$, uniformly in $(\sigma,q)$. Hence there is $t_3$ such that for $t\ge t_3$
\[
 \frac{\mu_+}2\le\frac{h'}Y\le2\mu_+,\quad \frac{B\rho}{2\mu_+}\le-\frac{Y'}Y\le\frac{2B\rho}{\mu_+}+CY .
\]
If we regard $Y$ as a function of $\rho$, then $\rho/C\le\dd Y/\dd\rho\le C(\rho+Y)$, and since $Y\to0$ as $\rho\to0$, we obtain $\rho^2/C\le Y\le C\rho^2$. Thus $-\rho'=h'$ lies between two positive multiples of $\rho^2$, and \eqref{eq:rates} follows with uniform constants for $t\ge t_3$. It also holds for $t\le t_3$, since $Y$ is nonincreasing. All the other estimates in Lemmas~\ref{lem:critical}--\ref{lem:adjoint} have been derived from \eqref{eq:rates}, \eqref{eq:gapestimate} and the bounds for $\phi$.

By Lemma~\ref{lem:average}(ii) and \eqref{eq:averaging}, $J*\overline u$ converges to $J*\overline{\hat u}$ uniformly on bounded time intervals. For every $x$ and $s$ the function $u(\cdot,x,s)$ satisfies an ordinary differential equation from the time at which $x$ is reached by the free boundaries, and hence $u\to\hat u$ as asserted. To prove the convergence of $W$ and $\zeta$ we take an arbitrary sequence $(\sigma_n,q_n)$ with $q_n\to\infty$. By \eqref{eq:Weq}--\eqref{eq:Wrates} the functions $\zeta$ and $W$ are uniformly bounded and Lipschitz continuous in $t$, and by \eqref{eq:Wformula} the functions $W$ are Lipschitz continuous in $x$ and $s$, locally uniformly in $[0,\infty)\times(-h_*,h_*)\times\T$ and uniformly in $n$. By the Arzel\`a--Ascoli theorem, a subsequence of $(W,\zeta)$ converges locally uniformly to some $(W^\infty,\zeta^\infty)$, and by \eqref{eq:star} and \eqref{eq:averaging} the functions $\int_{-h}^{h}J(\cdot-y)\overline W(t,y)\dd y$ and $\frac1{h'}\langle W,u_t\rangle$ converge to the corresponding quantities for $W^\infty$ and $\hat u$. Hence $W^\infty$ satisfies \eqref{eq:Weq} for the limiting problem, and $|W^\infty-\hat\phi|\le C\hat\rho$ with $\hat\rho:=h_*-\hat h$. For every solution $\omega$ of \eqref{eq:lin} with $f=0$ for the limiting problem, $\langle W^\infty-\hat W,\omega\rangle$ is constant in $t$ and tends to zero as $t\to\infty$. Hence it is zero, and since $\omega(t_1,\cdot)$ is arbitrary, we have $W^\infty=\hat W$ and $\zeta^\infty=\hat\zeta$.
\end{proof}

\begin{lemma}\label{lem:Q}
Let $q_0$ be as in Lemma~\ref{lem:uniform}. For $(\sigma,q)\in[0,1]\times[q_0,\infty)$ the function $Q$ in \eqref{eq:Q} is continuous on $[-h_{\sigma,q},h_{\sigma,q}]\times\T$, vanishes at $x=\pm h_{\sigma,q}$, and satisfies $Q(-x,s)=Q(x,s)=Q(x,-s)$. For $x\ne\pm h_0$ the derivatives $Q_x$ and $Q_{xx}$ exist and are bounded by a constant independent of $(\sigma,q)$. Moreover,
\begin{equation}\label{eq:Qjump}
 Q_x(h_0+,s)-Q_x(h_0-,s)=\kappa_{\sigma,q}W(0,h_0,s),\quad \lim_{x\to h_{\sigma,q}}Q_x(x,s)=-C_{\sigma,q}\psi(s),
\end{equation}
where $\kappa_{\sigma,q}\to\kappa$ and $C_{\sigma,q}\to C_*$ as $q\to\infty$, uniformly in $\sigma$, and
\begin{equation}\label{eq:Qxxsmall}
 \int_{-h_{\sigma,q}}^{h_{\sigma,q}}(\mathcal PQ_{xx})(x,qx)\dd x\to0\quad\text{as }q\to\infty
\end{equation}
uniformly in $\sigma$. The last assertion remains true if $\mathcal PQ_{xx}$ is replaced by $\partial_s\mathcal P(xQ)_{xx}$.
\end{lemma}
\begin{proof}
The symmetry is obvious, and we consider only $x\ge0$. Let $t_x$ be the time at which $x$ is reached by the free boundary, with $t_x=0$ for $x\le h_0$, so that the integration in \eqref{eq:Q} is over $(t_x,\infty)$. Since $\int_t^\infty Y\dd l=O(\rho(t))$ and $u\le CY$, the function $Q$ is continuous and tends to $0$ as $x\to h_{\sigma,q}$. Let $K:=dJ*\overline u$, so that $|K|+|K_x|+|K_{xx}|\le CY$. For $x>h_0$ we have $u=0$ at $t=t_x$ and $\dd t_x/\dd x=1/h'(t_x)$, and hence
\begin{equation}\label{eq:ux}
 (u_x)_t=-(d-m(s)+2u)u_x+K_x\ \text{ for }t>t_x,\quad u_x(t_x,x,s)=-\frac{K(t_x,x)}{h'(t_x)} .
\end{equation}
For $x<h_0$ the same equation holds with $u_x(0,x,s)=\tau_{\sigma,q}u_0'(x)$. In both cases $u_x$ is bounded and tends to zero as $t\to\infty$. If a bounded function $y(t)$ satisfies $y'=-(d-m(s)+2u)y+f$ for $t>t_x$ and tends to zero as $t\to\infty$, then \eqref{eq:Weq} yields $(Wy)'=-Zy+Wf$ and thus
\begin{equation}\label{eq:Wy}
 \int_{t_x}^\infty Z(t,x)y(t)\dd t=W(t_x,x,s)y(t_x)+\int_{t_x}^\infty W(t,x,s)f(t)\dd t .
\end{equation}
With $y=u_x$ we therefore obtain
\begin{equation}\label{eq:Qx}
 Q_x(x,s)=\int_{t_x}^\infty(Z_xu+WK_x)\dd t+W(t_x,x,s)\cdot
 \begin{cases}
 -K(t_x,x)/h'(t_x), & h_0<x<h_{\sigma,q},\\
 \tau_{\sigma,q}u_0'(x), & 0\le x<h_0 .
 \end{cases}
\end{equation}
The first relation in \eqref{eq:Qjump} follows with
\[
 \kappa_{\sigma,q}:=-\tau_{\sigma,q}u_0'(h_0)-\frac{d\int_{-h_0}^{h_0}J(h_0-y)u_0(y)\dd y}{\int_{-h_0}^{h_0}J_{h_0}u_0\dd x} .
\]
As $x\to h_{\sigma,q}$, the integral in \eqref{eq:Qx} tends to zero, and by Lemmas~\ref{lem:critical} and~\ref{lem:adjoint} we have $K/h'\to d(J*\overline\phi)(h_{\sigma,q})/\mu_+$ and $W(t_x,x,s)\to \phi(h_{\sigma,q},s)=d(J*\overline\phi)(h_{\sigma,q})\psi(s)$. This proves the second relation in \eqref{eq:Qjump} with $C_{\sigma,q}:=[d(J*\overline\phi)(h_{\sigma,q})]^2/\mu_+$, which converges to $C_*$ by \eqref{eq:phat}.

The functions $Z_x$, $Z_{xx}$ and $W_x$ are bounded by the definition of $Z$ and by \eqref{eq:Wformula}. For $x>h_0$ we differentiate \eqref{eq:Qx} to obtain
\begin{equation}\label{eq:Qxx}
\begin{aligned}
 Q_{xx}={}&\int_{t_x}^\infty(Z_{xx}u+Z_xu_x+W_xK_x+WK_{xx})\dd t-\frac{WK_x}{h'}\\
 &-W\Big[\frac{K_x}{h'}+\frac1{h'}\Big(\frac K{h'}\Big)_t\Big]-\frac K{h'}\Big[\frac{W_t}{h'}+W_x\Big] ,
\end{aligned}
\end{equation}
where the functions outside of the integral are evaluated at $t=t_x$. By \eqref{eq:ux}, $|u_x|\le Ce^{-(d-1)(t-t_x)}+C\int_{t_x}^te^{-(d-1)(t-l)}Y(l)\dd l$, and hence the integral is bounded. Since $h'\ge Y/C$, the functions $K/h'$ and $K_x/h'$ are bounded. By Lemma~\ref{lem:critical},
\[
 \Big|\Big(\frac K{h'}\Big)_t\Big|=\bigg|\Big(\frac{dJ*\overline w}{\int J_h\overline w\dd x}\Big)_t\bigg|\le C(\|w_t\|_1+h')\le C\rho^2\le Ch',
\]
and $|W_t|\le C\rho^2\le Ch'$ by \eqref{eq:Wrates}. Thus $Q_{xx}$ is bounded. For $x<h_0$ this follows directly from \eqref{eq:Qx}, since $u_0\in C^2([-h_0,h_0])$.

By Lemma~\ref{lem:uniform} and \eqref{eq:averaging}, all the functions on the right-hand sides of \eqref{eq:Qxx} and of the corresponding formula for $x<h_0$ converge as $q\to\infty$, where the integrals over $(t,\infty)$ are small uniformly in $(\sigma,q)$ if $t$ is large. Hence $Q_{xx}\to\hat Q_{xx}$ uniformly on compact subsets of $\big((-h_*,h_*)\setminus\{\pm h_0\}\big)\times\T$, where $\hat Q$ is defined by the limiting problem and $\hat Q_{xx}$ is continuous in this set. Since $\mathcal P\hat Q_{xx}$ has mean value zero with respect to $s$, \eqref{eq:averaging} and the boundedness of $Q_{xx}$ yield \eqref{eq:Qxxsmall}. The last assertion is proved in the same way.
\end{proof}

\subsubsection{Proof of Theorem~\ref{th:expansion}}
\step{Step 1. The behaviour of $h_{\sigma,q}$ as $q\to\infty$.} We show that, uniformly in $\sigma\in[0,1]$,
\begin{equation}\label{eq:Rexp}
 \overline\psi\,z_{\sigma,q}+\sigma\Psi'(qh_*+z_{\sigma,q})\to0\quad\text{as }q\to\infty,\quad\text{where } z_{\sigma,q}:=q(h_{\sigma,q}-h_*) .
\end{equation}
This does not require $\tau_0>0$. Let $D:=(-h_{\sigma,q},h_{\sigma,q})$ and $\phi_{\sigma,q}:=dJ*\overline\phi$, where $\phi$ is given by \eqref{eq:peq}. Then $\phi(x,\eta)=\phi_{\sigma,q}(x)/(d-a_q(x,\eta))$, and thus
\[
 \overline\phi(x)=\big[\overline\psi+\sigma(\psi(qx)-\overline\psi)\big]\phi_{\sigma,q}(x)\quad\text{in }D .
\]
Moreover, $\phi_{\sigma,q}\to\phi_*$ uniformly as $q\to\infty$, together with the first derivatives, where $\phi_*$ is defined in $\R$ by the second formula in \eqref{eq:phat}. By this formula and the symmetry of $J$,
\[
 \int_D\overline\phi\,\phi_*\dd x=\overline\psi\int_{-h_*}^{h_*}\phi_*\,\phi_{\sigma,q}\dd x ,
\]
and hence
\[
 \overline\psi\Big(\int_D-\int_{-h_*}^{h_*}\Big)\phi_*\phi_{\sigma,q}\dd x+\sigma\int_D[\psi(qx)-\overline\psi]\,\phi_*\phi_{\sigma,q}\dd x=0 .
\]
Since $\Psi''=\psi-\overline\psi$ and $\Psi'$ is odd with mean value zero, an integration by parts and \eqref{eq:averaging} show that the second integral is equal to $2q^{-1}\Psi'(qh_{\sigma,q})\phi_*(h_*)^2+o(q^{-1})$, and the first term is equal to $2\overline\psi(h_{\sigma,q}-h_*)\phi_*(h_*)^2(1+o(1))$. This proves \eqref{eq:Rexp}.

For $\theta\in\R$ and $\sigma\in[0,1]$ the function $z\mapsto\frac{\overline\psi}2z^2+\sigma\Psi(\theta+z)$ has the second derivative $(1-\sigma)\overline\psi+\sigma\psi(\theta+z)$, which is bounded from below by a positive constant. We denote its minimum point by $z_\sigma(\theta)$ and its minimum by $\Phi_\sigma(\theta)$. As the derivative $\overline\psi z+\sigma\Psi'(\theta+z)$ vanishes only at $z=z_\sigma(\theta)$, \eqref{eq:Rexp} yields
\begin{equation}\label{eq:zconv}
 z_{\sigma,q}-z_\sigma(qh_*)\to0\quad\text{as }q\to\infty\text{ uniformly in }\sigma .
\end{equation}
Moreover, $\partial_\sigma\Phi_\sigma(\theta)=\Psi(\theta+z_\sigma(\theta))$, $\Phi_0=0$ and $\Phi_1=\Phi$. Hence
\begin{equation}\label{eq:pathH}
 \int_0^1\Psi(qh_{\sigma,q})\dd\sigma=\int_0^1\Psi(qh_*+z_\sigma(qh_*))\dd\sigma+o(1)=\Phi(qh_*)+o(1) .
\end{equation}

\step{Step 2. Proof of \eqref{eq:expansion}.} For $x\ne\pm h_0$ we have
\[
\begin{aligned}
 \frac{\dd}{\dd x}\big[(\partial_s\mathcal PQ)(x,qx)\big]&=(\partial_s\mathcal PQ_x)(x,qx)+q\Big[Q(x,qx)-\int_0^1Q(x,s)\dd s\Big],\\
 \frac{\dd}{\dd x}\big[(\mathcal PQ_x)(x,qx)\big]&=(\mathcal PQ_{xx})(x,qx)+q\,(\partial_s\mathcal PQ_x)(x,qx).
\end{aligned}
\]
We integrate both identities over $(-h_{\sigma,q},h_{\sigma,q})$. Since $Q$ is continuous and vanishes at the endpoints, and $Q_x$ is an odd function of $x$, it follows from \eqref{eq:Qjump} and \eqref{eq:Qxxsmall} that
\begin{align}
 q^2\int_{-h_{\sigma,q}}^{h_{\sigma,q}}\Big[Q(x,qx)-\int_0^1Q(x,s)\dd s\Big]\dd x
 &=-q\int_{-h_{\sigma,q}}^{h_{\sigma,q}}(\partial_s\mathcal PQ_x)(x,qx)\dd x\notag\\
 &=2C_{\sigma,q}\Psi(qh_{\sigma,q})+2\kappa_{\sigma,q}\,\mathcal P[W(0,h_0,\cdot)](qh_0)+o(1)\notag\\
 &=2C_*\Psi(qh_{\sigma,q})+2\kappa\Psi_0(qh_0)+o(1),\label{eq:coreparts}
\end{align}
uniformly in $\sigma\in[0,1]$. By Lemma~\ref{lem:uniform} and \eqref{eq:averaging}, $\langle W(0,\cdot),u_0\rangle\to C_0$. Inserting \eqref{eq:coreparts} into \eqref{eq:TsigmaQ}, we obtain
\[
 -\frac{C_0}2\,q^2\,\frac{\partial\tau_{\sigma,q}}{\partial\sigma}=C_*\Psi(qh_{\sigma,q})+\kappa\Psi_0(qh_0)+o(1)
\]
uniformly in $\sigma$, and integration over $\sigma\in(0,1)$ together with \eqref{eq:path} and \eqref{eq:pathH} proves \eqref{eq:expansion}.

\step{Step 3. Proof of \eqref{eq:expansiond}.} We now take $\sigma=1$. Differentiating \eqref{eq:Q} with respect to $s$ and applying \eqref{eq:Wy} to $y=u_s$, which vanishes at $t=t_x$ and satisfies $y'=-(d-m(s)+2u)y+m'(s)u$, we find that $Q_s(x,s)=m'(s)\int_0^\infty W(t,x,s)u(t,x,s)\dd t$. Hence \eqref{eq:Tq} and \eqref{eq:star} give
\[
 \langle W(0,\cdot),u_0\rangle\,\frac{\dd}{\dd q}\tau_{1/q}=-\int_{-h_{1,q}}^{h_{1,q}}xQ_s(x,qx)\dd x .
\]
We proceed as in Step 2 with $xQ$ in place of $Q$. Integrating the derivatives of $x\big[Q-\int_0^1Q\dd s\big](x,qx)$ and of $(\partial_s\mathcal P(xQ)_x)(x,qx)$ we obtain
\[
 q^2\int_{-h_{1,q}}^{h_{1,q}}xQ_s(x,qx)\dd x=2h_{1,q}C_{1,q}\Psi'(qh_{1,q})+2h_0\kappa_{1,q}\,(\mathcal P[W(0,h_0,\cdot)])'(qh_0)+o(1),
\]
where we have used $(xQ)_x=xQ_x$ at $x=h_{1,q}$ and $\partial_s\mathcal P\psi=\Psi'$. By \eqref{eq:zconv}, $\Psi'(qh_{1,q})=\Psi'(qh_*+z_1(qh_*))+o(1)$, and differentiating $\Phi(\theta)=\frac{\overline\psi}2z_1(\theta)^2+\Psi(\theta+z_1(\theta))$ we have
\begin{equation}\label{eq:Hprime}
 \Phi'(\theta)=\Psi'(\theta+z_1(\theta))=-\overline\psi z_1(\theta) .
\end{equation}
This proves \eqref{eq:expansiond}.\qed

\subsection{The sign of \texorpdfstring{$\tau_L-\tau_0$ for small $L$}{the difference for small L}}\label{sec:class}
By Theorem~\ref{th:expansion}, the sign of $\tau_L-\tau_0$ for small $L$ depends on the values of $\Phi$ and $\Psi_0$. We first determine the signs of these functions, and then complete the proof of Theorem~\ref{intro:cosine}(2). After that we consider the case $\kappa=0$, in which the periods for which vanishing happens can be described explicitly, and finally prove the assertions in Remark~\ref{intro:remark}(ii). We use the notation of Section~\ref{sec:zero}.

\subsubsection{The signs of \texorpdfstring{$\Phi$ and $\Psi_0$}{Phi and Psi0}}
\begin{lemma}\label{lem:initialweight}
Suppose that \eqref{eq:sixass} holds. Then $\hat W(0,h_0,s)=\mathcal W(m(s))$, where $\mathcal W$ is positive, strictly increasing and real analytic in $[\min m,1]$.
\end{lemma}
\begin{proof}
For $b\in[\min m,1]$ let $V(t,b)$ be the solution of $V_t=K(t)-(d-b)V-V^2$, $V(0,b)=0$, where $K(t):=d(J*\overline{\hat u})(t,h_0)$. Then $\hat u(t,h_0,s)=V(t,m(s))$, and \eqref{eq:Wformula} gives the representation $\hat W(0,h_0,s)=\mathcal W(m(s))$ with
\[
 \mathcal W(b):=\int_0^\infty\exp\Big(-\int_0^t[d-b+2V(l,b)]\dd l\Big)\hat Z(t,h_0)\dd t .
\]
The derivative $V_b$ satisfies $(V_b)_t=V-(d-b+2V)V_b$ and $V_b(0,b)=0$. Since the right-hand side is negative for $V_b=1/2$, we have $V_b<1/2$, and hence the integrand is strictly increasing in $b$ for $t>0$. As $\hat Z(t,h_0)>0$ by Lemma~\ref{lem:adjoint}, it follows that $\mathcal W$ is positive and strictly increasing. Since $d-b\ge d-1>0$ and $V\ge0$, the equation for $V$ can also be solved for complex $b$ in a neighbourhood of $[\min m,1]$ by a contraction argument in the space of bounded functions of $t$, where $\operatorname{Re}(d-b+2V)$ remains bounded from below by a positive constant. Therefore $\mathcal W$ is analytic.
\end{proof}
\begin{lemma}\label{lem:signs}
Suppose that \eqref{eq:sixass} holds and that $m$ is not constant.
\begin{enumerate}
\item $\Phi\le\Psi$, $\int_0^1\Phi\dd\theta=-\frac1{2\overline\psi}\int_0^1(\Psi')^2\dd s<0$, and $\Phi=\Psi$ at the maximum points of $\Psi$. In particular, $\max\Phi=\max\Psi>0$.
\item If $m$ is nondecreasing in $[0,1/2]$, then $\Psi_0$ and $\Phi$ are even and strictly decreasing in $[0,1/2]$, and
\[
 \Psi_0>0\ \text{ in }\Big[0,\frac12-\frac1{2\sqrt3}\Big],\quad \Phi>0\ \text{ in }\Big[0,\frac12-\frac1{\sqrt6}\Big],\quad \Psi_0<0\ \text{ and }\ \Phi<0\ \text{ in }\Big[\frac1{2\sqrt3},\frac12\Big].
\]
\item If $m$ is nonincreasing in $[0,1/2]$, then $\Psi_0(\cdot+1/2)$ and $\Phi(\cdot+1/2)$ have the properties in \textup{(ii)}.
\end{enumerate}
\end{lemma}
\begin{proof}
(i) Taking $s=\theta$ in \eqref{eq:introH} we have $\Phi\le\Psi$. The function $s\mapsto \Psi(s)+\frac{\overline\psi}2(s-\theta)^2$ has the second derivative $\psi>0$ and the derivative $\Psi'(\theta)$ at $s=\theta$. Hence $\Phi(\theta)=\Psi(\theta)$ if and only if $\Psi'(\theta)=0$. Let $s$ be the minimum point for $\theta$. Then $\theta=s+\Psi'(s)/\overline\psi$ and $\Phi(\theta)=\Psi(s)+\Psi'(s)^2/(2\overline\psi)$, and $\theta$ is a strictly increasing function of $s$ since $1+\Psi''/\overline\psi=\psi/\overline\psi>0$. As $\int_0^1\Psi\dd s=0$ and $\int_0^1\Psi\Psi''\dd s=-\int_0^1(\Psi')^2\dd s$, we obtain
\[
 \int_0^1\Phi\dd\theta=\int_0^1\Big(\Psi+\frac{(\Psi')^2}{2\overline\psi}\Big)\Big(1+\frac{\Psi''}{\overline\psi}\Big)\dd s=-\frac1{2\overline\psi}\int_0^1(\Psi')^2\dd s .
\]
Since $\Psi$ is not constant and has mean value zero, the assertions follow.

(ii), (iii) Replacing $m$ by $m(\cdot+1/2)$ amounts to replacing $\Psi_0$ and $\Phi$ by $\Psi_0(\cdot+1/2)$ and $\Phi(\cdot+1/2)$. We first consider a continuous even function $f$ on $\T$ which is not constant and nondecreasing in $[0,1/2]$. Since $-(\mathcal Pf)''=\int_0^1f\dd s-f$ is nonincreasing in $[0,1/2]$ and $(\mathcal Pf)'(0)=(\mathcal Pf)'(1/2)=0$, the function $|(\mathcal Pf)'|=-(\mathcal Pf)'$ is concave in $[0,1/2]$ and positive in $(0,1/2)$. As $\mathcal Pf$ has mean value zero, we have
\[
 \mathcal Pf(t)=\int_0^{1/2}(\mathbf 1_{\{x>t\}}-2x)\,|(\mathcal Pf)'(x)|\dd x\quad\text{for }0\le t\le\tfrac12 .
\]
If $|(\mathcal Pf)'(x)|$ is replaced by $\frac12-x$ or by $x$, then this integral vanishes for $t=\frac12-\frac1{2\sqrt3}$ and $t=\frac1{2\sqrt3}$, respectively. Since $|(\mathcal Pf)'(x)|/(\frac12-x)$ is nondecreasing and $|(\mathcal Pf)'(x)|/x$ is nonincreasing, neither of them is constant, and $\mathbf 1_{\{x>t\}}-2x$ changes its sign only at $x=t$, we obtain $\mathcal Pf(\frac12-\frac1{2\sqrt3})>0>\mathcal Pf(\frac1{2\sqrt3})$. Thus $\mathcal Pf$ is strictly decreasing in $[0,1/2]$, positive in $[0,\frac12-\frac1{2\sqrt3}]$ and negative in $[\frac1{2\sqrt3},\frac12]$. By Lemma~\ref{lem:initialweight} this can be applied to $f=\hat W(0,h_0,\cdot)$ if $m$ is nondecreasing in $[0,1/2]$, and it gives the assertions on $\Psi_0$. With $f=\psi$ it shows that $\Psi<0$ in $[\frac1{2\sqrt3},\frac12]$, and hence $\Phi<0$ there by (i).

It remains to prove the other assertions on $\Phi$. By the first remark we may suppose that $m$ is nonincreasing in $[0,1/2]$, and we have to show that $\Phi$ is strictly increasing in $[0,1/2]$ and positive in $[1/\sqrt6,1/2]$. In this case $\psi$ is nonincreasing in $[0,1/2]$, and thus $\Psi'$ is concave there, $\Psi'(0)=\Psi'(1/2)=0$ and $\Psi'>0$ in $(0,1/2)$. By \eqref{eq:Hprime}, $\theta+z_1(\theta)$ is the inverse function of $s+\Psi'(s)/\overline\psi$, which is an increasing concave function from $[0,1/2]$ onto itself. Therefore $z_1$ is convex in $[0,1/2]$, vanishes at the endpoints, and satisfies $-x<z_1(x)<0$ in $(0,1/2)$. Since $\Phi'=-\overline\psi z_1=\overline\psi|z_1|$ by \eqref{eq:Hprime}, $\Phi$ is strictly increasing in $[0,1/2]$, and $\Phi(0)=\Psi(0)$ by the proof of (i). As $\Psi$ is even with mean value zero, we have
\[
 -\frac{\Phi(0)}{\overline\psi}=2\int_0^{1/2}\Big(\frac12-y\Big)\frac{\Psi'(y)}{\overline\psi}\dd y=\int_0^{1/2}\int_{x+z_1(x)}^x(1-2y)\dd y\dd x
 =\int_0^{1/2}(1-2x-z_1(x))\,|z_1(x)|\dd x ,
\]
where we have changed the order of integration in the set $\{(x,y):0<y<x<y+\Psi'(y)/\overline\psi\}$. Consequently, for $0<t\le1/2$,
\[
\begin{aligned}
 \frac{\Phi(t)}{\overline\psi}&=\int_0^{1/2}(2x+z_1(x)-\mathbf 1_{\{x>t\}})\,|z_1(x)|\dd x\\
 &>\frac{|z_1(t)|}t\int_0^{1/2}(x-\mathbf 1_{\{x>t\}})x\dd x=\frac{|z_1(t)|}t\Big(\frac{t^2}2-\frac1{12}\Big),
\end{aligned}
\]
because $x+z_1(x)>0$ in $(0,1/2)$, $|z_1(x)|/x$ is nonincreasing, and $x-\mathbf 1_{\{x>t\}}$ changes its sign only at $x=t$. Hence $\Phi>0$ in $[1/\sqrt6,1/2]$.
\end{proof}

\subsubsection{Proof of Theorem~\ref{intro:cosine}(2)}
By \eqref{eq:expansion}, for $\tau=\tau_0$ and small $L=1/q$ spreading happens if $C_*\Phi(qh_*)+\kappa\Psi_0(qh_0)$ is bounded from below by a positive constant, and vanishing happens if it is bounded from above by a negative constant. We therefore have to find out which signs this expression takes. Let
\begin{equation}\label{eq:Bfun}
 \Lambda(\theta,s):=C_*\Phi(\theta)+\kappa\Psi_0(s),\quad (\theta,s)\in\T^2 ,
\end{equation}
let $\Sigma$ be the closure of $\{(qh_*,qh_0):q>0\}$ in $\T^2$, which is $\T^2$ if $h_0/h_*$ is irrational and a closed curve otherwise, and let $\mathbb P$ be the uniform probability measure on $\Sigma$. For even $m\in C^2(\R)$ which is not constant we define
\begin{equation}\label{eq:Em}
 E_m:=\Big\{\frac k\ell\in(0,1):\ k,\ell\in\mathbb N\ \text{coprime},\ 8\ell^2\min_{b\in\R}\int_0^1|m-b|\dd s<\max m''-\min m''\Big\}
\end{equation}
if $m$ is not monotone in $[0,1/2]$, and $E_m:=\varnothing$ otherwise. Clearly, $E_m$ is finite.
\begin{lemma}\label{lem:positive}
Suppose that \eqref{eq:sixass} holds, that $m\in C^2(\R)$ is not constant and that $h_0/h_*\notin E_m$. Then $\Lambda>0$ at some point of $\Sigma$.
\end{lemma}
\begin{proof}
Let $\theta_1$ be a maximum point of $\Psi$, so that $\Phi(\theta_1)>0$ by Lemma~\ref{lem:signs}(i). If $\kappa=0$, there is nothing to prove, and if $h_0/h_*$ is irrational, then it suffices to consider the point $(\theta_1,s)$ with $\Psi_0(s)=0$. Thus let $\kappa\ne0$ and $h_0/h_*=k/\ell$, where $k,\ell$ are coprime and $\ell\ge2$. When $q$ runs through $\ell$ consecutive values with $qh_*\in\theta_1+\mathbb Z$, the numbers $qh_0$ modulo one are $\ell$ equally spaced points on $\T$.

Suppose first that $m$ is monotone in $[0,1/2]$. By Lemma~\ref{lem:signs}, $\theta_1\in\{0,1/2\}$ modulo one, and each of the sets $\{\Psi_0>0\}$ and $\{\Psi_0<0\}$ contains an arc of length $1-\frac1{\sqrt3}>\frac25$. If $\ell\ge3$, then this arc contains one of the $\ell$ points, and we obtain $\kappa\Psi_0(qh_0)>0$ for a suitable $q$. If $\ell=2$ and $\theta_1=0$, then the two points are $0$ and $1/2$, and the conclusion is the same. If $\ell=2$ and $\theta_1=1/2$, then $m$ is nonincreasing in $[0,1/2]$, and we take $qh_*=n-\frac1{\sqrt6}$ with $n\in\mathbb Z$. By Lemma~\ref{lem:signs}(iii), $\Phi(qh_*)>0$. As $n$ varies, the numbers $qh_0=qh_*/2$ modulo one have distance $\frac1{2\sqrt6}<\frac12-\frac1{2\sqrt3}$ from $\frac12$ and from $0$, respectively, for two consecutive values of $n$, and therefore $\kappa\Psi_0(qh_0)>0$ for one of them.

Suppose now that $m$ is not monotone in $[0,1/2]$, and hence $8\ell^2\min_{b\in\R}\int_0^1|m-b|\dd s\ge\max m''-\min m''$. We show that each of the sets $\{\Psi_0>0\}$ and $\{\Psi_0<0\}$ contains an open arc of length greater than $1/\ell$, which completes the proof as before. Let $f:=\Psi_0''=\mathcal W(m)-\int_0^1\mathcal W(m)\dd s$. By Lemma~\ref{lem:initialweight} there is $b\in\R$ such that $f$ has the sign of $m-b$, and in each of the sets $\{f>0\}$ and $\{f<0\}$ the function $|f|$ is an increasing function of $|m-b|$. Since $f$ has mean value zero, its integrals over these two sets are equal to $\pm\frac12\int_0^1|f|\dd s$. As the measures of the two sets are less than one, Chebyshev's integral inequality on each of them yields
\[
 \int_0^1m''\Psi_0\dd s=\int_0^1(m-b)f\dd s=\int_0^1|m-b||f|\dd s>\frac12\int_0^1|f|\dd s\int_0^1|m-b|\dd s .
\]
On the other hand, since $\int_0^1\Psi_0\dd s=0$, the left-hand side does not exceed $(\max m''-\min m'')\int_0^1\max\{\Psi_0,0\}\dd s$. Let $r$ be the supremum of the lengths of the components of $\{\Psi_0>0\}$. For each component $(s_1,s_2)$ we have
\[
 \int_{s_1}^{s_2}\Psi_0\dd s=-\frac12\int_{s_1}^{s_2}(s-s_1)(s_2-s)f(s)\dd s\le\frac{r^2}8\int_{s_1}^{s_2}\max\{-f,0\}\dd s ,
\]
and summation over all components gives $\int_0^1\max\{\Psi_0,0\}\dd s\le\frac{r^2}{16}\int_0^1|f|\dd s$. Therefore $r^2(\max m''-\min m'')>8\int_0^1|m-b|\dd s\ge\ell^{-2}(\max m''-\min m'')$, that is, $r>1/\ell$. The same argument applies to $-\Psi_0$.
\end{proof}

We now combine this lemma with \eqref{eq:expansion}.
\begin{theorem}\label{th:proportion}
Suppose that \eqref{eq:sixass} holds and that $m$ is real analytic and not constant.
\begin{enumerate}
\item For $\tau=\tau_0$ the last limit in \eqref{eq:introproportion} exists and is equal to $\mathbb P(\{\Lambda<0\})>0$.
\item If $h_0/h_*\notin E_m$, then this limit is less than $1$, and there are sequences $L_n\to0$ and $L_n'\to0$ such that $\tau_{L_n}<\tau_0<\tau_{L_n'}$ for all $n$. In particular, $N(\tau_0)=\infty$ and $N(\tau)\to\infty$ as $\tau\to \tau_0$.
\end{enumerate}
\end{theorem}
\begin{proof}
(i) Let $\varepsilon>0$. The image of the uniform probability measure on $(0,\varepsilon)$ under $L\mapsto(h_*/L,h_0/L)$ is a probability measure on $\Sigma$ which converges weakly to $\mathbb P$ as $\varepsilon\to0$, because an integration by parts shows that $\varepsilon^{-1}\int_0^\varepsilon e^{2\pi iy/L}\dd L\to0$ for every real $y\ne0$. By \eqref{eq:expansion}, for every $\delta>0$ and all sufficiently small $L$, vanishing happens if $\Lambda(h_*/L,h_0/L)\le-\delta$, and spreading happens if $\Lambda(h_*/L,h_0/L)\ge\delta$. Hence the last limit in \eqref{eq:introproportion} exists and is equal to $\mathbb P(\{\Lambda<0\})$ if $\mathbb P(\{\Lambda=0\})=0$. Both coordinates are uniformly distributed on $\T$ with respect to $\mathbb P$, and thus
\begin{equation}\label{eq:meanB}
 \int_\Sigma\Lambda\dd\mathbb P=C_*\int_0^1\Phi\dd\theta+\kappa\int_0^1\Psi_0\dd s=C_*\int_0^1\Phi\dd\theta<0
\end{equation}
by Lemma~\ref{lem:signs}(i). It follows that $\mathbb P(\{\Lambda<0\})>0$. Since $m$ is analytic, so are $\psi$ and $\Psi'$, and by the implicit function theorem $z_1(\theta)$ and hence $\Phi$ are analytic. The function $\Psi_0$ is analytic by Lemma~\ref{lem:initialweight}. Thus $\Lambda$ is analytic on $\Sigma$, and by \eqref{eq:meanB} it does not vanish identically, which yields $\mathbb P(\{\Lambda=0\})=0$.

(ii) By Lemma~\ref{lem:positive}, $\Lambda>0$ in a nonempty open subset of $\Sigma$, and hence $\mathbb P(\{\Lambda<0\})<1$. Since $\{(qh_*,qh_0):q>q_1\}$ is dense in $\Sigma$ for every $q_1>0$, the existence of the two sequences follows from \eqref{eq:expansion} and \eqref{eq:meanB}. We may assume that $L_n>L_n'>L_{n+1}$ for all $n$. As $\tau_L$ is continuous, $N(\tau_0)=\infty$. For every $k\in\mathbb N$ and all $\tau$ sufficiently close to $\tau_0$ we have $\tau_{L_n}<\tau<\tau_{L_n'}$ for $1\le n\le k$, and hence $N(\tau)\ge k$.
\end{proof}
The following result concerns the case $h_0=h_*$, in which $\tau_0=0$ and Theorem~\ref{th:expansion} cannot be applied.
\begin{lemma}\label{lem:hR}
Let $d>1$, let $h_0=-g_0=h_*$, where $h_*$ is given by \eqref{eq:R}, let $J\in C^2(\R)$, and suppose that $m\in C^1(\R)$ is even and not constant. Then there are sequences $L_n\to0$ and $L_n'\to0$ such that $\tau_{L_n}=0<\tau_{L_n'}$ for all $n$. Consequently, $N(\tau)\to\infty$ as $\tau\to0$.
\end{lemma}
\begin{proof}
By Theorem~\ref{intro:criteria}, $\tau_{1/q}=0$ if and only if $\lambda_{1,q}((-h_*,h_*))\ge0$, that is, if and only if $h_{1,q}\le h_*$. By \eqref{eq:Rexp}, \eqref{eq:zconv} and \eqref{eq:Hprime}, $q(h_{1,q}-h_*)=z_1(qh_*)+o(1)=-\Phi'(qh_*)/\overline\psi+o(1)$ as $q\to\infty$. Since $\Phi$ is a periodic function which is not constant, $\Phi'$ takes both signs, and the sequences are obtained by choosing $qh_*$ modulo one suitably. The last assertion is proved as in Theorem~\ref{th:proportion}(ii).
\end{proof}
\begin{proof}[Proof of Theorem~\ref{intro:cosine}\textup{(2)}]
The conditions on $J$ imply $J\in C^2(\R)$ and \eqref{eq:symmetric}. Hence (i) is contained in Corollary~\ref{co:finite}(i). Let $\tau_0<\infty$. By \eqref{eq:T0} and \eqref{eq:R} we have $\tau_0>0$ if and only if $h_0<h_*$. In this case \eqref{eq:sixass} holds, and (ii) follows from Theorem~\ref{th:proportion} and Corollary~\ref{co:finite}(ii), where the exceptional set is $E_m$, which is empty if $m$ is monotone in $[0,1/2]$. If $h_0=h_*$, then $\tau_0=0$, and (iii) is contained in Lemma~\ref{lem:hR}.
\end{proof}

\subsubsection{The case \texorpdfstring{$\kappa=0$}{kappa=0}}
If $\kappa=0$, then the second term on the right-hand side of \eqref{eq:expansion} vanishes, and for $\tau=\tau_0$ the periods for which vanishing happens can be described explicitly. We first show that for given $d$, $m$, $h_0$ and $J$ this case occurs for a suitable $u_0$.
\begin{lemma}\label{lem:kappa}
Let $d$, $m$, $h_0$ and $J$ be as in \eqref{eq:sixass}, where the condition $0<\tau_0<\infty$ does not depend on $u_0$ by \eqref{eq:T0}. Then there is an even function $u_0\in C^\infty([-h_0,h_0])$ satisfying \eqref{eq:init} such that $\kappa=0$.
\end{lemma}
\begin{proof}
For $n\in\mathbb N$ and $b\in[0,1]$ let
\[
 u_{n,b}(x):=(h_0^2-x^2)^2+\frac{bn(h_0^2-x^2)}{1+n^2(h_0^2-x^2)} .
\]
We denote by $\tau_0(u_{n,b})$ and $\kappa(u_{n,b})$ the numbers $\tau_0$ and $\kappa$ for the initial function $u_{n,b}$. As in the proof of Theorem~\ref{th:continuity}, $\tau_0$ depends continuously on the initial function with respect to the maximum norm. Since $u_{n,b}'(h_0)=-2h_0bn$, the function $b\mapsto\kappa(u_{n,b})$ is continuous. For $b=0$ we have $u_{n,0}'(h_0)=0$ and thus $\kappa(u_{n,0})<0$. On the other hand, $u_{n,0}$ does not depend on $n$, and $u_{n,1}-u_{n,0}\to0$ uniformly as $n\to\infty$. Hence $\tau_0(u_{n,1})\to \tau_0(u_{n,0})>0$, while the quotient in the definition of $\kappa$ remains bounded, and therefore $\kappa(u_{n,1})\to\infty$ as $n\to\infty$. We fix $n$ with $\kappa(u_{n,1})>0$ and obtain $\kappa(u_{n,b})=0$ for some $b\in(0,1)$.
\end{proof}
\Needspace{6\baselineskip}
\begin{theorem}\label{th:locate}
Suppose that \eqref{eq:sixass} holds, that $\kappa=0$ and that $m$ is strictly increasing in $[0,1/2]$. Then $\Phi$ has exactly one zero $\theta_*$ in $(0,1/2)$. For $\tau=\tau_0$ and every sufficiently large integer $n$, the set of the periods $L$ with $n\le h_*/L\le n+1$ for which vanishing happens is
\[
 \left[\frac{h_*}{n+\theta_n^+},\frac{h_*}{n+\theta_n^-}\right]
 \quad\text{with } \theta_n^-\to\theta_*,\ \theta_n^+\to1-\theta_* \text{ as } n\to\infty,
\]
where $\tau_L=\tau_0$ at the two endpoints and $\tau_L>\tau_0$ in the interior. Consequently, the last limit in \eqref{eq:introproportion} is
\[
 1-2\theta_*\in\Big(1-\frac1{\sqrt3},\sqrt{\tfrac23}\,\Big),
\]
and both bounds are optimal. For $m(s)=-\cos(2\pi s)$ it depends only on $d$, is strictly decreasing in $d$, and tends to $\sqrt{2/3}$ as $d\to1$ and to $1/2$ as $d\to\infty$.
\end{theorem}
\begin{proof}
By Lemma~\ref{lem:signs}(ii), $\Phi$ has exactly one zero $\theta_*$ in $[0,1/2]$, and
\begin{equation}\label{eq:thetabounds}
 \frac12-\frac1{\sqrt6}<\theta_*<\frac1{2\sqrt3} .
\end{equation}
Since $\psi$ is strictly increasing in $[0,1/2]$, we have $\Psi'<0$ in $(0,1/2)$ and thus $\Phi'(\theta_*)<0$. Hence $1-\theta_*$ is the only other zero of $\Phi$ in $[0,1]$. By \eqref{eq:expansion} the sign of $\tau_{1/q}-\tau_0$ is opposite to that of $\Phi(qh_*)$ if $qh_*$ is outside of a small neighbourhood of the zeros of $\Phi$ and $q$ is large, and by \eqref{eq:expansiond} the function $\tau_{1/q}$ is strictly monotone in $q$ if $qh_*$ belongs to this neighbourhood. Therefore, for every large integer $n$, the equation $\tau_{1/q}=\tau_0$ has exactly two solutions with $n\le qh_*\le n+1$. They satisfy $qh_*-n=\theta_n^\pm$ with $\theta_n^-\to\theta_*$ and $\theta_n^+\to1-\theta_*$, and $\tau_{1/q}>\tau_0$ if and only if $\theta_n^-<qh_*-n<\theta_n^+$. This proves the first assertion in view of Theorem~\ref{intro:criteria}. By Theorem~\ref{th:proportion}(i), or directly by summation over $n$, the last limit in \eqref{eq:introproportion} is equal to $1-2\theta_*$, and \eqref{eq:thetabounds} gives the asserted bounds.

We next consider $m(s)=-\cos(2\pi s)$ and put $\varrho:=d-\sqrt{d^2-1}\in(0,1)$. Then
\[
 1+\frac{\Psi''(s)}{\overline\psi}=\frac{\psi(s)}{\overline\psi}=\frac{1-\varrho^2}{1+2\varrho\cos(2\pi s)+\varrho^2} ,
\]
and hence
\[
 e^{2\pi i(s+\Psi'(s)/\overline\psi)}=\frac{e^{2\pi is}+\varrho}{1+\varrho e^{2\pi is}} ,
\]
because both sides are equal to $1$ for $s=0$ and the derivatives of their arguments are the same. Since $\theta+z_1(\theta)$ is the inverse function of $s+\Psi'(s)/\overline\psi$, it follows that
\[
 e^{2\pi i(\theta+z_1(\theta))}=\frac{e^{2\pi i\theta}-\varrho}{1-\varrho e^{2\pi i\theta}},\quad 1+z_1'(\theta)=\frac{1-\varrho^2}{1-2\varrho\cos(2\pi\theta)+\varrho^2}=1+2\sum_{k=1}^\infty\varrho^k\cos(2\pi k\theta) .
\]
By \eqref{eq:Hprime}, $\Phi''=-\overline\psi z_1'$, which determines $\Phi$ up to a constant. From $\Psi''=\psi-\overline\psi$ we obtain $\Psi(0)=-\frac{\overline\psi}{2\pi^2}\sum_{k\ge1}(-\varrho)^k/k^2$, where the sum is equal to $\sum_{k\ge1}(\varrho^{2k}/2-\varrho^k)/k^2$, as one sees by separating the terms with even $k$. Since $\Phi(0)=\Psi(0)$ by the proof of Lemma~\ref{lem:signs}(i), we therefore have
\[
 \Phi(\theta)=\frac{\overline\psi}{2\pi^2}\sum_{k=1}^\infty\frac{\varrho^k\cos(2\pi k\theta)-\varrho^{2k}/2}{k^2} .
\]
Thus $\theta_*$ depends only on $d$. Collecting the powers of $\varrho$, we can write
\[
 \frac{2\pi^2}{\varrho\,\overline\psi}\,\Phi(\theta)=\cos(2\pi\theta)+\sum_{n=2,4,\ldots}\Big(-\frac{2-\cos(2\pi n\theta)}{n^2}\varrho^{n-1}+\frac{\cos(2\pi(n+1)\theta)}{(n+1)^2}\varrho^n\Big) .
\]
Each term of the last sum is strictly decreasing in $\varrho\in(0,1)$, since $(n-1)/n^2>n/(n+1)^2$ for $n\ge2$. As $\Phi$ is strictly decreasing in $[0,1/2]$, the zero $\theta_*$ is strictly decreasing in $\varrho$ and hence strictly increasing in $d$. As $\varrho\to0$ and $\varrho\to1$, the right-hand side converges uniformly in $[0,1/2]$ to $\cos(2\pi\theta)$ and to
\[
 \sum_{k=1}^\infty\frac{\cos(2\pi k\theta)}{k^2}-\frac{\pi^2}{12}=\pi^2\Big(\theta^2-\theta+\frac1{12}\Big),
\]
whose zeros in $(0,1/2)$ are $1/4$ and $\frac12(1-\sqrt{2/3})$, respectively. This proves the assertions for this $m$, and also that the upper bound for $1-2\theta_*$ is optimal.

To show that the lower bound is optimal, let $m(s)=\sin^{2n}(\pi s)$ with $n\in\mathbb N$, and let $d\to\infty$. Then $\psi-\overline\psi=d^{-2}(m-\int_0^1m)+O(d^{-3})$ and $0\le\Psi-\Phi\le C(\Psi')^2/\overline\psi=O(d^{-3})$, and hence $d^2\Phi\to\mathcal Pm$ uniformly. As $n\to\infty$, the function $\mathcal Pm/\int_0^1m\dd s$ converges uniformly in $[0,1]$ to the function $-\frac12(s-\frac12)^2+\frac12|s-\frac12|-\frac1{12}$, whose zero in $[0,1/2]$ is $s=\frac1{2\sqrt3}$. Therefore $\theta_*\to\frac1{2\sqrt3}$ if first $d\to\infty$ and then $n\to\infty$. For all these $m$ and $d$ there are $h_0$, $J$ and $u_0$ with $\kappa=0$ by Lemma~\ref{lem:kappa}.
\end{proof}
\subsubsection{Rearrangement of the values of \texorpdfstring{$m$}{m}}
By Theorem~\ref{intro:ends}, $\tau_0$ depends on $m$ only through the distribution of its values, whereas $\Phi$ and $\Psi_0$ in \eqref{eq:expansion} depend also on the arrangement of these values within a period. The following theorem shows how this arrangement influences the outcome for $\tau=\tau_0$, and it contains the assertions in Remark~\ref{intro:remark}(ii).
\Needspace{6\baselineskip}
\begin{theorem}\label{th:arrange}
Let $m$, $J$, $d$, $h_0=-g_0$ and $u_0$ be as in Theorem~\ref{intro:cosine}\textup{(2)}, and suppose that $0<\tau_0<\infty$. Let $\mathcal M$ be the set of all even and real analytic one-periodic functions which have the same distribution of values over one period as $m$. Then $\tau_0$, $h_*$ and $\kappa$ are the same for all functions in $\mathcal M$, and the following assertions hold for $\tau=\tau_0$.
\begin{enumerate}
\item If $h_0/h_*$ is irrational or $\kappa=0$, then for every function in $\mathcal M$ in place of $m$, spreading and vanishing alternate infinitely many times as $L\to0$.
\item If $h_0/h_*$ is rational and $\kappa\ne0$, then there is a function in $\mathcal M$ such that, if $m$ is replaced by this function, vanishing happens for all sufficiently small $L$.
\item For every $r\in(0,1)$ there is a function in $\mathcal M$ for which the last limit in \eqref{eq:introproportion} is equal to $r$.
\end{enumerate}
\end{theorem}
In particular, the exceptional case in Theorem~\ref{intro:cosine}(2)(ii) cannot be excluded. For the proof we change the arrangement of the values of $m$ in such a way that the functions $\Psi$ and $\Psi_0$ are close to prescribed functions, whereas the limiting problem remains the same. This is possible due to the following lemma.
\begin{lemma}\label{lem:independent}
Suppose that \eqref{eq:sixass} holds and that $m$ is not constant, and let $\mathcal W$ be the function in Lemma~\ref{lem:initialweight}. Then $1$, $(d-b)^{-1}$ and $\mathcal W(b)$ are linearly independent functions of $b\in[\min m,1]$.
\end{lemma}
\begin{proof}
Let $K(t)$ and $V(t,b)$ be as in the proof of Lemma~\ref{lem:initialweight}. The formula for $\mathcal W(b)$ given there makes sense for all $b\in[\min m,d)$, and it defines an analytic function in this interval. We first show that $\mathcal W(b)$ remains bounded as $b\to d$. We write $V=y'/y$ with $y(0)=1$. Then $y'(0)=0$ and
\[
 \big(e^{(d-b)t}y'\big)'=e^{(d-b)t}K(t)y\ge K(t).
\]
Hence $y$ is nondecreasing, $y\ge1$, and $y'(t)\ge e^{-(d-b)t}\int_0^1K\dd l$ for $t\ge1$, where the last integral is positive. Since
\[
 \exp\Big(-\int_0^t[d-b+2V(l,b)]\dd l\Big)=\frac{e^{-(d-b)t}}{y(t)^2}\le\frac{y'(t)}{y(t)^2}\Big(\int_0^1K\dd l\Big)^{-1}\quad\text{for }t\ge1 ,
\]
the integral of this function over $(0,\infty)$ is at most $1+\big(\int_0^1K\dd l\big)^{-1}$. As $\hat Z(\cdot,h_0)$ is bounded, $\mathcal W$ is bounded in $[\min m,d)$.

Suppose now that $\alpha_1+\alpha_2(d-b)^{-1}+\alpha_3\mathcal W(b)=0$ for $b\in[\min m,1]$ with constants $\alpha_1,\alpha_2,\alpha_3$. By analyticity this holds for all $b\in[\min m,d)$, and letting $b\to d$ we obtain $\alpha_2=0$. Since $\mathcal W$ is strictly increasing in $[\min m,1]$, we have $\alpha_3=0$ and therefore $\alpha_1=0$.
\end{proof}
\begin{proof}[Proof of Theorem~\ref{th:arrange}]
Since the solution of \eqref{limit-model} and that of the corresponding adjoint problem depend on $s$ only through $m(s)$, the numbers $\tau_0$, $h_*$, $\kappa$, $\overline\psi$, $C_0$, $C_*$ and the function $\mathcal W$ are the same for all functions in $\mathcal M$. Moreover, \eqref{eq:sixass} holds. If $h_0/h_*$ is irrational, then (i) follows from Theorem~\ref{th:proportion}(ii), because $E_m\subset\mathbb Q$. If $\kappa=0$, then $\Lambda>0$ at some point of $\Sigma$ by the first part of the proof of Lemma~\ref{lem:positive}, and (i) follows in the same way.

\step{Step 1. The construction of functions in $\mathcal M$.} By Lemma~\ref{lem:independent} there are linear combinations $\mathcal W_1(b)$ and $\mathcal W_2(b)$ of $1$, $(d-b)^{-1}$ and $\mathcal W(b)$ such that
\[
\begin{aligned}
 &\int_0^1\mathcal W_1(m)\dd s=0,&&\int_0^1\mathcal W_1(m)\psi\dd s=1,&&\int_0^1\mathcal W_1(m)\mathcal W(m)\dd s=0,\\
 &\int_0^1\mathcal W_2(m)\dd s=0,&&\int_0^1\mathcal W_2(m)\psi\dd s=0,&&\int_0^1\mathcal W_2(m)\mathcal W(m)\dd s=1 .
\end{aligned}
\]
Let $P_1$ and $P_2$ be even trigonometric polynomials on $\T$ with mean value zero, let $n\in\mathbb N$ be larger than their degrees, and let $\varepsilon>0$ be so small that
\[
 \Theta_n(y):=\frac1n\int_0^y\Big[1+\varepsilon\sum_{i=1}^2P_i''\Big(\frac{y'}n\Big)\mathcal W_i(m(y'))\Big]\dd y'
\]
has a positive derivative in $\R$ for all $n$. We put $\tilde m_n:=m\circ\Theta_n^{-1}$ and claim that $\tilde m_n\in\mathcal M$. As $\sum_{j=0}^{n-1}e^{2\pi ik(y+j)/n}=0$ for all integers $k$ with $1\le|k|<n$, we have
\[
 \sum_{j=0}^{n-1}\Theta_n'(y+j)=1\quad\text{for all }y\in\R .
\]
Hence $\Theta_n(y+n)=\Theta_n(y)+1$, and since $\Theta_n$ is odd and analytic, $\tilde m_n$ is one-periodic, even and analytic. Moreover, for every continuous function $f$,
\[
 \int_0^1f(\tilde m_n)\dd s=\int_0^nf(m(y))\Theta_n'(y)\dd y=\int_0^1f(m(y))\sum_{j=0}^{n-1}\Theta_n'(y+j)\dd y=\int_0^1f(m)\dd s ,
\]
which proves the claim.

We next let $n\to\infty$. We have $\Theta_n(y)=y/n+O(1/n)$ for $0\le y\le n$, and in each of the intervals $[j,j+1]$ we may replace $P_i''(y/n)$ by $P_i''(j/n)$ with an error of order $1/n$. By the choice of $\mathcal W_1$ and $\mathcal W_2$, we therefore obtain
\[
 \int_0^s\Big[\frac1{d-\tilde m_n}-\overline\psi\Big]\dd s'\to\varepsilon P_1'(s),\quad\int_0^s\Big[\mathcal W(\tilde m_n)-\int_0^1\mathcal W(m)\dd s\Big]\dd s'\to\varepsilon P_2'(s)
\]
uniformly in $s\in[0,1]$. Consequently, the functions $\Psi$, $\Psi_0$ and $\Phi$ which belong to $\tilde m_n$ converge uniformly to $\varepsilon P_1$, $\varepsilon P_2$ and
\begin{equation}\label{eq:Heps}
 \Phi^\varepsilon(\theta):=\min_{s\in\R}\Big\{\varepsilon P_1(s)+\frac{\overline\psi}2(s-\theta)^2\Big\}\le\varepsilon P_1(\theta)-\frac{\varepsilon^2}{2\overline\psi}P_1'(\theta)^2+C\varepsilon^3 ,
\end{equation}
respectively, where $C$ depends only on $P_1$ and $\overline\psi$, and where the inequality is obtained by taking $s=\theta-\varepsilon P_1'(\theta)/\overline\psi$.

\step{Step 2. Proof of \textup{(ii)}.} Let $h_0/h_*=k/\ell$ with coprime $k,\ell\in\mathbb N$, and let
\[
 P_1(\theta)=\cos(2\pi k\theta),\quad P_2(s)=-\frac{C_*}\kappa\Big[\cos(2\pi\ell s)+\frac{\varepsilon\pi^2k^2}{\overline\psi}\cos(4\pi\ell s)\Big] .
\]
The set $\Sigma$ consists of the points $(\ell x,kx)$ with $x\in\R$. As $P_1'(\theta)^2=2\pi^2k^2[1-\cos(4\pi k\theta)]$, it follows from \eqref{eq:Heps} that
\[
 C_*\Phi^\varepsilon(\ell x)+\kappa\,\varepsilon P_2(kx)\le C_*\Big(-\frac{\pi^2k^2}{\overline\psi}\,\varepsilon^2+C\varepsilon^3\Big)\quad\text{for all }x\in\R ,
\]
since the terms which depend on $x$ cancel each other. We first fix $\varepsilon$ so small that the right-hand side is negative, and then choose $n$ sufficiently large. By Step 1, the function $\Lambda$ in \eqref{eq:Bfun} which belongs to $\tilde m_n$ is negative on $\Sigma$, and \eqref{eq:expansion} shows that $\tau_L>\tau_0$ for all sufficiently small $L$ if $m$ is replaced by $\tilde m_n$.

\step{Step 3. Proof of \textup{(iii)}.} We take $P_2=0$, so that the function $\Lambda/(\varepsilon C_*)$ which belongs to $\tilde m_n$ is uniformly close to $P_1(\theta)$ if $\varepsilon$ is small and $n\ge n(\varepsilon)$. Let $F_k$ be the Fej\'er kernel of order $k$ on $\T$. Since the measure of the set $\{F_k>1\}$ tends to zero as $k\to\infty$, for a sufficiently large $k$ the measure of $\{P_1<0\}$ is less than $r$ for $P_1=1-F_k$ and larger than $r$ for $P_1=F_k-1$. We connect these two functions by two line segments with the common endpoint $\cos(2\pi\theta)$, which do not contain the zero function. As the zeros of a trigonometric polynomial $P_1\not\equiv0$ form a null set, we can choose $\varepsilon$ and $n$ such that, for the endpoints of this path, the measure $\mathbb P(\{\Lambda<0\})$ which belongs to $\tilde m_n$ is also less than $r$ and larger than $r$, respectively, and such that $\Theta_n'>0$ along the path. For fixed $\varepsilon$ and $n$ this measure depends continuously on $P_1$, because $\Lambda$ is analytic on $\Sigma$ and does not vanish identically by \eqref{eq:meanB}. Hence it is equal to $r$ for some $P_1$ on the path, and the assertion follows from Theorem~\ref{th:proportion}(i).
\end{proof}

\section{The case of a general function \texorpdfstring{$m$}{m}}\label{sec:prescribed}
In Section~\ref{sec:analytic} the function $m$ was given, and by Corollary~\ref{co:finite} infinitely many changes between spreading and vanishing could only happen for $\tau=\tau_0$ and near $L=0$. In this section we consider general functions $m$ and prove Theorem~\ref{intro:prescribe}, which shows that such a result is not true without the assumptions made there. Now the set of the periods for which vanishing happens is given, and $m$ has to be constructed. To this end we first compare $m$ with a constant growth rate in Section~\ref{sec:constant}, and then construct $m$ for the two parts of the theorem in Section~\ref{sec:prescribeproof}.

\subsection{Comparison with a constant growth rate}\label{sec:constant}
Let $\tau$, $g_0$, $h_0$ and $u_0$ be fixed. For a constant $b\le1$ we consider the problem \eqref{fb} in which $m(x/L)$ is replaced by $b$, and we suppose that spreading happens for $b=1$. If $b\le0$, then vanishing happens by Theorem~\ref{th:shift}(i), and for $b=0$ we have $\lambda((g_\infty,h_\infty);0)<0$ by Lemma~\ref{lem:spectral}(iii). Hence, by the comparison principle and Lemma~\ref{lem:local}, there is $b_*\in(0,1)$ such that spreading happens for $b_*<b\le1$ and vanishing happens for $b\le b_*$. We denote by $(\alpha,\beta)$ the interval $(g_\infty,h_\infty)$ for $b=b_*$. Then $\lambda((\alpha,\beta);b_*)=0$, since otherwise vanishing would also happen for slightly larger $b$ by Lemma~\ref{lem:local}(iii), and therefore
\begin{equation}\label{eq:bstar}
 b_*=d\,(1-\hat\lambda_{(\alpha,\beta)}) .
\end{equation}
The numbers $b_*$, $\alpha$ and $\beta$ do not depend on $m$ and $L$. Hence the following lemma gives the sign of $\tau_L-\tau$ from the values of $m$ in the interval $(\alpha/L,\beta/L)$, which moves as $L$ varies.
\begin{lemma}\label{lem:constant}
Let $L>0$.
\begin{enumerate}
\item If $m\ge b_*$ and $m\not\equiv b_*$ in $(\alpha/L,\beta/L)$, then $\tau_L<\tau$.
\item If $m\le b_*$ and $m\not\equiv b_*$ in $(\alpha/L,\beta/L)$, then $\tau_L>\tau$.
\item If $m\equiv b_*$ in $(\alpha/L,\beta/L)$, then $\tau_L=\tau$, and the solution of \eqref{fb} coincides with that for the constant growth rate $b_*$.
\end{enumerate}
\end{lemma}
\begin{proof}
For the constant growth rate $b_*$ the population range is contained in $(\alpha,\beta)$ for all $t$, and hence only the values of $m_L$ in $(\alpha,\beta)$ are needed for the comparison with this solution. If $m_L\ge b_*$ in $(\alpha,\beta)$, then $(\alpha,\beta)\subset (g_\infty,h_\infty)$ by the comparison principle. If in addition $m_L\not\equiv b_*$ in $(\alpha,\beta)$, then $\lambda((\alpha,\beta);m_L)>\lambda((\alpha,\beta);b_*)=0$ by Lemma~\ref{lem:spectral}(ii), and spreading happens, since otherwise $\lambda((g_\infty,h_\infty);m_L)\le0$ by Theorem~\ref{th:dynamics}. This proves (i). If $m_L\le b_*$ in $(\alpha,\beta)$, then $(g_\infty,h_\infty)\subset(\alpha,\beta)$ in the same way, and if $m_L\not\equiv b_*$ in $(\alpha,\beta)$, then $\lambda((g_\infty,h_\infty);m_L)\le\lambda((\alpha,\beta);m_L)<0$. By Theorem~\ref{th:shift}(ii) this means $\tau<\tau_L$. In the case (iii), the two solutions coincide by uniqueness, and hence $\lambda((g_\infty,h_\infty);m_L)=0$, which implies $\tau_L=\tau$ by Theorem~\ref{th:shift}(ii).
\end{proof}

\subsection{Proof of Theorem~\ref{intro:prescribe}}\label{sec:prescribeproof}
Both parts of the theorem are proved by means of Lemma~\ref{lem:constant}. In (i) the values of $m$ near $s=0$ are determined by the set $\mathcal V$, whereas in (ii) infinitely many small perturbations are added to a function which is equal to $b_*$ in an interval.
\begin{proof}[Proof of Theorem~\ref{intro:prescribe}\textup{(i)}]
In the variable $q=1/L$ the set $\mathcal V$ consists of the disjoint intervals $[q_i^-,q_i^+]$, $1\le i\le n$, intersected with $(0,\infty)$, where $0\le q_1^-\le q_1^+<q_2^-\le\dots\le q_n^+$ and $q_1^+>0$. By Theorem~\ref{intro:criteria} we have to find $g_0$, $h_0$, $u_0$ and $m$ such that $\tau_L=\tau$ if $q$ is one of the numbers $q_i^-,q_i^+$, $\tau_L>\tau$ if $q_i^-<q<q_i^+$ for some $i$, and $\tau_L<\tau$ for all the other $q>0$.

\step{Step 1. The choice of $g_0$, $h_0$ and $u_0$.} Let $0<g_0<h_0$, where in the case $d>1$ the length $h_0-g_0$ is so large that $d\hat\lambda_{(g_0,h_0)}>d-1$. Then
\begin{equation}\label{eq:lambdaone}
 \lambda((g_0,h_0);1)=1-d+d\hat\lambda_{(g_0,h_0)}>0 ,
\end{equation}
so that spreading happens for the constant growth rate $1$ and every $u_0$. If $u_0$ is replaced by $\varepsilon u_0$ and $\varepsilon\to0$, then $(\alpha,\beta)$ converges to $(g_0,h_0)$. Indeed, for every constant $b<d(1-\hat\lambda_{(g_0,h_0)})$ we have $\lambda((g_0,h_0);b)<0$, and by Theorem~\ref{th:shift}(i) vanishing happens for this growth rate if $\varepsilon$ is small, that is, $b_*\ge b$. As $(g_0,h_0)\subset(\alpha,\beta)$, we conclude from \eqref{eq:bstar} that $\hat\lambda_{(\alpha,\beta)}\to \hat\lambda_{(g_0,h_0)}$, and the assertion follows since $\hat\lambda_I$ depends only on the length of $I$ and is strictly increasing in it. Hence we may choose $u_0$ such that
\begin{equation}\label{eq:alphabeta}
 2g_0-h_0<\alpha<g_0<h_0<\beta<2h_0-g_0 .
\end{equation}
We fix the ratio $h_0/g_0$, depending only on $\mathcal V$, so close to $1$ that \eqref{eq:alphabeta} implies $\alpha>0$ and
\begin{equation}\label{eq:ratio}
 q_i^+\beta<q_{i+1}^-\alpha\ \text{ for }1\le i<n,\quad q_i^-\beta<q_i^+\alpha\ \text{ whenever }q_i^-<q_i^+ .
\end{equation}

\step{Step 2. The construction of $m$.} Let $\delta\in(0,1/4)$ and suppose that $q_n^+\beta<\delta$. By \eqref{eq:ratio}, the intervals $[q_i^-\alpha,q_i^+\beta]\subset[0,\delta)$ are disjoint, and since $0<b_*<1$, there is a function $m\in C^\infty(\R)$ satisfying \eqref{eq:m} with the following properties: $m\ge b_*-1$ in $\R$; $m=1$ in $[\delta,1-\delta]$; $m>b_*$ in $[0,1-\delta]\setminus\bigcup_i[q_i^-\alpha,q_i^+\beta]$; $m=b_*$ in $[q_i^-\alpha,q_i^+\beta]$ if $q_i^-=q_i^+$; and if $q_i^-<q_i^+$, then $m<b_*$ in $(q_i^-\beta,q_i^+\alpha)$ and $m=b_*$ in the other points of $[q_i^-\alpha,q_i^+\beta]$. In particular, $\int_0^1m\dd s>1-4\delta>0$.

Let $q>0$ be such that $q\beta\le1-\delta$. If $q\in[q_i^-,q_i^+]$ for some $i$, then $[q\alpha,q\beta]\subset[q_i^-\alpha,q_i^+\beta]$ and hence $m\le b_*$ in $[q\alpha,q\beta]$. If $q_i^-<q<q_i^+$, then $(q\alpha,q\beta)$ intersects $(q_i^-\beta,q_i^+\alpha)$ by \eqref{eq:ratio}, and if $q\in\{q_i^-,q_i^+\}$, then it does not. By Lemma~\ref{lem:constant}, $\tau_L>\tau$ in the first case and $\tau_L=\tau$ in the second one. If $q$ does not belong to any of the intervals $[q_i^-,q_i^+]$, then for each $i$ either $q\beta<q_i^-\beta$ or $q\alpha>q_i^+\alpha$, and hence $m\ge b_*$ in $[q\alpha,q\beta]$. Moreover, $[q\alpha,q\beta]$ is not contained in any of the intervals $[q_i^-\alpha,q_i^+\beta]$, so that $m\not\equiv b_*$ in $(q\alpha,q\beta)$, and $\tau_L<\tau$. It remains to show that $\tau_L<\tau$ if $q\beta>1-\delta$.

\step{Step 3. The case $q\beta>1-\delta$.} Suppose first that $0<d\le1$. Let $\delta<1/4$ be such that $2\delta h_0/(h_0-g_0)<1-\delta$, which depends only on the ratio $h_0/g_0$, and let $h_0$ be so small that $q_n^+(2h_0-g_0)<\delta$. Then $q_n^+\beta<\delta$ by \eqref{eq:alphabeta}. We have $qh_0\ge\delta$, since otherwise $q\beta<2qh_0<2\delta<1-\delta$. If $m\ne1$ everywhere in $[qg_0,qh_0]$, then this interval is contained in $(j-\delta,j+\delta)$ for some integer $j\ge1$, and we obtain $q(h_0-g_0)<2\delta$ and $qh_0>1-\delta$, which contradicts the choice of $\delta$. Hence $m_L=1$ at some point of $[g_0,h_0]$, and \eqref{eq:gap} gives $\lambda((g_0,h_0);m_L)>1-d\ge0$. By Theorem~\ref{th:shift}(i), $\tau_L=0$.

Suppose now that $d>1$. Then $g_0$, $h_0$ and $u_0$ are fixed, and $q_i^-$, $q_i^+$ have to be replaced by $q_i^-/k$, $q_i^+/k$, which does not affect \eqref{eq:ratio}. For every $\delta$ the condition $q_n^+\beta<k\delta$ is satisfied if $k$ is sufficiently large. If $x\in (g_0,h_0)$ and $m(qx)\ne1$, then the distance of $qx$ from the integers is less than $\delta$. Since $q>1/(2\beta)$, the measure of the set of all these $x$ is at most $(q(h_0-g_0)+2)\,2\delta/q\le2\delta(h_0-g_0+4\beta)$. Let $\phi$ be the positive eigenfunction for $\lambda((g_0,h_0);1)$ with $\int_{g_0}^{h_0}\phi^2\dd x=1$. By \eqref{eq:lambda} and $1-m\le2$ we have
\[
\begin{aligned}
 \lambda((g_0,h_0);m_L)&\ge\lambda((g_0,h_0);1)-\int_{g_0}^{h_0}[1-m(qx)]\phi^2\dd x\\
 &\ge\lambda((g_0,h_0);1)-4\delta\,(h_0-g_0+4\beta)\max\phi^2 .
\end{aligned}
\]
By \eqref{eq:lambdaone}, the right-hand side is positive if $\delta$ is sufficiently small, where the choice of $\delta$ does not depend on $k$, and $\tau_L=0$ by Theorem~\ref{th:shift}(i).
\end{proof}
\begin{proof}[Proof of Theorem~\ref{intro:prescribe}\textup{(ii)}]
Let $q_*:=1/L_*$. The idea is to choose $m$ equal to $b_*$ in $[q_*\alpha,q_*\beta]$, so that $\tau_{L_*}=\tau$, and to add on both sides of this interval infinitely many small perturbations of different signs. If $q$ moves away from $q_*$, then the interval $(q\alpha,q\beta)$ reaches one perturbation after the other, and the outcome is determined by the last one if the perturbations decrease sufficiently fast towards $[q_*\alpha,q_*\beta]$.

\step{Step 1. The choice of $g_0$, $h_0$, $u_0$ and of the perturbations.} Since $\hat\lambda_I$ depends continuously on the length of $I$, there is an interval $(g_0,h_0)$ with $g_0>0$ and $h_0-g_0<L_*$ which satisfies \eqref{eq:lambdaone}. In Step~1 of the preceding proof it was deduced from \eqref{eq:lambdaone} alone that $(\alpha,\beta)$ converges to $(g_0,h_0)$ if $u_0$ is replaced by $\varepsilon u_0$ and $\varepsilon\to0$. Hence we may choose $u_0$ such that $\alpha>0$ and $\beta-\alpha<L_*$. We fix $q_-<q_*<q_+$ so close to $q_*$ that
\begin{equation}\label{eq:window}
 0<q_-\alpha<q_+\alpha<q_-\beta<q_+\beta<q_-\alpha+1 ,
\end{equation}
and a function $\tilde m_0\in C^\infty(\R)$ satisfying \eqref{eq:m} such that $\tilde m_0\ge b_*$ in $\R$ and $\tilde m_0=b_*$ in $[q_-\alpha,q_+\beta]$.

Let $q_1>q_3>q_5>\cdots$ be a sequence in $(q_*,q_+)$ and $q_2<q_4<q_6<\cdots$ a sequence in $(q_-,q_*)$, which both converge to $q_*$. For each $j\ge1$ we choose a one-periodic function $f_j\in C^\infty(\R)$, $f_j\not\equiv0$, which vanishes in $[q_-\alpha,q_-\alpha+1]$ outside a compact subset of
\[
 (q_{j+2}\beta,q_j\beta)\ \text{ if $j$ is odd},\qquad (q_j\alpha,q_{j+2}\alpha)\ \text{ if $j$ is even},
\]
where $f_j\ge0$ if $j-1$ or $j-2$ is a multiple of $4$, and $f_j\le0$ otherwise, so that the signs alternate for the odd as well as for the even $j$.
By \eqref{eq:window} these intervals are disjoint and contained in $(q_-\alpha,q_+\beta)$, and we have
\begin{equation}\label{eq:bumps}
 f_j\not\equiv0\ \text{ and }\ f_i\equiv0\ \text{ in }(q_j\alpha,q_j\beta)\ \text{ for }i<j,\qquad f_j\equiv0\ \text{ in }(q_*\alpha,q_*\beta)\ \text{ for all }j .
\end{equation}
Indeed, $q_j\alpha<q_{j+2}\beta$ and $q_{j+2}\alpha<q_j\beta$ by \eqref{eq:window}, and if $i<j$, then $q_j\beta\le q_{i+2}\beta$ for odd $i$ and $q_j\alpha\ge q_{i+2}\alpha$ for even $i$.

\step{Step 2. The construction of $m$.} We put
\[
 \tilde m_j:=\tilde m_0+\sum_{i=1}^jf_i,\quad m:=\tilde m_0+\sum_{i=1}^\infty f_i ,
\]
where the functions $f_j$ are multiplied successively by small positive constants as follows. Suppose that $f_i$ and the numbers $\delta_i>0$ have been determined for $i<j$. We multiply $f_j$ by a positive constant such that
\[
 \|f_j\|_{C^j(\R)}\le2^{-j}\min\{b_*,1-b_*,\delta_1,\dots,\delta_{j-1}\} .
\]
Since the functions $f_i$ have disjoint supports, at which $\tilde m_0=b_*$, we have $\frac{b_*}2\le \tilde m_j\le1$ and $\max \tilde m_j=1$. By \eqref{eq:bumps}, $\tilde m_j=b_*+f_j$ in $(q_j\alpha,q_j\beta)$. Hence, by Lemma~\ref{lem:constant}, for the growth rate $\tilde m_j(q_jx)$ spreading happens if $f_j\ge0$, and vanishing happens with a negative principal eigenvalue if $f_j\le0$. By Lemma~\ref{lem:local}(ii) and (iii) there is $\delta_j>0$ such that the same is true for the growth rate $a(q_jx)$ whenever $a\le1$ is a Lipschitz continuous one-periodic function with $\|a-\tilde m_j\|_\infty\le\delta_j$.

The series converges in $C^k(\R)$ for every $k$, and hence $m\in C^\infty(\R)$, $\frac{b_*}2\le m\le1$ and $\max m=1$. Moreover, $\|m-\tilde m_j\|_\infty\le\sum_{i>j}2^{-i}\delta_j\le\delta_j$.

By the choice of $\delta_j$ and Theorem~\ref{th:shift}(ii), for $L=1/q_j$ we have $\tau_L<\tau$ if $f_j\ge0$, and $\tau_L>\tau$ if $f_j\le0$. As $1/q_j$ converges to $L_*$ from below for odd $j$ and from above for even $j$, $\tau_L-\tau$ changes its sign infinitely many times on each side of $L_*$ in every neighbourhood of $L_*$. Finally, $m=b_*$ in $(q_*\alpha,q_*\beta)$ by \eqref{eq:bumps}, and therefore $\tau_{L_*}=\tau$ by Lemma~\ref{lem:constant}(iii).
\end{proof}

The proof can also be applied to symmetric data. Let $g_0=-h_0$, where $2h_0<L_*$ and \eqref{eq:lambdaone} holds, and let $u_0$ be even. Then $\alpha=-\beta$, and as before we may suppose that $\beta-\alpha=2\beta<L_*$. If only the numbers $q_j>q_*$ are used and the functions $\tilde m_0$ and $f_j$ are even, then we obtain an even function $m\in C^\infty(\R)$ such that $\tau_{L_*}=\tau$ and $\tau_L-\tau$ changes its sign infinitely many times in $(L_*-\varepsilon,L_*)$ for every $\varepsilon>0$. Therefore the analyticity of $m$ in Corollary~\ref{co:finite} cannot be replaced by $m\in C^\infty(\R)$.

\section{Spreading speeds}\label{sec:fronts}
In the previous sections we considered for which $L$ spreading happens. In this section we consider how fast the population spreads in this case. We prove Theorem~\ref{intro:velocity}, and also the assertions on the limits of $h(t)/t$ and $-g(t)/t$ in Theorem~\ref{intro:basic}, which have been left open in Section~\ref{sec:dyn}. In Section~\ref{sec:speed} the period is fixed, and we show that the limits exist by constructing upper and lower solutions. In Section~\ref{sec:criticalspeeds} we then study the dependence of the limits on $L$.

Let $a$ be a Lipschitz continuous $L$-periodic function with $\lambda(a)>0$. We consider the solutions $(u,g,h)$ of \eqref{fb} with $m(x/L)$ replaced by $a$, for all initial ranges and all initial functions satisfying \eqref{eq:init}, and call them the solutions with growth rate $a$. The condition $a\le1$ is not needed, since it was only used in Section~\ref{sec:dyn} to have a uniform upper bound. Let $p$ be the positive periodic steady state in Theorem~\ref{th:dynamics}, and let $A_{\R}f:=d(J*f-f)+af$. Note that $\int_0^\infty\Jtail(x)\dd x=\int_0^\infty xJ(x)\dd x\in(0,\infty]$.
\begin{theorem}\label{th:rates}
Suppose that $\lambda(a)>0$, and that spreading happens for the solution $(u,g,h)$ with growth rate $a$. If $\int_0^\infty xJ(x)\dd x<\infty$, then
\begin{equation}\label{meanspeed}
 \lim_{t\to\infty}\frac{h(t)}t=c_+(a),\quad\lim_{t\to\infty}\frac{-g(t)}t=c_-(a),
\end{equation}
where $c_\pm(a)\in(0,\infty)$ depend only on $a$, $J$, $d$ and $\mu$, and they are equal if $a$ is symmetric about some point. If $\int_0^\infty xJ(x)\dd x=\infty$, then both limits in \eqref{meanspeed} are $\infty$.
\end{theorem}
Together with the results in Section~\ref{sec:dyn} this proves Theorem~\ref{intro:basic}, and we have $c_\pm(L)=c_\pm(m_L)$ in Section~\ref{intro:time}. By the comparison principle, $c_\pm(a)\le c_\pm(b)$ if $a\le b$. For a constant $r>0$ we write $c(r)$ for $c_+(r)=c_-(r)$, which was determined in \cite{dlz} by a semi-wave problem.

\subsection{Proof of Theorem~\ref{th:rates}}\label{sec:speed}
We consider the two cases of the theorem separately.
\begin{proof}[Proof of Theorem~\ref{th:rates} for $\int_0^\infty xJ(x)\dd x<\infty$]
We only consider $h(t)$, since the assertion on $g(t)$ is reduced to that on $h(t)$ by replacing $a(x)$ with $a(-x)$.

\step{Step 1. Solutions which are nondecreasing in $t$.} By Lemma~\ref{lem:spectral}(iii) there is an interval $D=(x_1,x_2)$ with $|D|>L$ and $\lambda:=\lambda(D;a)>0$. Let $\phi$ be the corresponding positive eigenfunction with $\max\phi=1$. For $\varepsilon>0$ let $\chi\in C(\overline D)$ be positive in $D$, zero at the endpoints, not larger than $1$, and equal to $1$ at the points whose distance to the endpoints is at least $\varepsilon$. Then
\[
 A_D(\chi\phi)=\chi A_D\phi+d(1-\chi)J*\phi-dJ*((1-\chi)\phi)
 \ge\tfrac12\lambda\chi\phi+\big\{\tfrac12\lambda\chi\phi+d(1-\chi)J*\phi-2d\varepsilon\|J\|_\infty\big\},
\]
where the expression in the braces is positive if $\varepsilon$ is small, since $\phi$ and $J*\phi$ are bounded from below by positive constants in $D$. Hence a small positive multiple $w$ of $\chi\phi$ satisfies
\begin{equation}\label{eq:speedw}
 A_Dw\ge w^2\quad\text{and}\quad 0<w\le\min\big\{\tfrac12\lambda\phi,\,\tfrac14\min p\big\}\quad\text{in }D .
\end{equation}
We extend $w$ by zero, and for integers $n\ge0$ we put
\[
 D_n:=(x_1-nL,x_2),\quad w_n(x):=\max_{0\le i\le n}w(x+iL) .
\]
Since $|D|>L$, the function $w_n$ is positive in $D_n$ and zero at its endpoints, and $A_{D_n}w_n\ge w_n^2$ in $D_n$ by the periodicity of $a$. Let $(U_n,G_n,H_n)$ be the solution with growth rate $a$ and the initial function $w_n$ on $D_n$. As $w_{n+1}(x)=\max\{w_n(x),w_n(x+L)\}$, by comparison we have
\begin{equation}\label{eq:UN}
 w_n\le U_n\le p,\quad (U_n)_t\ge0,\quad U_{n+1}(t,x)\ge\max\{U_n(t,x),\,U_n(t,x+L)\}.
\end{equation}
Since $\lambda(D_n;a)\ge\lambda(D;a)>0$, spreading happens for $U_n$. For integers $i\ge1$ we define
\begin{equation}\label{timeconstant}
 T_i:=\inf\big\{t>0:\ U_n(t,\cdot)\ge w(\cdot-iL)\text{ in }\R\text{ for some }n\ge0\big\},\quad
 c_+:=\sup_{i\ge1}\frac{iL}{T_i} .
\end{equation}
Then $T_i<\infty$ by $w\le\frac14\min p$ and Theorem~\ref{th:dynamics}. If $U_n(t,\cdot)\ge w(\cdot-iL)$, then $H_n(t)\ge x_2+iL$, while $H_n'\le\mu\max p\int_0^\infty\Jtail(x)\dd x$. Hence $0<c_+<\infty$.

\step{Step 2. The lower bound.} Let $i\ge1$ and $t>T_i$. By \eqref{eq:UN} there is $n_0$ such that $U_{n_0}(t,\cdot)\ge w(\cdot-iL)$. If $n\ge n_0+i$, then \eqref{eq:UN} also gives $U_n(t,\cdot)\ge w(\cdot-i'L)$ for $1\le i'\le i$, and $U_n(t,\cdot)\ge w_n$. Therefore
\begin{equation}\label{eq:repeat}
 U_n(t,\cdot)\ge w_n(\cdot-iL)\quad\text{for all }n\ge n_0+i .
\end{equation}
Since $a$ is $L$-periodic, by comparison we have $U_n(kt,\cdot)\ge w_n(\cdot-kiL)$ and hence $H_n(kt)\ge x_2+kiL$ for all integers $k\ge1$. If spreading happens for $(u,g,h)$, then $u(t_0,\cdot)\ge w_n$ for some $t_0$ by Theorem~\ref{th:dynamics}, and it follows that $\liminf_{t\to\infty}h(t)/t\ge iL/t$ for every $t>T_i$. Letting $t\to T_i$ and taking the supremum over $i$, we obtain $\liminf_{t\to\infty}h(t)/t\ge c_+$.

\step{Step 3. An upper bound for $H_n$.} We show that there is a constant $C_1$ independent of $n$ such that
\begin{equation}\label{eq:HNupper}
 H_n(t)\le c_+t+C_1\quad\text{for all }t\ge0,\ n\ge0 .
\end{equation}
Choose $R>L+|D|$ such that $\mu\max p\int_R^\infty\Jtail\dd x\le c_+/4$, which is possible since $\int_0^\infty\Jtail\dd x<\infty$. If $H_n'(t)\ge c_+/2$, then the free boundary condition and $\Jtail\le1$ give
\begin{equation}\label{eq:massfront}
 \int_{H_n(t)-R}^{H_n(t)}U_n(t,x)\dd x\ge\frac{c_+}{4\mu} .
\end{equation}
Suppose that $H_n'(t)\ge c_+/2$ and $H_n(t)>x_2+R$, and put $I:=(H_n(t)-R,H_n(t))$. Then $I\subset(G_n(t),H_n(t))$, and for $x\in I$ we have $(U_n)_s\ge d\int_IJ(x-y)U_n(s,y)\dd y-CU_n$ for $s\ge t$, where $C$ does not depend on $n$ and $t$. By Lemma~\ref{lem:lowerbound} and \eqref{eq:massfront}, $U_n(t+1,\cdot)$ is bounded from below in $I$ by a positive constant independent of $n$ and $t$. Let $i$ be the integer with $H_n(t)-L<x_2+iL\le H_n(t)$. Then $i\ge1$ and $D+iL\subset I$. In $D+iL$ we compare $U_n$ with $k(s)\phi(\cdot-iL)$, where $k'=\lambda k-k^2$. Since $w\le\frac12\lambda\phi$, there is a constant $C$ independent of $n$ and $t$ such that $U_n(t+C,\cdot)\ge w(\cdot-iL)$. It follows that $iL\le c_+T_i\le c_+(t+C)$, and hence
\[
 H_n(t)<x_2+(i+1)L\le c_+t+C_1,\quad C_1:=x_2+R+L+c_+C .
\]
Thus $H_n'(t)<c_+/2$ whenever $H_n(t)>c_+t+C_1$, and \eqref{eq:HNupper} follows since $H_n(0)=x_2<C_1$.

\step{Step 4. The upper bound.} We show that for every $k>1$ there is $t_k>0$ such that every solution with growth rate $a$ satisfies
\begin{equation}\label{eq:upperall}
 u(0,\cdot)\le kp,\ h_0\le0\quad\Longrightarrow\quad h(t)\le c_+(t_k+k^2t)+C_1\quad\text{for all }t\ge0 .
\end{equation}
Since $U_0(t,\cdot)\to p$ locally uniformly, there is $t_k>0$ such that $kU_0(t_k,\cdot)\ge p$ on $[-L,0]$, and by \eqref{eq:UN} we have $kU_n(t_k,\cdot)\ge p$ on $[-(n+1)L,0]$. Take $n$ with $g_0\ge-(n+1)L$ and put $\tilde u(t,x):=k^2U_n(t_k+k^2t,x)$. This function satisfies the free boundary conditions in \eqref{fb} with the free boundaries $G_n(t_k+k^2t)$ and $H_n(t_k+k^2t)$, and in its population range
\[
 \tilde u_t-(A_{\R}\tilde u-\tilde u^2)=k^2(k^2-1)\big[(U_n)_t+U_n^2\big]\ge0
\]
by \eqref{eq:UN}, where the right-hand side is evaluated at $(t_k+k^2t,x)$. Hence it is an upper solution, $h(t)\le H_n(t_k+k^2t)$, and \eqref{eq:upperall} follows from \eqref{eq:HNupper}.

Suppose now that spreading happens for $(u,g,h)$, and let $k>1$. By the proof of Theorem~\ref{th:dynamics} there is $t_0$ such that $u(t_0,\cdot)\le kp$. Applying \eqref{eq:upperall} to $u(t_0+t,x+iL)$ with an integer $i\ge h(t_0)/L$, we obtain $\limsup_{t\to\infty}h(t)/t\le k^2c_+$. Letting $k\to1$ we conclude that $h(t)/t\to c_+=:c_+(a)$. If $a$ is symmetric about some point, then it is transformed into itself by a reflection, and hence $c_+(a)=c_-(a)$.
\end{proof}
\begin{proof}[Proof of Theorem~\ref{th:rates} for $\int_0^\infty xJ(x)\dd x=\infty$]
Let $c>0$. We construct a lower solution whose free boundaries move outwards with speed $c$. For $R>0$ and $\underline h_0\ge2R$ put $\underline h(t):=\underline h_0+ct$ and
\[
 \chi(t,x):=\tfrac12\min\big\{1,\,(\underline h(t)-|x|)_+/R\big\} .
\]
In view of \eqref{steady}, the function $p\chi$ satisfies $(p\chi)_t\le A_{\R}(p\chi)-(p\chi)^2$ in $(-\underline h(t),\underline h(t))$ if and only if
\begin{equation}\label{relative}
 \chi_t\le d\int_{\R}J(x-y)\frac{p(y)}{p(x)}[\chi(t,y)-\chi(t,x)]\dd y+p(x)\chi(1-\chi).
\end{equation}
Put $z:=\underline h(t)-|x|>0$, and let $C>1$ be a constant which depends only on $d$ and $p$. If $z\ge R/2$, then $\frac14\le\chi\le\frac12$, $\chi_t\le c/(2R)$ and $|\chi(t,y)-\chi(t,x)|\le\frac12\min\{1,|x-y|/R\}$. The right-hand side of \eqref{relative} is therefore at least
\[
 \frac{\min p}8-C\int_{\R}\min\Big\{1,\frac{|y|}R\Big\}J(y)\dd y ,
\]
which converges to $\frac18\min p$ as $R\to\infty$. Hence \eqref{relative} holds if $R$ is large. If $0<z<R/2$, then $\chi_t=c/(2R)$. We have $\chi(t,y)-\chi(t,x)=|x-y|/(2R)$ if $y$ is obtained from $x$ by moving a distance less than $R/2$ towards the origin, and $\chi(t,y)-\chi(t,x)\ge-\min\{|x-y|,z\}/(2R)$ for all $y$. Thus \eqref{relative} holds if
\[
 c\le\frac1C\int_0^{R/2}yJ(y)\dd y-C\int_{\R}\min\{|y|,z\}J(y)\dd y+\frac{\min p}2z .
\]
Here the second integral is $o(z)$ as $z\to\infty$, so that the sum of the last two terms is bounded from below by a constant independent of $R$ and $z$, while the first integral tends to $\infty$ as $R\to\infty$. Hence \eqref{relative} holds for all $z>0$ if $R$ is sufficiently large.

We fix such an $R$. Since $\chi=\frac12$ for $|x|\le\underline h(t)-R$, we have
\[
 \mu\int_{-\underline h(t)}^{\underline h(t)}p(x)\chi(t,x)\Jtail(\underline h(t)-x)\dd x\ge\frac{\mu\min p}2\int_R^{\underline h_0}\Jtail(x)\dd x\ge c
\]
if $\underline h_0$ is sufficiently large, and the same estimate holds at $-\underline h(t)$. Thus $p\chi$ is a lower solution. If spreading happens for $(u,g,h)$, then $u(t_0,\cdot)\ge\frac12p\ge p\chi(0,\cdot)$ on $[-\underline h_0,\underline h_0]$ for some $t_0$ by Theorem~\ref{th:dynamics}, and by comparison $h(t)$ and $-g(t)$ are at least $\underline h_0+c(t-t_0)$ for $t\ge t_0$. Since $c$ is arbitrary, both limits in \eqref{meanspeed} are $\infty$.
\end{proof}

\subsection{The dependence of the spreading speeds on the period}\label{sec:criticalspeeds}
We now suppose again that $\int_0^\infty xJ(x)\dd x<\infty$, and prove Theorem~\ref{intro:velocity}. For this purpose the estimates in Section~\ref{sec:speed} for a fixed period have to be applied to different growth rates at the same time. The next lemma shows that in a bounded time interval the free boundary $h(t)$ is hardly affected by the initial function far away from $h_0$, uniformly with respect to the growth rate.
\begin{lemma}\label{lem:farleft}
Let $t_1,C,\varepsilon>0$. There is $R>1$ such that the following holds for every Lipschitz continuous periodic function $a$ with $|a|\le C$. Let $(u,g,h)$ be the solution with growth rate $a$, where $g_0<-R$, $h_0=0$ and $u(0,\cdot)\le C$, and let $(\tilde u,\tilde g,\tilde h)$ be the solution for the initial range $[-R,0]$ and the initial function $\min\{1,x+R\}u(0,x)$. Then
\[
 \tilde h(t)\le h(t)\le\tilde h(t)+\varepsilon\quad\text{for }0\le t\le t_1 .
\]
\end{lemma}
\begin{proof}
By comparison, $\tilde u\le u\le C$, $g\le\tilde g$, $\tilde h\le h$ and $h(t)\le r:=\mu Ct_1\int_0^\infty\Jtail(x)\dd x$ for $t\le t_1$. Put
\[
 \vartheta(x):=\Jtail\big((|x|-r)_+\big)+\sum_{i=1}^\infty2^{-i}\int_{\R}J^{*i}(x-y)\Jtail\big((|y|-r)_+\big)\dd y ,
\]
where $J^{*i}$ is the $i$-fold convolution of $J$ with itself. Since $\Jtail\le\frac12$ in $[0,\infty)$ and $\int_0^\infty\Jtail\dd x<\infty$, we have $\vartheta\le1$, $\int_{\R}\vartheta\dd x<\infty$ and $J*\vartheta\le2\vartheta$. Moreover, $\Jtail(h(t)-x)\le\vartheta(x)$ for $x\le h(t)$ and $t\le t_1$. Let
\[
 Y(t):=\int_{\R}\vartheta(x)(u-\tilde u)(t,x)\dd x,\quad \delta_R:=\int_{-\infty}^{1-R}\vartheta(x)\dd x .
\]
We have $(u-\tilde u)_t\le dJ*(u-\tilde u)+C(u-\tilde u)$ in $(\tilde g(t),\tilde h(t))$, and the same inequality with the additional term $dC$ on the right-hand side holds in the remaining part of $(g(t),h(t))$, where $\tilde u=0$. The latter is contained in $(-\infty,-R]\cup[\tilde h(t),h(t))$. Since $J$ is even and $u-\tilde u=0$ outside $(g(t),h(t))$,
\[
 Y(t)\le C\delta_R+\int_0^t\big\{(2d+C)Y(s)+dC[\delta_R+h(s)-\tilde h(s)]\big\}\dd s\quad\text{for }t\le t_1 .
\]
As $\Jtail$ is nonincreasing and $h\ge\tilde h$, the free boundary conditions give
\[
 (h-\tilde h)'(t)\le\mu\int_{-\infty}^{h(t)}(u-\tilde u)(t,x)\Jtail(h(t)-x)\dd x\le\mu Y(t),\quad h(0)=\tilde h(0) .
\]
By Gronwall's inequality, $h-\tilde h\le C'\delta_R$ in $[0,t_1]$ with a constant $C'$ which depends only on $t_1$, $C$, $d$ and $\mu$. Since $\delta_R\to0$ as $R\to\infty$, the lemma is proved.
\end{proof}
We also need the following observation. If $\lambda(a)>0$ and $t_1,r>0$, then
\begin{equation}\label{eq:finiteupper}
 h(t_1)\le r\text{ for all solutions with }u(0,\cdot)\le p,\ h_0\le0\quad\Longrightarrow\quad c_+(a)\le\frac{r+L}{t_1} .
\end{equation}
Indeed, take a solution with $u(0,\cdot)\le p$ and $h_0\le0$ for which spreading happens, and let $r'\in[r,r+L)$ be a multiple of $L$. Since $u(t,\cdot)\le p$ for all $t>0$, we can apply the assumption successively to $u(it_1+t,x+ir')$, $i=0,1,\dots$, and obtain $h(it_1)\le i(r+L)$ for all $i\ge1$.

\begin{proof}[Proof of Theorem~\ref{intro:velocity}(i)]
Let $a_n$ be Lipschitz continuous $L_n$-periodic functions with $|a_n|\le C$ such that $L_n\to L\in(0,\infty)$ and $a_n\to a$ locally uniformly in $\R$, where $a$ is $L$-periodic and $\lambda(a)>0$. We show that $\lambda(a_n)>0$ for all large $n$ and that $c_\pm(a_n)\to c_\pm(a)$. For $a_n=m_{L_n}$ this proves the first assertion. By Lemma~\ref{lem:spectral} there is a bounded interval $I$ with $\lambda(I;a)>0$, and hence $\lambda(a_n)\ge\lambda(I;a_n)>0$ for all large $n$. If the initial functions are the same, then by Lemma~\ref{lem:local}(i) the free boundaries for the growth rates $a_n$ converge to those for $a$ uniformly on bounded time intervals, and by the equation at fixed $x$ the densities converge uniformly in $[0,t_1]\times\R$ for every $t_1>0$. We only consider $c_+$.

Let $0<c<c_+(a)$. By \eqref{timeconstant} and \eqref{eq:repeat} there are $t>0$ and integers $i\ge1$ and $k\ge0$ with $iL/t>c$ such that $U_k(t,\cdot)\ge w_k(\cdot-iL)$. Since $U_k(t,\cdot)>0$ at the endpoints of $D_k+iL$, the difference $U_k(s,\cdot)-w_k(\cdot-iL)$ is not identically zero in $D_k+iL$ for $s=t$, and by Lemma~\ref{lem:lowerbound} it is positive on $\overline{D_k}+iL$ for $s>t$. Increasing $t$ slightly, we may suppose that this is the case for $s=t$. Let $u_n$ be the solution with growth rate $a_n$ and the initial function $w_k$. For all large $n$ we have $u_n(t,\cdot)\ge w_k(\cdot-iL_n)$. By comparison, $u_n(i't,\cdot)\ge w_k(\cdot-i'iL_n)$ for all integers $i'\ge1$. Hence spreading happens for $u_n$ and $c_+(a_n)\ge iL_n/t$. Therefore $\liminf_{n\to\infty}c_+(a_n)\ge c_+(a)$.

For the upper bound let $k>1$ and $t_1>0$, where we may assume $C\ge1$. The positive periodic steady states $p_n$ for $a_n$ satisfy $p_n\le C$. Let $R$ be the number in Lemma~\ref{lem:farleft} for $\varepsilon=1$, and let $u_0^R\in C(\R)$ satisfy $0<u_0^R\le C$ in $(-R-1,1)$, $u_0^R=C$ in $[-R,0]$ and $u_0^R=0$ elsewhere. Denote by $h_n^R$ and $h^R$ the right free boundaries of the solutions with the initial function $u_0^R$ and the growth rates $a_n$ and $a$, respectively. If $(u,g,h)$ is a solution with growth rate $a_n$, $u(0,\cdot)\le p_n$ and $h_0\le0$, then, by enlarging its initial function if necessary, we may suppose that $h_0=0$, and Lemma~\ref{lem:farleft} and comparison give
\begin{equation}\label{eq:speedcompare}
 h(t_1)\le h_n^R(t_1)+1\le h^R(t_1)+2\quad\text{for all large }n .
\end{equation}
On the other hand, by the proof of Theorem~\ref{th:dynamics} there is $s_k>0$, depending only on $k$, $C$ and $a$, such that the solution with growth rate $a$ and the initial function $u_0^R$ is not larger than $kp$ for $t=s_k$, and $h^R(s_k)\le1+\mu Cs_k\int_0^\infty\Jtail\dd x$. By \eqref{eq:upperall},
\begin{equation}\label{eq:speedhat}
 h^R(t_1)\le C_k+k^2c_+(a)t_1\quad\text{for }t_1\ge s_k,
\end{equation}
where $C_k$ does not depend on $t_1$ and $R$. In view of \eqref{eq:finiteupper} we obtain $\limsup_{n\to\infty}c_+(a_n)\le k^2c_+(a)+(C_k+2+L)/t_1$. Letting $t_1\to\infty$ and then $k\to1$, we complete the proof of the first assertion.

Let $L_*\in(0,\infty)$ be a boundary point of $\mathcal S_\tau$. Since $\tau_L$ is continuous, $\tau_{L_*}=\tau<\infty$. By Theorem~\ref{intro:criteria}, $\lambda(m_{L_*})>0$, and for $L=L_*$ vanishing happens with the initial function $\tau u_0$, whereas spreading happens with the initial function $\tilde\tau u_0$ for every $\tilde\tau>\tau$. This proves the second assertion. For every $t_1>0$, by Lemma~\ref{lem:local}(i) $h(t_1)$ converges, as $L\to L_*$, to its value for $L=L_*$, which is less than $h_\infty^*$. Hence $h(t_1)<y$ if $L$ is close to $L_*$, which implies the last assertion.
\end{proof}

\begin{proof}[Proof of Theorem~\ref{intro:velocity}(ii)]
Under the assumption in (ii) we have $\lambda_0(D)>0$ for every sufficiently long interval $D$ by \eqref{eq:sign}. As explained in Section~\ref{sec:family}, the results in Section~\ref{sec:dyn} hold for \eqref{limit-model}, and so do the arguments in the proof of Theorem~\ref{th:rates} for $\int_0^\infty xJ(x)\dd x<\infty$ with $L=1$, where the functions depend also on $s$ and the integrals of the density over $x$ are replaced by integrals over $x$ and $s$. In Step 3, the density is first estimated from below after averaging over $s$, and then for every $s$ after another unit of time by the equation. In this way we find that \eqref{limit-model} has a unique positive bounded steady state $p_0$, which does not depend on $x$ since the problem is invariant under translations in $x$, that $v\to p_0$ locally uniformly if $(G(t),H(t))$ expands to $\R$, and that \eqref{eq:repeat} and \eqref{eq:upperall} hold for \eqref{limit-model} with a constant $c_*\in(0,\infty)$ in place of $c_+$. Moreover, $c_*$ is the limit of both $H(t)/t$ and $-G(t)/t$, since the problem is also invariant under $x\mapsto-x$.

For small $L$ we have $\lambda(m_L)>0$ by Lemma~\ref{lem:average}(i). Let $u_L$ be the solution of \eqref{fb} and $v$ the solution of \eqref{limit-model} with the same initial function of $x$. By Lemma~\ref{lem:average}(ii) and the equations at fixed $x$, as $L\to0$ the free boundaries converge uniformly on bounded time intervals and $u_L(t,x)-v(t,x,x/L)\to0$ uniformly in $[0,t_1]\times\R$ for every $t_1>0$. Let $0<c<c_*$, and let $w_n(x,s)$ and $U_n(t,x,s)$ be the functions in \eqref{eq:repeat} for \eqref{limit-model}, so that $U_n(t,\cdot)\ge w_n(\cdot-i,\cdot)$ with $i/t>c$ and $w_n\le\frac14\min p_0$. We choose an initial function $v_0(x)$ with $\max_sw_n(\cdot,s)\le v_0\le\frac12\min p_0$. Let $\overline{I'}$ be its initial range and let $v$ be the corresponding solution of \eqref{limit-model}. Since $U_n(t,\cdot)\to p_0$ locally uniformly as $t\to\infty$, there is $t_2>0$ such that $U_n(t_2,\cdot,s)>v_0$ on $\overline{I'}$ for all $s$. By comparison, for all integers $k\ge1$,
\[
 v(kt+t_2,x,s)\ge U_n(kt+t_2,x,s)\ge U_n(t_2,x-ki,s)>v_0(x-ki)\quad\text{for }x\in\overline{I'}+ki .
\]
We fix $k$ such that $ki/(kt+t_2)>c$ and put $t_1:=kt+t_2$. Let $u_L$ be the solution of \eqref{fb} with the initial function $v_0$, and let $y_L$ be the largest multiple of $L$ not exceeding $ki$. Then $u_L(t_1,\cdot)\ge v_0(\cdot-y_L)$ for all small $L$. As in the proof of (i) this gives $c_+(L)\ge y_L/t_1$, and hence $\liminf_{L\to0}c_+(L)\ge c_*$. The proof for $c_-$ is the same.

The proof of the upper bound is the same as in (i), with $C=\max|m|$ and with \eqref{fb} and \eqref{limit-model} in place of the problems with growth rates $a_n$ and $a$.
\end{proof}

\begin{proof}[Proof of Theorem~\ref{intro:velocity}(iii)]
By the proof of (i), $c(r)$ is continuous in $r>0$. It is nondecreasing, and $c(r)\le Cr$ since the positive steady state is $r$ if the growth rate is $r$. We first suppose that $\min m>0$. Let $\delta>0$ be small. We choose $0<r_0<r_1<\dots<r_k$ such that $r_1\le\min m$, $\max m\le r_{k-1}$ and $c(r_{i+1})-c(r_i)\le\delta$ for all $i$. For $x\in\R$ let $i(x)\in\{1,\dots,k-2\}$ be such that $r_{i(x)}\le m(x/L)\le r_{i(x)+1}$. For any $R>0$ we have
\begin{equation}\label{eq:localconstant}
 r_{i(x)-1}\le m_L\le r_{i(x)+2}\quad\text{in }(x-R,x+R)\text{ for all }x\in\R,
\end{equation}
if $L$ is sufficiently large. Again we only consider $c_+$.

We first estimate $c_+(L)$ from below. Let $D$, $\phi$ and $w$ be the interval and the functions in Step 1 in the proof of Theorem~\ref{th:rates} for the growth rate $r_0$, which is regarded as a $1$-periodic function. They can also be used for the growth rates $r_1,\dots,r_k$. Hence by \eqref{timeconstant} and \eqref{eq:repeat} there are $n$ and, for every $i$, an integer $n_i\ge1$ and $t_i>0$ with $n_i/t_i\ge c(r_i)-\delta$ such that the solution with growth rate $r_i$ and the initial function $w_n$ is not smaller than $w_n(\cdot-n_i)$ for $t=t_i$. By \eqref{eq:localconstant} and comparison, if $L$ is sufficiently large and $u$ is a solution of \eqref{fb} with $u(t,\cdot)\ge w_n(\cdot-x)$, then
\[
 u(t+t_i,\cdot)\ge w_n(\cdot-x-n_i),\quad i=i(x)-1,\quad t_i\le\frac{n_i}{c(m(x/L))-3\delta} .
\]
Applying this successively, starting from the initial function $w_n$ and $x=0$, we obtain a sequence of points whose consecutive distances are bounded independently of $L$. The time needed for $h(t)$ to increase by $L$ is therefore bounded from above by a Riemann sum, which is $L\int_0^1[c(m(s))-3\delta]^{-1}\dd s+o(L)$ as $L\to\infty$. Hence
\[
 \limsup_{L\to\infty}\frac1{c_+(L)}\le\int_0^1\frac{\dd s}{c(m(s))-3\delta} .
\]

To estimate $c_+(L)$ from above, let $p_L$ be the positive periodic steady state for $m_L$. We have $\min m\le p_L\le1$ by comparison with constants, and
\begin{equation}\label{eq:pLlarge}
 \sup_{x\in\R}|p_L(x)-m(x/L)|\to0\quad\text{as }L\to\infty .
\end{equation}
Otherwise there are $L_n\to\infty$ and $x_n\in\R$ such that $m(x_n/L_n)\to r$ and $|p_{L_n}(x_n)-r|$ is bounded from below by a positive constant. Since
\[
 2p_L=m_L-d+\sqrt{(m_L-d)^2+4dJ*p_L},
\]
the functions $p_{L_n}(x_n+\cdot)$ are equicontinuous, and a subsequence converges locally uniformly to a bounded positive solution of \eqref{steady} with $a\equiv r$. This solution is the constant $r$ by Theorem~\ref{th:dynamics}, a contradiction. We now choose $k_1>1$ with $(k_1^2-1)c(r_k)\le\delta$ and apply \eqref{eq:upperall} with $k_1$ instead of $k$ to the growth rates $r_i$. If $t_1$ is sufficiently large, then every solution with growth rate $r_i$, $u(0,\cdot)\le k_1r_i$ and $h_0\le0$ satisfies $h(t_1)\le(c(r_i)+2\delta)t_1-1$ for $0\le i\le k$. In view of \eqref{eq:localconstant}, \eqref{eq:pLlarge} and Lemma~\ref{lem:farleft} with $\varepsilon=1$, it follows by comparison that if $L$ is sufficiently large, then every solution of \eqref{fb} with $u(0,\cdot)\le p_L$ and $h_0\le x$ satisfies
\[
 h(t_1)\le x+(c(r_{i(x)+2})+2\delta)t_1\le x+(c(m(x/L))+4\delta)t_1 .
\]
Applying this successively, starting from $x=0$, we find that the time needed for $h(t)$ to increase by $L$ is bounded from below by a Riemann sum for the function $[c(m)+4\delta]^{-1}$, and hence
\[
 \liminf_{L\to\infty}\frac1{c_+(L)}\ge\int_0^1\frac{\dd s}{c(m(s))+4\delta} .
\]
Letting $\delta\to0$ we obtain the first assertion.

If $\min m\le0$, we put $\tilde m:=\max\{m,\varepsilon\}$ for $0<\varepsilon<1$. By comparison and the first part of the proof,
\[
 \limsup_{L\to\infty}c_\pm(L)\le\Big(\int_0^1\frac{\dd s}{c(\tilde m(s))}\Big)^{-1}\le C\Big(\int_0^1\frac{\dd s}{\tilde m(s)}\Big)^{-1},
\]
where $\lambda(m_L)>0$ for all large $L$, because for every $r>0$ Lemma~\ref{lem:spectral} yields
\[
 \liminf_{L\to\infty}\lambda(m_L)\ge\lambda((-r,r);1)=1-d+d\hat\lambda_{(-r,r)}\to1\quad\text{as }r\to\infty .
\]
Since $m$ is Lipschitz continuous and $\min m\le0$, the last integral tends to $\infty$ as $\varepsilon\to0$, and the assertion follows.
\end{proof}

{\bf Use of AI tools:} During the preparation of this work, the author consulted a generative AI tool for preliminary exploration. After using this tool, the author independently verified all mathematical
arguments and takes full responsibility for the content of the publication.

\end{document}